\documentclass[10pt,reqno]{amsart}
\usepackage{amsmath,amssymb,amsthm,amsfonts}
\usepackage{mathtools}
\usepackage{cite}
\usepackage[height=190mm,width=130mm]{geometry}
\usepackage{longtable}
\usepackage{tikz}
\usetikzlibrary{positioning}
\usepackage{hyperref}
\theoremstyle{plain}
\newtheorem{theorem}{Theorem}[section]
\newtheorem{lemma}[theorem]{Lemma}
\newtheorem{corollary}[theorem]{Corollary}
\newtheorem{proposition}[theorem]{Proposition}
\theoremstyle{definition}
\newtheorem{definition}[theorem]{Definition}

\newtheorem{remark}[theorem]{Remark}

\numberwithin{equation}{section}
\begin{document}
	
\title[Retraction, obstructions, and Mackey functors of $THH$]
{Retraction and obstructions for the de Rham-Witt complex of
  \texorpdfstring{$k[x]$}{k[x]}, and Mackey functors of
  \texorpdfstring{$THH$}{THH}}

	\author{H\^ong V\^an L\^e$^\dagger$}
	\address{Institute of Mathematics, Czech Academy of Sciences, \v{Z}itn\'{a} 25, Prague, Czech  
		Republic}
	
	\author{Alexander Zuevsky}
	\address{Institute of Mathematics, Czech Academy of Sciences, \v{Z}itn\'{a} 25, Prague, Czech  
		Republic}
	\email{zuevsky@yahoo.com}

\begin{abstract}
We study the de Rham-Witt complex of $k[x]$, $k$ perfect, $p>2$,
 and homotopy Mackey functors
 of $THH$ of smooth $\mathbb F_p$-algebras. From Illusie's weight basis we construct 
a weight-graded retraction onto a minimal subcomplex $M$, $d(M)\subseteq pM$. 
We prove: the axioms of a strict torsion Hodge homotopy are empty at Witt level $\ge2$;
 no weight-preserving projection onto a minimal subcomplex commutes with $F$; 
 no additive homotopy for the weight projection repairs the $F$- and $V$-interface defects. 
$(W_{s+1}\Omega^i,F,V)$ is a cohomological $C_{p^n}$-Mackey functor; 
granting theorems of Hesselholt and Hesselholt-Madsen, $F$, $V$ 
are restriction and transfer of $THH$ and its
 homotopy Mackey functors split by weight ($p$ odd).
 Separately, we show that $THH(A)\simeq THH(Z)$ as $THH(Z)$-modules 
for every Azumaya $A$ over $Z$, and as cyclotomic spectra if the degree is invertible in $Z$.
\end{abstract}


	\maketitle
	\footnotetext[1]{$^\dagger$ We deeply mourn the sudden passing of our co-author
 and dear friend, H\^ong V\^an L\^e,
 who suddenly passed away during the completion of this work. 
 We are profoundly grateful for her wisdom, leadership, 
and invaluable contributions to this research.}

	\tableofcontents
	
\section{Introduction}
\subsection{Background and motivation}

For a smooth algebra $R$ over a perfect field $k$ of characteristic $p$, 
the de Rham-Witt pro-complex $W_\bullet\Omega^\bullet_R$ computes the crystalline 
cohomology of $\operatorname{Spec}R$ and, 
through the work of Hesselholt and Hesselholt-Madsen, the groups $TR^r_*(R;p)$. 
   These are the fixed points $\pi_*THH(R)^{C_{p^{r-1}}}$, 
thus the de Rham-Witt operators $F$ and $V$ reappear as the restriction
 and transfer of the cyclic group equivariant spectrum $THH(R)$. 
  The integral structure of $W_r\Omega^\bullet_R$ is subtle: 
$dF=pFd$, multiplication by $p$ is not injective at finite level, and the complex 
is not formal as a complex of $W_r(k)$-modules. 
  The first part of this paper isolates this phenomenon in the case $R=k[x]$, 
where Illusie's explicit basis of integral and fractional weights makes every 
computation finite and checkable. The second part records  
the Mackey functor structure that $F$ and $V$ carry, and its relation to the weight 
decomposition of $THH$. The third part is a separate result on $THH$ of Azumaya algebras.

\subsection{Main results of this paper}
\label{sseksummary}
  
  In Propositions \ref{propweightcontraction}, \ref{propaxioms} we prove, 
using the Illusie basis of $W_r\Omega_{k[x]}$, 
the weight contraction of $W_r\Omega^\bullet_{k[x]}$ onto a minimal subcomplex. 
  In Lemma \ref{lemdominoobstruction}, Corollary \ref{corempty}, we show that  
the strict axioms are empty for $k[x]$ at level $\ge 2$ 
(with no additive section of cycles onto $H^1$).  
  In Proposition \ref{propweightpres} we prove that  
a weight-preserving projection onto a minimal subcomplex cannot satisfy $F\pi=\pi F$. 
  In Theorem \ref{thmkxdomino} and Proposition \ref{propnorepair}, it is shown that 
the interface discrepancies are not removable 
 (by additive corrections supported on the minimal part, 
and by any additive homotopy for $\pi_{M}$). 
  In Proposition \ref{propfk}, we show that $F$ bijective on $W\Omega^1_{k[x]}$. 
  Lemma \ref{lemmackeychain} and Theorem \ref{thmdrwmackey} show, (using, in particular, 
the elementary identities $FV=VF=p$) that 
$(W_{s+1}\Omega^i,F,V)$ is a cohomological Mackey functor. 
  Theorem \ref{thmthhmackey} proves that the Mackey structure of $\underline\pi_qTHH(A)$, and 
 $\mathrm{res}=F$, $\mathrm{tr}=V$. In particular,  
(i),(iii) is proven from equivariant homotopy theory, and (ii) by using Hesselholt-Madsen.  
  In Theorem \ref{thmweight}, using Hesselholt decomposition of $TR^r_*$ (Thm. \ref{thmtr}) 
and Hesselholt-Madsen, weight decomposition of $\underline\pi_qTHH(R)$ and that 
$R$ is smooth over $\mathbb F_p$, $p$ odd was proven. 
  In Proposition \ref{obsbms}, depending on (Q7), BMS; part (a) comes from BMS (Q6),  
it was made the group-level comparison at the trivial subgroup with 
$\pi_q\mathrm{gr}^iTHH(R;\mathbb Z_p)$ (BMS pieces) with no filtration.   
   Finally, Proposition \ref{propazumayamodule} and Theorem \ref{thmtame}, show that, 
by involving proven module level for every Azumaya $A$, cyclotomic if $n\in Z^\times$,  
that $THH(A)\simeq THH(Z)$ for Azumaya $A$ of degree invertible in $Z$. 
   Remark \ref{qgeneral} and Remark \ref{remposition} on 
retraction onto a minimal subcomplex for general smooth $R$, and the equivalence 
$THH(A)\simeq THH(Z)$ cyclotomically for $p\mid\deg A$ remain open topics. 

Let us comment on the paper title. 
\emph{Weight-graded retraction onto a minimal subcomplex} means that $\pi$ is a 
weight-compatible idempotent chain map onto a subcomplex $M$ with $d(M)\subseteq pM$, and 
that an additive operator $\mathbf H$ with $d\mathbf H+\mathbf Hd=\mathrm{id}-\pi$ is given 
(see Definition \ref{defretraction}). 
  It is constructed for $k[x]$ by using the Illusie weight basis. 
  The existence of some retraction onto a minimal subcomplex is formal 
(see Remark \ref{remcontent}). We add also the weight formula, its compatibility with the 
restriction maps $R$, and the exact locus of its defects with respect to $F$ and $V$. 

\emph{Torsion Hodge homotopy} is a term proposed in this paper for the family of axioms of 
Definition \ref{bendera} (a chain homotopy between the identity and an idempotent $\pi$ 
with image consisting of cycles with twisted compatibilities with $F$, $V$, $\pi$).  

\emph{Hodge} refers to the analogy with harmonic projection and Green operator, 
 \emph{torsion} to the fact that the obstruction found is $p$-torsion, a class of order $p$ 
in $H^1(W_r\Omega^\bullet_{k[x]})$ with no additive lift to a cycle when $r\ge 2$ 
  (see also Remark \ref{remrole}). 
 The title use the expression ``obstructions to'' since for $k[x]$ at Witt level $\ge 2$ 
no object satisfies these axioms (Corollary \ref{corempty}). 
  The retraction that is constructed satisfies only the weak 
chain-homotopy form of axiom (1) and fails the twisted axioms at the interface weights 
 (Proposition \ref{propaxioms}). These failures cannot be repaired within the classes 
described in Theorem \ref{thmkxdomino}, Proposition \ref{propnorepair} and Proposition 
\ref{propweightpres}. 

\emph{Weight-graded homotopy Mackey functors of $THH$ of smooth 
$\mathbb F_p$-algebras} refers to Theorem \ref{thmweight}, which is proven by using 
 theorems of Hesselholt and Hesselholt-Madsen and requires $p$ to be odd.  
  The title does not mention
  comparison with the Bhatt-Morrow-Scholze graded pieces (see Proposition \ref{obsbms}). 
  It is a coincidence of underlying groups at the trivial subgroup, depending on the (Q7). 
  The last words of the title, \emph{$THH$ of Azumaya algebras}, 
refer to Section \ref{azumaya} (see also \cite{HVLZ}),  
 which is independent of the rest of the paper. 
  Proposition \ref{propazumayamodule} states the equivalence of $THH(Z)$-modules 
for every Azumaya algebra.  
  Theorem \ref{thmtame} and Corollary \ref{cortame} show equivalence of cyclotomic 
spectra when the degree is invertible in the center. 
  The case $p\mid\deg A$ is an open quesion (see Remark \ref{remposition}). 

\subsection{Plan of the paper}
\label{ssecstructure}

Section \ref{torso} contains the following commutative results: 
the torsion Hodge homotopy axioms 
(Definition \ref{bendera}) and the proof that they canno be satisfied for $R=k[x]$ 
(Corollary \ref{corempty}); 
 the calculation for $R=k[x]$ (Subsection \ref{ssecdomino}),  
with a contraction onto a minimal subcomplex, the non-existence of a splitting onto cohomology 
representatives;  Proposition \ref{propaxioms}
 and the non-removability of the two interface discrepancies; 
 the relation to the BMS filtration and the $TR$-tower (Subsection \ref{ssecbmstr}); 
and the Mackey functor structure of the de Rham-Witt system and of the homotopy of 
$THH(R)$ for $R$ smooth over $\mathbb{F}_p$ (Subsection \ref{ssecmackey}). 
 Section \ref{azumaya} contains the Azumaya results. It uses results of Section \ref{torso} 
  for the conventions on cyclotomic spectra and, in Corollary \ref{cortame}, 
  Lemma \ref{lemmackeychain} and Theorem \ref{thmweight} (2). 
  Section \ref{furtho} contains a list of open problems. 
 
 Note the following limitations. 
(S1) Corollary \ref{corempty}: 
   for arbitrary additive $(\mathbf H,\pi)$ and the strict reading of axiom (1). 
(S2) Proposition \ref{propweightpres}: for weight-preserving idempotent chain maps 
$\pi$ onto a minimal subcomplex, with $\mathbf H$ arbitrary additive. 
 It excludes $F\pi=\pi F$ in degree zero. 
(S3) Theorem \ref{thmkxdomino} and Proposition \ref{propnorepair}:
 for $\pi=\pi_M$, no additive $\mathbf H'$ satisfying  
 $d\mathbf H'+\mathbf H'd=\mathrm{id}-\pi_M$ satisfies axiom (2) at the weights $j$, 
 $p\nmid j$, or axiom (3) at the weights $pm'$, $p\nmid m'$.
    The open question: 
 projections that do not preserve weights (or preserve them only up to $p$-power scaling), 
 other projections than $\pi_M$ in (S3), and algebras other than $k[x]$ 
(see Remark \ref{qgeneral}). The chain-level construction of this paper is the case $R=k[x]$.  
 For a general smooth $\mathbb{F}_p$-algebra a retraction onto a minimal subcomplex is not 
 constructed (see Remark \ref{qgeneral}), 
 whereas the Mackey functor statements of Subsection \ref{ssecmackey} 
 are proved for all smooth $\mathbb{F}_p$-algebras.

\subsection{Terminology we use}
  In this paper we use three separate notions. 

(a) The \emph{torsion Hodge homotopy axioms} (see Definition \ref{bendera}). 
Axiom (1) includes the requirement that the image of the projection $\pi$ consist of cycles.  
  By Corollary \ref{corempty} no pair $(\mathbf H,\pi)$ satisfies even axiom (1) for 
$R=k[x]$ at Witt level $\ge 2$.  

(b) A \emph{torsion Hodge homotopy retraction onto a minimal subcomplex}  
(see Definition \ref{defretraction}): is constructed for $R=k[x]$, see  
Proposition \ref{propweightcontraction}, Theorem \ref{thmkxexistence}. 
   Its relation to each of the axioms (1)-(5) is given in Proposition \ref{propaxioms}: 
   the chain-homotopy identity holds with $\pi$ the weight projection onto $M_r$, 
   but $d|_{M_r}\neq 0$ for $r\ge 2$. Thus, axiom (1) holds only in a weak form.  
 The twisted axioms (2) and (3) and the compatibility (4) of $\pi$ with $F$ and $V$ fail at 
 the two families of interface weights (see Definition \ref{definterface}). 
 For the failure of (4) with $F$,  
 this follows for every weight-preserving projection onto a minimal subcomplex 
 (Proposition \ref{propweightpres}). 

(c) A \emph{torsion de Rham-Witt splitting} 
(see Definition \ref{defsplitting}): it shown to be impossible for $k[x]$ 
at Witt level $\ge 2$ (Lemma \ref{lemdominoobstruction}). 
 The impossibility of (a) at level $\ge 2$ follows from Proposition \ref{propchain} (1) 
together with the same lemma (Corollary \ref{corempty}). 
  The principal result is of type (b). The notion ``splitting'' is reserved for type (c). 
 The object constructed in Definition \ref{defretraction} is called a retraction 
(or contraction onto $M_r$). 
  The notion ``domino'' is used in two senses: 
the  two-term complex $W_r(k)\xrightarrow{p^v}W_r(k)$ of the $k[x]$ calculation 
(called a \emph{domino datum} below), and Ekedahl intrinsic dominoes, with which the former 
is only compared (see Subsection \ref{sseckx}). 

\subsection{Notation for the maps and indices} 

 Here $X=THH(A)$, regarded as a $C_{p^n}$-spectrum, and $TR^{s+1}_q(A;p)=\pi_qX^{C_{p^s}}$ 
(thus the subgroup $C_{p^s}$, the index $r=s+1$ of $TR^r$ and the Witt length $W_{s+1}$ 
go together).
 In Theorem \ref{thmthhmackey}, we use $\mathrm{res}=F$ for $TR^{s+1}_q\to TR^s_q$ 
induced by the inclusion of fixed points $X^{C_{p^s}}\to X^{C_{p^{s-1}}}$: 
the Mackey restriction. 
  It is called the Frobenius $F$ in the $TR$ literature. 
On $\pi_0$ the Witt vector Frobenius. 
   In Theorem \ref{thmthhmackey}, we denote $\mathrm{tr}=V$ for the transfer of the same 
inclusion $TR^s_q\to TR^{s+1}_q$: the Mackey transfer, the Verschiebung. 
   In stability of the weight summands we denote by $R$ the cyclotomic restriction 
$TR^{s+1}_q\to TR^s_q$, induced by 
$X^{C_{p^s}}\to(\Phi^{C_p}X)^{C_{p^{s-1}}}\simeq X^{C_{p^{s-1}}}$ 
 (this is not the Mackey restriction);  on $\pi_0$ the truncation of Witt vectors.  
   For comparison, we use $\varphi_p$ for the Nikolaus-Scholze cyclotomic Frobenius 
$X\to X^{tC_p}$ (this is not a map $TR^{s+1}\to TR^s$).
 In Theorem \ref{thmtr}, we denote by $d$  the de Rham-Witt differential,
 identified with the circle operator on $TR$. 
  In Sections \ref{ssecdomino} and  \ref{ssecmackey}, we use 
$\sigma$, $\sigma_r$ for $\sigma$: the Frobenius automorphism of $W(k)$. 
 $\sigma_r$: is for the degree-$2$ polynomial generator of $TR^r_*(\mathbb F_p;p)$. 

\subsection{Relations of our new results and known in the literature.}   

In this paper we use as known: the weight decomposition of $W_r\Omega_{k[x]}$ 
(Illusie; Hesselholt-Madsen), 
the fact that $TR^\bullet_*(A;p)$ is a Witt complex with $FV=p$ 
(Hesselholt-Madsen, Angeltveit-Gerhardt), the decomposition of $TR^r_*$ of a smooth algebra 
(Hesselholt), the graded pieces of the BMS filtration, 
the equivariant study of the BMS filtration of polynomial algebras (Hu-Kriz-Somberg), 
and the classical behaviour of Hochschild homology of Azumaya algebras. 
 The non-existence statements of Lemma \ref{lemdominoobstruction} 
and Theorem \ref{thmkxdomino} are elementary.  

   We are not aware of the following statements in the literature in this form: 
the retraction onto a minimal subcomplex with its axiom-by-axiom status 
(Proposition \ref{propaxioms}), the emptiness of the axioms for $k[x]$ 
(Corollary \ref{corempty}), the impossibility of a weight-preserving projection 
commuting with $F$ (Proposition \ref{propweightpres}) and of an additive 
homotopy repairing the interface defects (Proposition \ref{propnorepair}); 
the bijectivity of $F$ on $W\Omega^1_{k[x]}$ with its proof by admissible families 
(Proposition \ref{propfk}), which is a computation from Illusie description of $F$ 
on $W\Omega_{k[x]}$ and which we have not compared with the literature 
beyond that description; the intrinsic Mackey structure, 
the identification of $F$, $V$, $R$, and the weight decomposition into sub-Mackey 
functors stable under $R$ (Theorems \ref{thmthhmackey} and \ref{thmweight}); 
 and the equivalence of cyclotomic spectra $THH(Z)\simeq THH(A)$ for Azumaya algebras of 
invertible degree (Theorem \ref{thmtame}); 
 the proofs of Corollary \ref{corempty} and Proposition \ref{propweightpres} are elementary 
  (the non-existence of an additive section of $\mathbb Z/p^r\to\mathbb Z/p$, 
respectively, a finite computation with idempotents of $\mathbb Z/p^r$).

\section{Torsion Hodge Homotopy on the de Rham-Witt complex}
\label{torso} 
	
\subsection{The Hodge homotopy operator}

In this Section we use the following three notions. 
Let us fix, for each notion, the chain-homotopy identity, 
the condition on $d$ and the compatibility with $F$, $V$, $R$, and the range for $k[x]$. 
  The torsion Hodge homotopy operator (see Definition \ref{bendera})   
 satisfies $d\mathbf H+\mathbf Hd=\mathrm{id}-\pi$ for $\pi$ an idempotent chain map,     
 under the condition $d|_{\mathrm{im}\,\pi}=0$,   
 compatible with (2) $F\mathbf H=p\mathbf HF$, (3) $\mathbf HV=pV\mathbf H$, 
(4) $F\pi=\pi F$, $V\pi=\pi V$, $R\pi=\pi R$ (see Corollary \ref{corempty}). 
  The retraction onto a minimal subcomplex (see Defintion \ref{defretraction}) 
 satisfies $d\mathbf H+\mathbf Hd=\mathrm{id}-\pi$  
and  with $\pi=\pi_M$ onto $M$ $d(M)\subseteq pM$,  
 with $F$, $V$ of Proposition \ref{propaxioms}; 
 with constructed $k[x]$ (see Theorem \ref{thmkxexistence}). Note that 
(2)-(4) fail at interface weights. 
  The torsion de Rham-Witt splitting (see Definition \ref{defsplitting}) 
 induced by an operator as above with $d|_{\mathcal H_r}=0$, 
compatible $F(\mathcal H_{r+1})\subseteq\mathcal H_r$, 
$V(\mathcal H_r)\subseteq\mathcal H_{r+1}$, (see also Lemma \ref{lemdominoobstruction}).  
	
\subsubsection{Notation and linearity conventions} 

$W_r\Omega^i_R$ denotes the de Rham-Witt group at Witt level $r$ and 
$W_\bullet\Omega^i_R=(W_r\Omega^i_R)_r$ the pro-system with restriction 
$R:W_{r+1}\Omega^i_R\to W_r\Omega^i_R$.
 $W\Omega^i_R=\varprojlim_rW_r\Omega^i_R$ is the inverse limit. 
Over the perfect field $k$, $d$ and $R$ are $W(k)$-linear (since $dW(k)=0$).
  $F:W_{r+1}\Omega^i\to W_r\Omega^i$ is \emph{semilinear} with respect to the Witt vector 
Frobenius $\sigma$ of $W(k)$, $F(a\omega)=\sigma(a)F(\omega)$.
 $V$ is $\sigma^{-1}$-semilinear, $V(\sigma(a)\omega)=aV(\omega)$. 
 Over $\mathbb{F}_p$, $\sigma=\mathrm{id}$ and all are linear over 
$W(\mathbb{F}_p)=\mathbb{Z}_p$. 
 The homotopy operators below are additive. 
The $\mathbf H^{(r)}$ for $k[x]$ is moreover $W_r(k)$-linear 
 (checked in the proof of Proposition \ref{propweightcontraction}). 

$H^i(W_r\Omega^\bullet_R)$ always denotes the cohomology, 
in form degree $i$, of the complex of global sections 
$W_r\Omega^\bullet_R$ of the affine scheme $\mathrm{Spec}\,R$. 

Let $R$ be a smooth $\mathbb{F}_p$-algebra. 
We introduce a candidate chain-level splitting structure on the finite de 
Rham-Witt complexes $W_r\Omega_R^\bullet$, compatible across Witt levels in a twisted sense. 
	
\begin{definition} 
\label{bendera} 
A \emph{torsion Hodge homotopy operator} on the de Rham-Witt pro-complex 
$(W_\bullet\Omega_R^\bullet,d,F,V)$ is a collection of additive maps, indexed by both form  
degree $i\ge 1$ and Witt level $r\ge 1$, 
\begin{equation}
\mathbf{H}_i^{(r)}:W_r\Omega_R^i\longrightarrow W_r\Omega_R^{i-1},
\end{equation}
satisfying the following conditions: 
		
\begin{enumerate}
\item \textit{Chain Homotopy Condition.} For every $r\ge 1$,
\begin{equation}
				d\circ \mathbf{H}_i^{(r)}+\mathbf{H}_{i+1}^{(r)}\circ d
				=\mathrm{id}_{W_r\Omega_R^i}-\pi^{i,(r)}, 
			\end{equation}
			where $\pi^{*,(r)}:W_r\Omega_R^\bullet\to W_r\Omega_R^\bullet$ 
is an idempotent chain map whose image $\mathcal H^\bullet_r$ consists of cycles, 
$d|_{\mathcal H_r^\bullet}=0$: a chosen projection onto a \emph{complex of representatives} 
of $H^*(W_r\Omega_R^\bullet)$, commuting with $F$, $V$ and $R$ in the sense of (4) below. 
The condition $d|_{\mathcal H_r}=0$ is part of the axiom 
(which is the one used in Proposition \ref{propchain}). Note that   
without it axiom (1) would be vacuous, since $\mathbf H=0$, $\pi=\mathrm{id}$ 
satisfies the identity. 
			
			\item \textit{Compatibility with Frobenius.} 
Since $F:W_{r+1}\Omega_R^n\to W_r\Omega_R^n$ does   
			not commute with $d$, by a theorem of Illusie \cite{illusie},  
			$dF=p\,Fd$ on $W_{r+1}\Omega_R^n$ for $n\ge 1$, the operator 
$\mathbf{H}$ cannot commute with $F$.
 We impose the Frobenius compatibility 
			\begin{equation}
	F\circ\mathbf{H}_i^{(r+1)}=p\cdot\mathbf{H}_i^{(r)}\circ F:\quad W_{r+1}\Omega_R^i  
				\longrightarrow W_r\Omega_R^{i-1}. 
			\end{equation}
			
\item \textit{Compatibility with Verschiebung.} Dually, using $FV=p\cdot\mathrm{id}$, we  
			additionally impose the Verschiebung compatibility 
			\begin{equation}
		\mathbf{H}_i^{(r+1)}\circ V=p\cdot V\circ\mathbf{H}_i^{(r)}:\quad 
				W_r\Omega_R^i \longrightarrow W_{r+1}\Omega_R^{i-1}.
			\end{equation}
	Note that this serves as an additional axiom instead of a consequence of (2): 
from $FV=p\cdot\mathrm{id}$  
one cannot derive (3) from (2), since knowing that two maps agree after composing with $F$  
does not imply that the maps agree once $F$ has a nontrivial kernel, which is the  
generic situation on the de Rham-Witt pro-complex. 
			
\item \textit{Compatibility of the projection.} 
$\pi^{*,(r)}$ commutes with $F$ and $V$, $F\pi^{(r+1)}=\pi^{(r)}F$ 
and $V\pi^{(r)}=\pi^{(r+1)}V$. 
It also commutes with the restriction $R:W_{r+1}\Omega^\bullet_R\to W_r\Omega^\bullet_R$, 
$R\pi^{(r+1)}=\pi^{(r)}R$. 
  We do not assume here that $F$ and $V$ act on the cohomology $H^*(W_r\Omega_R^\bullet)$ 
as ordinary endomorphisms: since $dF=pFd$, the map  
$F$ preserves cycles but does not in general preserve boundaries integrally. 
  Thus, it does not need to induce a well-defined endomorphism of $H^*(W_r\Omega_R^\bullet)$ 
in the naive sense, and the  
same caution applies to $V$. This structure is closer to modules over the Raynaud ring rather
than to ordinary chain complexes with commuting operators. 
			
\item \textit{Grading.} 
$\mathbf{H}_i^{(r)}(W_r\Omega_R^i)\subseteq W_r\Omega_R^{i-1}$ for all  
			$i$, $r$, and $\mathbf{H}_0^{(r)}=0$.
		\end{enumerate}
\end{definition}

In this paper, a \emph{torsion Hodge homotopy operator} means a family satisfying 
all axioms of Definition \ref{bendera}, axiom (1) being read in the strict form 
$d|_{\mathrm{im}\,\pi}=0$. By Corollary \ref{corempty} no such family exists for 
$R=k[x]$ at Witt level $\ge 2$. The operator constructed below for $R=k[x]$ 
satisfies the chain-homotopy identity of axiom (1) only in the weaker form of Definition 
\ref{defretraction} (retraction onto a minimal subcomplex,
 whose differential vanishes only modulo $p$), and satisfies (2), (3) and (4) 
 not in two families of interface weights (Proposition \ref{propaxioms}). 
By Theorem \ref{thmkxdomino} and Proposition \ref{propnorepair} no additive homotopy 
for the projection $\pi_M$ satisfies (2)-(3) at the interface weights. 
We call it a \emph{torsion Hodge homotopy retraction onto a minimal subcomplex}. 
For a general smooth $\mathbb{F}_p$-algebra no such operator is constructed in this paper 
(see Remark \ref{qgeneral}). 
	
\begin{remark}
\label{remrole}

Let us discuss the role of Definition \ref{bendera}, a non-formality phenomenon.  
Definition \ref{bendera} describes an idealized object. 
 It asks that $W_r\Omega^\bullet_R$ be formal as a complex of $W_r(\mathbb F_p)$-modules, 
in the strong sense of a strict projection onto cycle representatives of cohomology, 
with twisted compatibilities with $F$, $V$, $R$. Formality of this kind fails already for 
the two-term complex $W_r(k)\xrightarrow{\,p\,}W_r(k)$, $r\ge 2$. Every element of degree one 
is a cycle, $H^1=W_r(k)/p\cong k$ has exponent $p$, and an additive section $k\to W_r(k)$ 
of the reduction map would send a generator to an element killed by $p$. I.e., 
to $p^{r-1}W_r(k)\subseteq pW_r(k)$, which is zero in $H^1$ 
(for $k=\mathbb F_p$: $\mathbb Z/p^r\to\mathbb Z/p$ has no additive section). 
 Thus, the emptiness of the strict axioms (Corollary \ref{corempty}) is not a general 
 Hodge-theoretic phenomenon, but a non-formality one over $\mathbb Z/p^r$.
  The specific thing for $k[x]$ is that this complex occurs in weight $p$ of 
 $W_r\Omega^\bullet_{k[x]}$. We therefore regard the retraction onto a minimal subcomplex 
(see Definition \ref{defretraction}) as the central object. Definition \ref{bendera}  
 describes an object relative to which its defects are measured: 
the strict form of (1) at levels $\ge 2$, and the twisted compatibilities (2)-(4) 
at the interface weights (Proposition \ref{propaxioms}). 
Note that we do not assume axioms (2)-(3) to be canonical (see Remark \ref{remtwist}). 
\end{remark}

\subsubsection{Compatibility of $\mathbf H$ with $R$.}

Axiom (4) imposes the compatibility $R\pi^{(r+1)}=\pi^{(r)}R$ on $\pi$ 
but not compatibility of $\mathbf H$ with the restriction maps $R$. 
The definition does not require $R\mathbf H^{(r+1)}=\mathbf H^{(r)}R$. 
In contrast, Definition \ref{defretraction} does, and the operator of Proposition 
\ref{propweightcontraction} satisfies it. This our omission is deliberate: 
all proven statements related to Definition \ref{bendera} 
(in particular Corollary \ref{corempty}, which uses axiom only (1)) 
do not use such a compatibility.

\begin{remark}
\label{remtwist}

A caution on operator order must precede any justification of conditions (2)-(3). 
Applying $F$ to the chain homotopy identity at level $r+1$, 
evaluated on $\omega\in W_{r+1}\Omega_R^i$,  
produces a term $F\bigl(d(\mathbf H_i^{(r+1)}\omega)\bigr)$, 
which is a case of the composite $Fd$.   
		Illusie identity \cite{illusie} is $dF=p\,Fd$. 
It enables us to replace $d(Fz)$ by $p\,F(dz)$ with $F$. 
but it does not help us to simplify $F(dz)$, and $Fd\neq dF$ as operators. 
  This can be seen at the bottom Witt level  
$W_1\Omega_R^\bullet=\Omega^\bullet_{R/\mathbb F_p}$. For the Teichm\"uller lift 
$[x]\in W_2(R)$ one has $F(d[x])=x^{p-1}dx$, while $dF([x])=d(x^p)=p\,x^{p-1}dx=0$ in the 
$\mathbb F_p$-vector space $\Omega_R^1$. 
 The relation $dF=pFd$ holds here since 
both sides vanish while $Fd$ does not. 
 A derivation that substitutes one composite for  
the other is therefore invalid, and conditions (2)-(3) need a different justification.  
		
The correct comparison pairs the level-$(r+1)$ computation with the level-$r$ identity applied  
to $F\omega\in W_r\Omega_R^i$, where the substitution 
		$d(F\omega)=p\,F(d\omega)$ does apply 
		\begin{align}
	Fd\,\mathbf H_i^{(r+1)}\omega+F\mathbf H_{i+1}^{(r+1)}(d\omega)&=F\omega-\pi^{(r)}
			(F\omega), 
			\label{eqtwist-A}
			\\
	d\,\mathbf H_i^{(r)}(F\omega)+p\,\mathbf H_{i+1}^{(r)}\bigl(F(d\omega)\bigr)
			&=F\omega-\pi^{(r)}(F\omega), 
			\label{eqtwist-B}
		\end{align}
		the first obtained by applying $F$ to identity (1) at level $r+1$ and using 
	$F\pi^{(r+1)}=\pi^{(r)}F$ (axiom (4)), and 
the second by applying identity (1) at level $r$ to $F\omega$ and substituting $d(F\omega)=pF 
		(d\omega)$. Subtracting, we obtain 
		\begin{equation}
			\label{eqtwist-star}
			Fd\,\mathbf H_i^{(r+1)}\omega-d\,\mathbf H_i^{(r)}(F\omega)
	=p\,\mathbf H_{i+1}^{(r)}\bigl(F(d\omega)\bigr)-F\mathbf H_{i+1}^{(r+1)}(d\omega),
		\end{equation}
	and using axioms (1), (4) and the Illusie relation, no matter how 
$\mathbf H$ interacts with $F$.  
		
\subsubsection{Levels and codomains.} 

For $\omega\in W_{r+1}\Omega^i_R$ every term of \eqref{eqtwist-A}, 
\eqref{eqtwist-B} and \eqref{eqtwist-star} belong to $W_r\Omega^i_R$. 
The routes are (the Witt level is changed only by $F$, and $d$, $\mathbf H$ preserve it) the following: 
 for $Fd\,\mathbf H_i^{(r+1)}\omega$ we have
 $W_{r+1}\Omega^i\xrightarrow{\mathbf H}W_{r+1}\Omega^{i-1}
\xrightarrow{d}W_{r+1}\Omega^{i}\xrightarrow{F}W_r\Omega^i$, 
for $F\mathbf H_{i+1}^{(r+1)}d\omega$: 
$W_{r+1}\Omega^i\xrightarrow{d}W_{r+1}\Omega^{i+1}\xrightarrow{\mathbf H}W_{r+1}\Omega^{i}\xrightarrow{F}W_r\Omega^i$, 
for $d\,\mathbf H_i^{(r)}F\omega$: 
 $W_{r+1}\Omega^i\xrightarrow{F}W_r\Omega^{i}\xrightarrow{\mathbf H}
W_r\Omega^{i-1}\xrightarrow{d}W_r\Omega^i$, 
for $p\,\mathbf H_{i+1}^{(r)}Fd\omega$: 
 $W_{r+1}\Omega^i\xrightarrow{d}W_{r+1}\Omega^{i+1}\xrightarrow{F}W_r\Omega^{i+1}\xrightarrow{\mathbf H}W_r\Omega^{i}\xrightarrow{p}W_r\Omega^i$. 
 In particular, the identity $Fd\,\mathbf H_i^{(r+1)}=d\,\mathbf H_i^{(r)}F$ 
obtained below is an identity of maps $W_{r+1}\Omega^i_R\to W_r\Omega^i_R$, 
and condition (2) is an identity of maps $W_{r+1}\Omega^i_R\to W_r\Omega^{i-1}_R$.

\subsubsection{Domains and codomains of the displayed equations, 
checked against Definition \ref{bendera}.} 

Equations \eqref{eqtwist-A}, \eqref{eqtwist-B} and \eqref{eqtwist-star} 
are identities in $\mathrm{Hom}(W_{r+1}\Omega^i_R,W_r\Omega^i_R)$, 
evaluated at $\omega\in W_{r+1}\Omega^i_R$. 
Equation \eqref{eqtwist-A} applies $F:W_{r+1}\Omega^i_R\to W_r\Omega^i_R$ 
to axiom (1) at level $r+1$ in degree $i$ 
(a map $W_{r+1}\Omega^i_R\to W_{r+1}\Omega^i_R$) 
and uses axiom (4) in the form 
$F\pi^{(r+1)}\omega=\pi^{(r)}F\omega\in W_r\Omega^i_R$. 
Equation \eqref{eqtwist-B} applies axiom (1) at level $r$ 
in degree $i$ to the element $F\omega\in W_r\Omega^i_R$ 
and then the relation $d(F\omega)=pF(d\omega)$, 
which is an identity of maps $W_{r+1}\Omega^i_R\to W_r\Omega^{i+1}_R$ on both sides.  
Every composite occurring is one of the four routes above. 
Note that we do not use $\mathbf H$ at a level different from the level of its argument
(after applying $F$ the level is $r$, and $\mathbf H^{(r)}$ is used), 
and the restriction $R$ does not occur in these equations. 
		
If condition (2) holds in degree $i+1$, i.e., 
$F\mathbf{H}_{i+1}^{(r+1)}=p\,\mathbf{H}_{i+1}^{(r)}F$,
then the right-hand side of \eqref{eqtwist-star} vanishes and the identity collapses to
\begin{equation}
	Fd\,\mathbf H_i^{(r+1)}=d\,\mathbf H_i^{(r)}F.
\end{equation}
This is derived without cancelling any factor of $p$, using only axioms (1), (4) 
and the Illusie relation in its allowed direction. 
 One cannot recover it by applying $d$ to condition (2) in degree $i$ and cancelling $p$, 
since multiplication by $p$ is generally not injective at finite Witt levels.  

Note that we do not claim that (2)-(3) are the unique compatibility consistent with axiom (1). 
Conditions (2)-(3) are additional structural requirements. 
We cannot provide here any intrinsic justification of (2)-(3).  
 They are the simplest twisted analogues of the relations $F\mathbf H=\mathbf HF$, 
$\mathbf HV=V\mathbf H$ compatible with $dF=pFd$ and $Vd=pdV$, and are kept to 
to show which compatibilities the weight contraction of Subsection \ref{sseckx} has.
  Since the axioms are empty for $k[x]$ already at the level  
of axiom (1) (see Corollary \ref{corempty}), the failure of (2)-(3) is not the 
only obstruction (not an intrinsic obstruction related to a Frobenius-compatible homotopy).

At $r=1$, the target $W_1\Omega_R^{i-1}=\Omega_R^{i-1}$ is an $\mathbb F_p$-vector space, 
on which multiplication by $p$ is identically zero. Condition (2) therefore leads to  
		\begin{equation}
			F\circ\mathbf H_i^{(2)}=0,
		\end{equation}
i.e., the image of the level-two operator belongs to 
$\ker\bigl(FW_2\Omega_R^{i-1}\to W_1\Omega_R^{i-1}\bigr)$. 
This is a consequence of (2). 
It reflects that the $p$-twist distinguishing $\mathbf H$ from an untwisted homotopy  
dissapeares at the very bottom of the Witt tower, where $p$  acts as zero. 
It is not related how $F$ acts on $W_1\Omega_R^{i-1}$ but 
 it constrains where $\mathbf H_i^{(2)}$ may be mapped.  
The kernel of $F$ at level two is generally large. It contains, for instance,  
$VW_1\Omega_R^{i-1}$. This leaves space for $\mathbf H_i^{(2)}$  
to remain a contraction onto a complex of cohomology representatives.
\end{remark}
	
Another test of conditions (2)-(3) compares 
$(d\mathbf H^{(r+1)}+\mathbf H^{(r+1)}d)\circ V$ computed in two ways.
 Thus, we keep apart here the two composites of $d$ and $V$. 
 Since $R$ is an $\mathbb F_p$-algebra, 
multiplication by $p$ on Witt vectors equals $V\circ F$, so that $V(1)=VF(1)=p\cdot1$ in
$W_{r+1}(R)$. Setting $x=1$ in the twisted Leibniz rule $V(x\,dy)=V(x)\,dV(y)$, valid in any
Witt complex in the sense of Bloch-Deligne-Illusie, therefore gives the identity
	\begin{equation}
		V\circ d\;=\;p\,d\circ V, 
	\end{equation}
on the de Rham-Witt complex. The reversed identity $d\circ V=p\,V\circ d$ is by contrast
false: combined with $Vd=pdV$ it would give $(1-p^2)\,dV=0$. Since $p$ is topologically
nilpotent in $W_r(k)$, $1-p^2$ is a unit, thus this would lead to $dV=0$ identically,
whereas $dV(a[x]^j)$, $p\nmid j$,
is a basis element of $W_{r+1}\Omega^1_{k[x]}$ 
(Section \ref{sseckx}), hence nonzero. A derivation of a
contradiction between axioms (1) and (3) contructed on $dV=pVd$ therefore does not apply to 
Definition \ref{bendera}, and no contradiction follows from it. 
	
The valid relation $Vd=pdV$ does, however, produce a constraint. Apply $V$ to the
chain homotopy identity (1) at level $r$, evaluated on $\omega$. Using
$Vd\,\mathbf H^{(r)}\omega=p\,dV\mathbf H^{(r)}\omega=d\bigl(\mathbf H^{(r+1)}V\omega\bigr)$
by condition (3), and $V\pi^{(r)}=\pi^{(r+1)}V$ by condition (4), and comparing the result
with identity (1) at level $r+1$ evaluated on $V\omega$, one finds the untwisted relation
	\begin{equation}
		\mathbf H^{(r+1)}(dV\omega)\;=\;V\,\mathbf H^{(r)}(d\omega), 
	\end{equation}
for every $\omega$ at which conditions (3) and (4) apply. This is a consequence of the
axioms. In the $k[x]$ model of Section \ref{sseckx} it holds on 
every basis element except at the edge weights of Theorem \ref{thmkxdomino}, where conditions
(3) and (4) fail for the weight contraction and the projection $\pi_{M_r}$, 
and there is no contradiction. 
Beyond this, we do not establish any compatibility between $\mathbf H$, $d$, and $V$ 
 by formal algebra.  

An operator $\mathbf{H}$ provides a homotopy retraction of each $W_r\Omega_R^\bullet$ onto  
a chosen model for its cohomology, compatibly across Witt levels in the twisted sense above.  
We use the notion ``homotopy retraction'' instead of ``strong homotopy retract''. 
The latter term  also requires conventionally the side conditions 
$H^2=0$, $H\pi=0$, $\pi H=0$, which we do not impose or verify here. 
 Note that this is not $\mathbb Z_p$-linear, 
analogue of the classical harmonic Hodge projection, but 
 it is a torsion, i.e., $W_r(\mathbb F_p)$-linear. 
	
\subsection{Torsion de Rham-Witt splittings}
\label{ssecsplit}

We avoid the term ``Hodge-Tate decomposition'' for the notion below, 
since that phrase already  
has an established and different meaning in $p$-adic Hodge theory. 
We call it instead a \emph{torsion de Rham-Witt splitting}. 
We also distinguish notationally between the abstract  
cohomology $H^i(W_r\Omega_R^\bullet)$ and a chosen submodule of cycle representatives  
$\mathcal{H}_r^i\subseteq Z^i(W_r\Omega_R^\bullet)$ mapping isomorphically to it, 
since the two play different roles below and $F$, $V$ change the Witt level.  

\begin{definition}
\label{defsplitting} 
The de Rham-Witt pro-complex $(W_\bullet\Omega_R^\bullet,d,F,V)$ admits a 
\emph{torsion de Rham-Witt splitting} if, for every $r\ge 1$, 
there are $W_r(\mathbb F_p)$-submodules   
$\mathcal{H}_r^i\subseteq Z^i(W_r\Omega_R^\bullet)$, $i\ge 0$, 
mapping isomorphically onto the  cohomology, 
$\mathcal{H}_r^i\xrightarrow{\ \sim\ }H^i(W_r\Omega_R^\bullet)$, 
giving an isomorphism in the derived category 
(this isomorphism is not an independent requirement: 
it is a consequence of conditions (3) and (4) below by Proposition \ref{propchain} (2)) 
		\begin{equation}
			W_r\Omega_R^\bullet\simeq\bigoplus_{i\ge 0}\mathcal{H}_r^i[-i],
		\end{equation}
		such that 
		
(1) Each $\mathcal{H}_r^i$ is a direct summand of the $W_r(\mathbb F_p)$-module 
$W_r\Omega_R^i$, sitting in degree $i$. 
		
(2) The operators $F$ and $V$ carry these submodules to one another across Witt levels,
\begin{equation}
F(\mathcal{H}_{r+1}^i)\subseteq\mathcal{H}_r^i,\quad V(\mathcal{H}_r^i)\subseteq 
			\mathcal{H}_{r+1}^i,
		\end{equation}
instead of preserving a single $\mathcal{H}_r^i$: 
$F$ lowers and $V$ raises the Witt level, thus  
a level-preserving condition such as $F(\mathcal{H}_r^i)\subseteq\mathcal{H}_r^i$ 
would not even be well defined.
		
(3) The differential vanishes on each summand, i.e., $d|_{\mathcal{H}_r^i} = 0$.
		
(4) The splitting is induced by a torsion Hodge homotopy operator $\mathbf{H}$ in the sense of   
Definition \ref{bendera}, so that $\mathrm{id}=d\mathbf{H}+\mathbf{H}d+\pi$, with $\pi^{(r)}$  
the projection onto $\mathcal{H}_r^\bullet$.
	\end{definition}
	
The chain-level content of Definition \ref{defsplitting} is reflected in the following 
\begin{proposition}
\label{propchain}
Let $\pi=\pi^{(r)}$ be an additive idempotent chain map of $W_r\Omega^\bullet_R$ 
whose image $\mathcal H^\bullet_r=\pi(W_r\Omega^\bullet_R)$ 
satisfies $d|_{\mathcal H_r^\bullet}=0$, and let $\mathbf H$ satisfy 
$\mathrm{id}=d\mathbf H+\mathbf Hd+\pi$. Then:
		\begin{enumerate}

\item $\mathcal H_r^i\subseteq Z^i(W_r\Omega^\bullet_R)$ and the quotient map restricts 
to an isomorphism $\mathcal H_r^i\xrightarrow{\sim}H^i(W_r\Omega^\bullet_R)$;
			
\item the inclusion $\mathcal H_r^\bullet\hookrightarrow W_r\Omega_R^\bullet$ and 
$\pi:W_r\Omega_R^\bullet\to\mathcal H_r^\bullet$ are mutually inverse chain homotopy 
equivalences. The image complex $\mathcal H_r^\bullet$ has zero differential 
by hypothesis, so it is the direct sum of its shifted terms $\mathcal H_r^i[-i]$, 
and hence $W_r\Omega^\bullet_R\simeq\bigoplus_i\mathcal H_r^i[-i]$ 
in the derived category of $W_r(\mathbb F_p)$-modules;
			
\item $W_r\Omega_R^i=\mathcal H_r^i\oplus\ker\pi^i$ as $W_r(\mathbb F_p)$-modules;

\item if, moreover, $F\pi^{(r+1)}=\pi^{(r)}F$, $V\pi^{(r)}=\pi^{(r+1)}V$  
and $R\pi^{(r+1)}=\pi^{(r)}R$ (axiom (4) of Definition \ref{bendera}), 
then $F(\mathcal H_{r+1}^i)\subseteq\mathcal H_r^i$, 
$V(\mathcal H_r^i)\subseteq\mathcal H_{r+1}^i$ and 
$R(\mathcal H_{r+1}^i)\subseteq\mathcal H_r^i$.
\end{enumerate}
\end{proposition}

\begin{proof}

(1) $\mathcal H^i_r\subseteq Z^i$ since $d|_{\mathcal H}=0$. If $z\in Z^i$ then 
$z-\pi z=d\mathbf Hz+\mathbf Hdz=d\mathbf Hz\in B^i$, so $z$ and $\pi z\in\mathcal H^i$ 
have the same class: the map is surjective. If $h\in\mathcal H^i$ and $h=db$, 
then $h=\pi h=\pi db=d\pi b=0$ since $\pi$ is a chain map and $d|_{\mathcal H}=0$:  
the map is injective. 

(2) \emph{Sign convention:} a chain homotopy between chain maps $f$, $g$ 
is a map $h$ with $dh+hd=f-g$. Here $f=\mathrm{id}$, $g=\mathrm{incl}\circ\pi$, 
$h=\mathbf H$ (with the opposite sign convention replace $\mathbf H$ by $-\mathbf H$). 
$\pi\circ\mathrm{incl}=\mathrm{id}_{\mathcal H}$ since $\pi$ is idempotent with image 
$\mathcal H$, and $\mathrm{incl}\circ\pi=\mathrm{id}-(d\mathbf H+\mathbf Hd)$ 
is chain homotopic to the identity. 
 A complex with zero differential is the direct sum of its shifted terms. 
 The zero differential on $\mathcal H_r^\bullet$ is the hypothesis $d|_{\mathcal H}=0$. 
 The derived-category splitting in (2) is a consequence of the chain-level data. 
But it is not an evidence that such data exist. 

(3) is idempotence of $\pi$. 

(4) If $x=\pi x\in\mathcal H_{r+1}^i$ then $Fx=F\pi x=\pi Fx\in\mathcal H_r^i$. 
The same for $V$ and $R$.
\end{proof}
	
By Proposition \ref{propchain}, in Definition \ref{defsplitting} the isomorphism 
$\mathcal H_r^i\cong H^i$, the splitting in the derived category, 
the direct-summand property and the level-changing conditions (2) (for $F$ and $V$) 
are consequences of a chain-level homotopy identity (4) together with $d|_{\mathcal H}=0$ 
and the chain-level compatibilities $F\pi=\pi F$, $V\pi=\pi V$.  
 They are checked on cycles, and are not inferred from an abstract isomorphism 
of cohomology groups. 
 The conditions $d|_{\mathcal H}=0$ and the chain-level compatibilities of $\pi$ with $F$, 
$V$ (and $R$) are independent requirements 
(the compatibility with $R$ was added to axiom (4) of Definition \ref{bendera} 
so that item (4) of Proposition \ref{propchain} refers to the definition as written). 
Conversely, a decomposition of the underlying graded modules, an abstract isomorphism 
$W_r\Omega^\bullet_R\simeq\bigoplus H^i[-i]$ in the derived category, 
and a chain-level contraction onto a specified subcomplex are not equivalent. 
 The first two do not produce a homotopy $\mathbf H$, submodules of cycles, 
or any compatibility with $F$, $V$, $R$ 
(and $F$, $V$ do not even induce endomorphisms of cohomology in the naive sense, as $dF=pFd$).
 Lemma \ref{lemdominoobstruction} uses the weakest consequence, 
item (1) of Proposition \ref{propchain}: already the existence of a submodule of cycle 
representatives mapping isomorphically onto $H^1$ fails for $k[x]$, $r\ge 2$.

In Cartier \cite{cartier} we find the classical 

\begin{proposition}
\label{propcartier-unconditional}
For any smooth $k$-algebra $R$ over a perfect field $k$ of characteristic $p$ 
 (with no lifting assumed) there is a canonical isomorphism
		\begin{equation}
			C^{-1}:\Omega^i_{X^{(1)}/k}\xrightarrow{\ \sim\ }
			\mathcal{H}^i\!\left(F_{X/k,*}\,\Omega^\bullet_{X/k}\right), 
		\end{equation}
where $X=\operatorname{Spec}R$, $X^{(1)}$ is the Frobenius twist of $X$ over $k$,
and $F_{X/k}:X\to X^{(1)}$ is the relative Frobenius.
 \end{proposition}

Since $k$ is perfect, $k\cong k^{(1)}$ canonically. This identifies the base  
field with its Frobenius twist. However, it does not canonically identify 
the $k$-scheme $X^{(1)}$ with $X$ for general $X$. Thus, we keep the Frobenius twist  
notation $X^{(1)}$ (and $\Omega^i_{X^{(1)}/k}$) in this paper.
 This concerns the bottom Witt level $W_1\Omega_R^\bullet=\Omega^\bullet_{R/k}$.  
	
\subsection{The \texorpdfstring{$k[x]$}{k[x]} computation: a domino obstruction}
	\label{ssecdomino}
	\label{sseckx}
Definition \ref{bendera} and the splitting target of Definition \ref{defsplitting} above 
are stated in general. We now test them against the simplest positive-dimensional example, 
$R=k[x]$, where everything can be made completely explicit. 
 The result is sharper than a counterexample: a contraction exists, 
but its target is maked to be smaller than a splitting onto cohomology representatives, 
and the shortage can be interpreted in terms of Ekedahl theory of dominoes \cite{ekedahl} 
(in the sense explained below).

\subsubsection{The weight decomposition}

Let $k$ be perfect, $p>2$, and $R=k[x]$. First, let us mention Where $p>2$ is used.
 The proofs of Lemma \ref{lemdominoobstruction}, Theorem \ref{thmkxdomino} 
and Proposition \ref{propweightpres} use only the coefficient facts (CF1)-(CF4) 
of Remark \ref{remobstructions}, which hold for $p=2$ as well. 
 The hypothesis $p>2$ is an assumption inherited from the quoted coordinate formulas 
and from Theorem \ref{thmtr}, which we have not rechecked for $p=2$. 
 Thus, note that we make no claim about $p=2$. Following Illusie \cite{illusie} 
(see also Hesselholt \cite{hesselholt1}, whose  $p$-typical curve computations are 
closer to the basis used here than \cite{hmwitt}), $W_r\Omega_R^\bullet$ has the basis
	\begin{align*}
		&W_r\Omega_R^0:\ a\,[x]^j,\ j\ge 0,\ a\in W_r(k),\\
		&V^s(a[x]^j),\ 1\le s\le r-1,\ p\nmid j,\ a\in W_{r-s}(k),\\
		&W_r\Omega_R^1:\ b\,[x]^{j-1}d[x]=:b\,e_j,\ j\ge 1,\ b\in W_r(k),\\
		&dV^s(b[x]^j),\ 1\le s\le r-1,\ p\nmid j,\ b\in W_{r-s}(k).
	\end{align*}
Assign weight $j$ to $[x]^j$ and $e_j$, and weight $j/p^s$ to $V^s(a[x]^j)$ and
	$dV^s(b[x]^j)$. the operators act weight-homogeneously,
	\begin{equation}
d(a[x]^j)=ja\,e_j,\qquad d(V^s(a[x]^j))=dV^s(a[x]^j), \quad \text{weight preserved},  
	\end{equation}
	\begin{align*}
&F(a[x]^j)=F(a)[x]^{pj},\quad F(b\,e_j)=F(b)\,e_{pj},\\ 
&F(V^s(\cdot))=pV^{s-1}(\cdot), \; 
F(dV^s(\cdot))=dV^{s-1}(\cdot), \quad \text{weights}\times p, 
	\end{align*}
	\begin{equation*}
V(b\,e_{pm'})=V(b)\,e_{m'},\qquad V(dV^s(\cdot))=p\,dV^{s+1}(\cdot), 
\; \text{weights}\times p^{-1}. 
	\end{equation*}
The two non-obvious identities follow respectively from $e_{pm'}=F(e_{m'})$ together with
the projection formula $V(xF\omega)=V(x)\omega$, and from $V(dz)=V(1)dV(z)$ together with
$V(1)dV^{s+1}(y)=d(V(1)V^{s+1}(y))=d(pV^{s+1}(y))$. 
  For $p\nmid j$ one also gets $V(b\,e_j)=(p/j)\,dV(b[x]^j)$, 
checked by applying $F$. Both sides give $p\,b\,e_j$
 using $FdV=d$ and $d(b[x]^j)=jb\,e_j$.  
 $F$ is injective on the weight-$j/p$ summand of $W_{r+1}\Omega^1_R$   
 in the coordinate $b$ it is $b\mapsto jb$, bijective zince $j$ is a unit 
 (see the proof of Proposition \ref{propfk}).  
	
We mention here the relation between $V$ and $d$ used above. Setting $x=1$ in the twisted 
Leibniz rule $V(x\,dy)=V(x)\,dV(y)$ gives $Vd=V(1)\cdot dV$. Since $R$ is an 
$\mathbb F_p$-algebra one has $V(1)=p\cdot1$ in $W_{r+1}(R)$. Multiplication by $p$ on the
Witt vectors of an $\mathbb F_p$-algebra equals $V\circ F$. Thus,  
\begin{equation}
	V\circ d=p\,d\circ V.
	\end{equation}
The reversed composite admits no such 
simplification, $d\circ V\neq p\,V\circ d$, as it is discussed following Remark \ref{remtwist}.

\subsubsection{Operators in coordinates}
\label{tonda1}   

We use the following single notation in this Subsection.  
An element is written at a level $\rho\ge 1$, $d$ acts within level $\rho$, 
$F$ and $R$ map level $\rho$ to level $\rho-1$, $V$ maps level $\rho$ to level $\rho+1$. 
  Coefficients: $W_\rho(k)$ for $a[x]^j$ and $b\,e_j$; $W_{\rho-s}(k)$ for the terms 
$V^s(a[x]^j)$, $dV^s(b[x]^j)$ ($1\le s\le\rho-1$, $p\nmid j$). Here $\sigma$ is the 
Frobenius of $W(k)$ (the identity if $k=\mathbb F_p$), $V(a)=p\sigma^{-1}(a)$ on Witt vectors 
of $k$, $V^0(y)=y$, and $W_0(k)=0$. In the column of $F$ and $R$ the stated coefficient group 
is the one at level $\rho-1$ after reduction.

For the element $a[x]^j$, $j\ge 1$ of weight $j$, we have  $d=ja\,e_j$, 
      $F=\sigma(a)[x]^{pj}$,  $V=V(a)[x]^{j/p}$ if $p\mid j$; $V=V(a[x]^j)$  
($s=1$ basis element) if $p\nmid j$,  $R=R(a)[x]^j$. 
For $a\in W_\rho(k)$ of weight zero, $d=0$,  $F=\sigma(a)$,  $V=V(a)$, $R=R(a)$. 
For $V^s(a[x]^j)$ of weight $j/p^s$,  $d=dV^s(a[x]^j)$  $F=pV^{s-1}(a[x]^j)$, 
$V=V^{s+1}(a[x]^j)$, $R=V^s(R(a)[x]^j)$, $0$ if $s=\rho-1$.  
For $b\,e_j$, $j\ge 1$ of weight $j$,  $d=0$,  $F=\sigma(b)\,e_{pj}$, 
$V=V(b)\,e_{j/p}$ if $p\mid j$; $V=(p/j)\,dV(b[x]^j)$ if $p\nmid j$  $R=R(b)\,e_j$. 
For $dV^s(b[x]^j)$ of weight $j/p^s$,  $d=0$, $F=s=1$: $j\,b\,e_j$; $s\ge 2$: 
$dV^{s-1}(b[x]^j)$, $V=p\,dV^{s+1}(b[x]^j)$, $R=dV^s(R(b)[x]^j)$, $0$ if $s=\rho-1$. 
	
For coefficient for $F$ on $V^s(a[x]^j)$ with $a\in W_{\rho-s}(k)$ the result 
$pV^{s-1}(a[x]^j)$ is at level $\rho-1$ with coefficient group 
$W_{(\rho-1)-(s-1)}(k)=W_{\rho-s}(k)$. 
 For $V$ the result $V^{s+1}(a[x]^j)$ is at level  
$\rho+1$ with coefficient group $W_{(\rho+1)-(s+1)}(k)=W_{\rho-s}(k)$. 
 These are the identities $FV=p$, $FdV=d$, $Vd=pdV$, $V(xFy)=V(x)y$ 
of the Witt complex applied to the basis. 
 They are the basis formulas of Illusie, \cite{illusie}. 

In this Subsection above, let us mention here the previous results we cite from 
the literature and our new derived results.   

 \emph{We use the following:} 
from Illusie \cite{illusie}, 
the description of the de Rham-Witt complex of a polynomial algebra by integral 
and fractional weights, (see Subsection \ref{tabquoted}, (Q5b)). 
 It says that $W_r\Omega^0_R$ and $W_r\Omega^1_R$ are the direct sums of the weight 
spaces described above, each isomorphic, as an abelian group, to $W_\rho(k)$ 
via the coordinate $a$ (respectively, $b$), 
  where $e_j:=[x]^{j-1}d[x]$ and $V^s(a[x]^j)$, $dV^s(b[x]^j)$ 
are as in the basis (in $V^s(a[x]^j)$ the coefficient $a$ belong to $W_{r-s}(k)$, 
the element $a[x]^j$ is taken at level $r-s$, and $V^s$ raises the level to $r$). 

\emph{Derived in this paper:} 
starting from the Witt-complex identities $FV=p$, $FdV=d$, $dF=pFd$, $Vd=pdV$, 
$V(xF(y))=V(x)y$, the multiplicativity of $F$ and $R$, $F[x]=[x]^p$, and 
$d[x]^j=j[x]^{j-1}d[x]$,  each case of the operators given above, 
as well as all what follows below 
  (the cohomology, $\mathbf H$, $\pi_{M_r}$, the proofs of Propositions 
\ref{propweightcontraction}, \ref{propaxioms}, 
\ref{propweightpres}, \ref{propfk} and of Theorem \ref{thmkxdomino}) is derived here from 
the basis above, for every odd $p$, every $r\ge 1$ and every 
perfect field $k$.  

\subsection{Cohomology}

The weight decomposition splits $W_r\Omega_R^\bullet$ into a
	direct sum of subcomplexes indexed by weight. 
Weight zero gives $W_r(k)$ in degree zero with
	$d=0$. Each fractional weight $j/p^s$ ($1\le s\le r-1$, $p\nmid j$) gives an acyclic 
	complex $W_{r-s}(k)\xrightarrow{\ \mathrm{id}\ }W_{r-s}(k)$, via $V^s(b[x]^j)\mapsto
	dV^s(b[x]^j)$. Each integral weight $j\ge 1$ gives  
$W_r(k)\xrightarrow{\ \cdot j\ }W_r(k)$,
	acyclic if $p\nmid j$, while for $j=p^vj'$ ($v\ge 1$, $p\nmid j'$) it contributes
	$\ker(p^v)=p^{r-v}W_r(k)$ to $H^0$ and $W_r(k)/p^v$ to $H^1$. Hence, 
\begin{equation}
	\begin{gathered}
	H^0(W_r\Omega_R^\bullet)=W_r(k)\oplus\bigoplus_{p\mid j}p^{r-v_p(j)}W_r(k)\,[x]^j,\\
	H^1(W_r\Omega_R^\bullet)=\bigoplus_{p\mid j}\bigl(W_r(k)/p^{v_p(j)}\bigr)e_j,
	\end{gathered}
	\end{equation}
(for $v_p(j)\ge r$ both summands at weight $j$ are to be read as $W_r(k)$),  
consistent with crystalline cohomology of $\mathbb A^1$ computed from the smooth lift
$W_r(k)[x]$. 
 Write $A_r$ for the sum of the fractional-weight and prime-to-$p$ integral-weight
pieces (the acyclic part) and $M_r$ for the weight zero piece together with the
$p$-divisible integral weights (the minimal part). 
  Thus, $W_r\Omega_R^\bullet=A_r\oplus M_r$. 
On $M_r$, $d=p^v\cdot(\text{unit})$ with $v\ge 1$, thus $d(M_r)\subseteq pM_r$: 
$M_r$ is a minimal subcomplex in the usual sense. 
  We interpret the residual two-term complex $W_r(k)\xrightarrow{p^v}W_r(k)$ attached 
 to each weight-$p^vj'$ piece of $M_r$ as the corresponding domino datum in the sense 
 of Illusie-Raynaud-Ekedahl \cite{ekedahl}. 

 We distinguish three objects this interpretation involves: 

(a) the two-term complex $W_r(k)\xrightarrow{p^v\cdot(\text{unit})}W_r(k)$ 
appearing in the $k[x]$ calculation above; 

(b) the residual differential, which is Bockstein-type data mentioning the
	domino $p$-adic valuation $v$; 

(c) the standard domino objects of the Illusie-Raynaud-Ekedahl
slope spectral sequence theory \cite{ekedahl}, defined intrinsically on $W\Omega_R^\bullet$
instead of via this particular weight basis.

Objects (a) and (b) are the goals of our computations.  
(c) is the general theory in which we interpret them 
(compare it to a two-term complex of Ekedahl domino). 
	
\subsubsection{Complexes structured by weight}
\label{murda}

We use the following conventions. 
The Witt indices are as in the basis above 
($a\in W_{r-s}(k)$ for the $V^s$-terms, $a$, $b\in W_r(k)$ otherwise), 
 $j^{-1}$ is used for $p\nmid j$, where $j\in W_r(\mathbb F_p)^\times$. 
 In the description of $H^0$ and $H^1$, $d$ is multiplication by $p^vj'$ with $j'$ a unit, 
and $v_p(j)=v$. We obtain the following (weight $w$, complex (degree $0\to 1$), 
$H^0$  and $H^1$). 
 For weight zero, the complex $W_r(k)\to 0$, $H^0=W_r(k)$,  $H^1=0$. 
For weight $j/p^s$, $p\nmid j$, $1\le s\le r-1$, 
the complex $W_{r-s}(k)\xrightarrow{\mathrm{id}}W_{r-s}(k)$, 
$V^s(a[x]^j)\mapsto dV^s(a[x]^j)$, $H^0=0$, $H^1=0$. 
 For weight $j/p^s$, $p\nmid j$, $s\ge r$, there is no basis elements. 
For weight $j\ge 1$, $p\nmid j$, the complex $W_r(k)\xrightarrow{\cdot j}W_r(k)$, 
$j$ a unit,  $H^0=0$,  $H^1=0$. 
For $j\ge 1$, $v_p(j)=v$, $1\le v<r$, the complex $W_r(k)\xrightarrow{\cdot p^vj'}W_r(k)$, 
 $H^0=\ker p^v=p^{r-v}W_r(k)\cong W_v(k)$, $H^1=W_r(k)/p^v\cong W_v(k)$. 
Finally, for weight $j\ge 1$, $v_p(j)\ge r$, the complex $W_r(k)\xrightarrow{0}W_r(k)$ 
(as $p^r=0$),  $H^0=W_r(k)$,  $H^1=W_r(k)$. 
	
Multiplication by $p^v$ on $W_r(k)=W(k)/p^r$ has kernel $p^{\max(r-v,0)}W_r(k)$ 
and cokernel $W_r(k)/p^{\min(v,r)}$, which is the convention for $H^0$ and $H^1$. 
	
\subsubsection{The canonical contraction and Definition \ref{defsplitting}}  

Let us adopt the following convention on coordinates and linearity. 
On a fractional weight space the coordinate $b$ (or $a$) identifies the weight space 
with $W_\rho(k)$ as an abelian group. 
The $W_r(k)$-module structure on that space is the one induced by $V^s$ and is semilinear 
in the coordinate (through $\sigma^{-s}$) in the sense made precise in part (h) of the proof
 below. Hence, the formulas for $\mathbf H^{(r)}$ are given for additive maps defined 
through these coordinates, 
and the $W_r(k)$-linearity of $\mathbf H^{(r)}$ is a conclusion (see part (e) below). 

Define $\mathbf{H}^{(r)}=\mathbf{H}_1^{(r)}:W_r\Omega_R^1\to W_r\Omega_R^0$ by
\begin{equation}
	\begin{gathered}
	\mathbf{H}^{(r)}\bigl(dV^s(b[x]^j)\bigr)=V^s(b[x]^j),\; 
		\mathbf{H}^{(r)}(b\,e_j)=j^{-1}b\,[x]^j\ (p\nmid j), \;
		\mathbf{H}^{(r)}\big|_{M_r}=0.
		\end{gathered}
	\end{equation}
	
\begin{proposition}
\label{propweightcontraction}

The operator $\mathbf H^{(r)}$ satisfies $d\mathbf H+\mathbf Hd=\mathrm{id}-\pi_{M_r}$, where
$\pi_{M_r}$ is the weight projection onto $M_r$, an idempotent chain map, and commutes with the
restriction maps, $R\,\mathbf H^{(r+1)}=\mathbf H^{(r)}R$.

\end{proposition}
	
\begin{proof}
We use the basis and the formulas of the subsubsection \ref{murda}.   
All of $d$, $R$, $\pi_{M_r}$ and $\mathbf H^{(r)}$ map weight-$w$ elements to weight-$w$ elements.  
Respectively, weight $w$ to weight $w$, $d$ raising the form degree by one and $\mathbf H$ lowering it.   
 $W_r\Omega^0_R$, $W_r\Omega^1_R$ are direct sums of their weight spaces,  
 finite sums at finite level. Note that there are no forms of degree $\ge 2$.  
 Thus, each identity needs to be be checked on the weight-$w$ basis elements, 
 in form degrees zero and one.  
In degree zero the identity is $\mathbf Hd=\mathrm{id}-\pi_{M_r}$, since $\mathbf H_0=0$. 
In degree one it reads $d\mathbf H=\mathrm{id}-\pi_{M_r}$, since $d=0$ on one-forms. 
		
\emph{(a) Fractional weights} $j/p^s$, $p\nmid j$, $1\le s\le r-1$. Here $\pi_{M_r}=0$.  
Degree zero: $\mathbf Hd(V^s(a[x]^j))=\mathbf H(dV^s(a[x]^j))=V^s(a[x]^j)$. 
Degree one: $d\mathbf H(dV^s(b[x]^j))=dV^s(b[x]^j)$.
		
\emph{(b) Integral weights} $j\ge 1$ with $p\nmid j$.   
 Here $\pi_{M_r}=0$ and $j\in W_r(\mathbb{F}_p)^\times$.  
Degree zero: $\mathbf Hd(a[x]^j)=\mathbf H(ja\,e_j)=j^{-1}ja[x]^j=a[x]^j$. 
Degree one: $d\mathbf H(b\,e_j)=d(j^{-1}b[x]^j)=j^{-1}\cdot jb\,e_j=b\,e_j$. 
		
\emph{(c) The minimal part:} weight zero and integral weights $j$ with $p\mid j$.  
 Here $\pi_{M_r}=\mathrm{id}$, thus the right side is $0$.   
 Weight zero consists of $a\in W_r(k)$ in degree zero with $da=0$, 
 thus $\mathbf Hd=0$. For $p\mid j$: degree zero: 
 $\mathbf Hd(a[x]^j)=\mathbf H(ja\,e_j)=0$ since $e_j\in M_r$ 
 and $\mathbf H|_{M_r}=0$. 
 Degree one: $d\mathbf H(b\,e_j)=d(0)=0$. 
This includes the weights with $v_p(j)\ge r$,  
where moreover $d=0$ because $p^r=0$ in $W_r(k)$. 
		
\emph{(d) Idempotence and chain map property of $\pi_{M_r}$.} 
$\pi_{M_r}$ is the projection onto the sum of the weight spaces of weights in 
$\{0\}\cup\{j\in\mathbb{Z}_{\ge 1}:p\mid j\}$ along the sum of the other weight spaces. 
 It is idempotent since the weight decomposition is a direct sum. Since $d$ preserves weight, 
$d$ maps $M_r$ to $M_r$ and $A_r$ to $A_r$, hence $d\pi_{M_r}=\pi_{M_r}d$. 
 $d|_{M_r}=p^{v}\cdot(\mathrm{unit})\equiv0\bmod p$ on weight $p^vj'$. 
The statement $d\mathbf H+\mathbf Hd=\mathrm{id}-\pi_{M_r}$ in all degrees is (a)-(c).
		
\emph{(e) Linearity.} For $c\in W_r(k)$, $c\cdot dV^s(b[x]^j)=dV^s(\sigma^s(c)\,b[x]^j)$ 
and $c\,V^s(b[x]^j)=V^s(\sigma^s(c)b[x]^j)$.  
Thus, $\mathbf H(c\,dV^s(b[x]^j))=c\,\mathbf H(dV^s(b[x]^j))$. On $b\,e_j$, $\mathbf H$  
is multiplication by $j^{-1}$ composed with $b\,e_j\mapsto b[x]^j$, which is $W_r(k)$-linear. 
 On $M_r$ it is $0$. Thus, $\mathbf H^{(r)}$ is $W_r(k)$-linear.
		
\emph{(f) Compatibility with restriction} $R:W_{r+1}\Omega\to W_r\Omega$. 
$R$ commutes with $d$ and $V$, is multiplicative, and it is the identity on $[x]$. 
Hence, $R(c[x]^j)=R(c)[x]^j$, $R(c\,e_j)=R(c)e_j$, $R(V^s(c[x]^j))=V^s(R(c)[x]^j)$ 
for $s\le r-1$ and $R(V^r(c[x]^j))=0$, and similarly for $dV^s$. 
Also, $j^{-1}\in W_{r+1}(\mathbb{F}_p)$ restricts to $j^{-1}\in W_r(\mathbb{F}_p)$. 
Then on $dV^s(b[x]^j)$, $s\le r-1$ we have  
$R\,\mathbf H^{(r+1)}(dV^s(b[x]^j))=R\,V^s(b[x]^j)=V^s(R(b)[x]^j)
=\mathbf H^{(r)}(dV^s(R(b)[x]^j))=\mathbf H^{(r)}R(dV^s(b[x]^j))$. 
 For $s=r$ both sides vanish. On $b\,e_j$, $p\nmid j$ one has 
$R(j^{-1}b[x]^j)=j^{-1}R(b)[x]^j=\mathbf H^{(r)}(R(b)e_j)$. 
 On $M_{r+1}$: $R(M_{r+1})\subseteq M_r$ (weights are preserved), thus both sides vanish. 
Hence, $R\,\mathbf H^{(r+1)}=\mathbf H^{(r)}R$, and $R\pi_{M_{r+1}}=\pi_{M_r}R$ 
for the same reason.

\emph{(g) Index ranges and exceptional cases.} 
(i) The terms $V^s(a[x]^j)$, $dV^s(b[x]^j)$ exist only for $1\le s\le r-1$ 
and $p\nmid j$. The coefficient ring is $W_{r-s}(k)$.  
  At $r=1$ there are no fractional weights and (a) is empty. 
For every $r$ weights $j/p^s$ with $s\ge r$ carry no basis element. 
(ii) Weight zero occurs only in form degree zero and belongs to $M_r$. 
(iii) The formula $\mathbf H(b\,e_j)=j^{-1}b[x]^j$ is used only for $p\nmid j$, 
where $j$ is a unit of $W_r(\mathbb F_p)=\mathbb Z/p^r$. 
(iv) The operator $\mathbf H^{(r)}$ is defined by the formula above on a basis  
and is extended additively.  
 It is well defined since each weight space is the direct sum of the cyclic pieces listed 
above. The formula is a group homomorphism.  
 All verifications above are therefore checks on weight-homogeneous basis elements 
with coefficient generator $1$ of each cyclic piece.

\emph{(h) $\mathbf H^{(r)}$ respects all relations.}

 In each weight $w$ the weight spaces of 
$W_r\Omega^0_R$ and $W_r\Omega^1_R$ are cyclic over the coefficient ring of rank one. 
  Via the coordinates $a\mapsto a[x]^j$ 
  (respectively, $V^s(a[x]^j)$) and $b\mapsto b\,e_j$ 
  (respectively \ $dV^s(b[x]^j)$) they are isomorphic, as groups, to $W_r(k)$ (integral $w$) 
or $W_{r-s}(k)$ ($w=j/p^s$). 
  By the basis theorem these coordinate maps are group isomorphisms
onto the weight spaces. 
  Thus, the relations among elements of a weight space are those of the 
coefficient group.
   In these coordinates $\mathbf H^{(r)}$ is the identity of $W_{r-s}(k)$ 
in weight $j/p^s$, multiplication by $j^{-1}$ on $W_r(k)$ in integral weight $j$ with 
$p\nmid j$, and $0$ on $M_r$. 
  Each of these is a homomorphism of the coefficient group. 
Hence, $\mathbf H^{(r)}$ is well defined on all of $W_r\Omega^1_R$, independently of any 
choice of representatives. 
  The identities (a)-(c) proven on generators hold on every element.

 \emph{Coefficient rings for an arbitrary perfect $k$:}
 Note that the coordinate maps are not isomorphisms of $W_r(k)$-modules but of abelian groups.   
For $c\in W_r(k)$ one has $c\cdot V^s(y)=V^s(\sigma^s(c)y)$ and 
$c\cdot dV^s(y)=dV^s(\sigma^s(c)y)$ since $V$ is $\sigma^{-1}$-semilinear. 
  Thus,  the $W_r(k)$-module structure acts on the coordinate through 
$\sigma^s$, a bijection of $W(k)$ since $k$ is perfect.
  Well-definedness of $\mathbf H^{(r)}$ uses the group structure of the coordinates. 
  The $W_r(k)$-linearity is (e). 
The scalars $j^{-1}$ ($p\nmid j$) that belong in $W(\mathbb F_p)$ are fixed by $\sigma$. 
 They commute with all coordinate maps. For $k=\mathbb F_p$ the maps $\sigma^s$ are the 
identity. 
\end{proof}

  Note that axiom (1) of Definition \ref{bendera} holds for $R=k[x]$ with $\pi$ projecting 
not onto a submodule of cohomology representatives as in Definition \ref{defsplitting} but 
onto the minimal subcomplex $M_r$.  

\begin{lemma}
\label{lemdominoobstruction}

For $R=k[x]$ and $r\ge 2$ there is no additive section 
$s:H^1(W_r\Omega_R^\bullet)\to Z^1(W_r\Omega_R^\bullet)$ of the quotient map $q:Z^1\to H^1$. 
   More precisely, there is no additive map $s$ defined on the cyclic subgroup 
$\langle g\rangle\subseteq H^1$ generated by the class $g$ of $e_p$ with 
$q\circ s=\mathrm{id}_{\langle g\rangle}$. 
  In particular, there is no  
$W_r(\mathbb{F}_p)$-submodule $\mathcal H_r^1\subseteq Z^1$ mapping isomorphically onto 
$H^1$ (note $W_r(\mathbb{F}_p)=\mathbb{Z}/p^r$, thus $W_r(\mathbb{F}_p)$-linear and additive 
coincide), and no $W_r(k)$-linear splitting. 

\end{lemma}

Thus, Definition \ref{defsplitting} is unsatisfiable already for $R=k[x]$, $r\ge 2$.  
 We obtain the additive $p$-torsion obstruction which is not just a failure of linearity 
of a chosen splitting. 

\begin{proof}

\emph{The idea of the proof is the following.}
 The class $g$ of $e_p$ in $H^1(W_r\Omega^\bullet_R)$ has order  $p$, since  
the weight-$p$ part of $H^1$ is $H^1_p\cong W_r(k)/pW_r(k)\cong k$ (see part 2 below).   
 An additive lift $s(g)$ of $g$ to a cycle would be killed by $p$, 
 thus its weight-$p$ component $c\,e_p$ would 
satisfy $pc=0$, i.e., $c\in p^{r-1}W_r(k)\subseteq pW_r(k)$ for $r\ge 2$. 
  But $pW_r(k)e_p$ is the group of boundaries of weight $p$, 
so that component represents $0\in H^1_p$ and cannot represent $g\ne 0$.

\emph{Part 1: Weight decomposition:} $W_r\Omega^1_R$ is the direct sum of its weight spaces 
$(W_r\Omega^1_R)_w$ (finite sums), and $d$ maps the weight one part of degree zero into the 
weight-$w$ part of degree one. As there are no two-forms, $Z^1=W_r\Omega^1_R=\bigoplus_wZ^1_w$,
 and $B^1=d(W_r\Omega^0_R)=\bigoplus_wB^1_w$ with 
$B^1_w=d\bigl((W_r\Omega^0_R)_w\bigr)\subseteq Z^1_w$.
 Hence, $H^1=Z^1/B^1=\bigoplus_wZ^1_w/B^1_w$ as abelian groups. The quotient map $q$  
is compatible with this decomposition. The weight-$w$ component of $q(z)$ is $q(z_w)$.
		
\emph{Part 2: The weight-$p$ part:} Weights of the form $j/p^s$ with $p\nmid j$, $s\ge 1$, 
are not integers, thus $p$ is an integral weight and $Z^1_p=W_r(k)e_p$. 
  Also, $(W_r\Omega^0_R)_p=W_r(k)[x]^p$ and $d(c[x]^p)=pc\,e_p$, thus $B^1_p=pW_r(k)e_p$. 
Hence, $H^1_p=W_r(k)/pW_r(k)\cong k$. Here $k$ is perfect, thus $W_r(k)=W(k)/p^r$ with $W(k)$  
a complete discrete valuation ring with uniformizer $p$. The class $g$ of $e_p$ is nonzero 
and $pg=0$.
		
\emph{Part 3: No additive lift:} Suppose $s:\langle g\rangle\to Z^1$ is additive with 
$q\circ s=\mathrm{id}$. Since $s$ is additive, $s(pg)=p\,s(g)$. Since $pg=0$ in $H^1$,  
$s(pg)=s(0)=0$. 
  Hence, $p\,s(g)=0$ in $Z^1$. 
  Write $s(g)=\sum_ws(g)_w$, a finite sum, and $s$ need not preserve weights. 
  Multiplication by $p$ preserves each weight space and the sum 
is direct, thus $p\,s(g)_p=0$. 
  Write $s(g)_p=c\,e_p$, $c\in W_r(k)$. Then $pc=0$ in $W_r(k)=W(k)/p^r$, 
i.e., $c\in p^{r-1}W_r(k)$ since $W(k)$ is $p$-torsion free. 
 As $r\ge 2$, $p^{r-1}W_r(k)\subseteq pW_r(k)$. 
 Thus, $c\in pW_r(k)$. By part 1, $q$ is the direct sum of the maps $q_w:Z^1_w\to H^1_w$. 
 Thus, the weight-$p$ component of $q(s(g))$ is $q_p$ applied to the 
weight-$p$ component of $s(g)$. 
 Namely, $q_p(c\,e_p)=c\bmod pW_r(k)=0$.  
 The components of $s(g)$ in other weights only contribute to the other weights of $q(s(g))$, 
even though $s$ may mix weights. 
  But the weight-$p$ component of $g$ is $g\ne 0$, and we get a contradiction.  
\end{proof}
	
 Note that the proof uses additivity of $s$ on the cyclic subgroup $\langle g\rangle$ 
of order $p$. It therefore excludes (in decreasing order of strength)    
 additive sections on $\langle g\rangle$ (hence on $H^1$), 
 $W_r(\mathbb F_p)$-linear sections (the same as additive ones), 
$W_r(k)$-linear sections (a special case),  
and $W_r(\mathbb F_p)$-submodules $\mathcal H_r^1\subseteq Z^1$ mapping isomorphically 
onto $H^1$.

Let us show now that the axioms of Definition \ref{bendera} are empty for {$k[x]$}. 
\begin{corollary}
\label{corempty}

Let $R=k[x]$ and $r\ge 2$. There is no pair $(\mathbf H^{(r)},\pi^{(r)})$ 
of additive maps with $\pi^{(r)}$ an idempotent chain map whose image consists of cycles and
 $d\mathbf H+\mathbf Hd=\mathrm{id}-\pi^{(r)}$ on $W_r\Omega^\bullet_R$ (axiom (1) 
of Definition \ref{bendera}). 
  Consequently, no family satisfying Definition  
\ref{bendera} exists for $R=k[x]$. 
  The splitting of Definition \ref{defsplitting} (which requires such a family)  
  does not exist.
	\end{corollary}

\begin{proof}
 
Suppose such a pair existed. By Proposition \ref{propchain} (1), 
$\mathcal H^1_r:=\pi^{(r)}(W_r\Omega^1_R)\subseteq Z^1(W_r\Omega^\bullet_R)$ and the quotient 
map $q:Z^1\to H^1$ restricts to an isomorphism $\mathcal H^1_r\to H^1$.
  The inverse of this isomorphism, followed by the inclusion $\mathcal H^1_r\subseteq Z^1$, 
is an additive section of $q$. This contradicts Lemma \ref{lemdominoobstruction}.
	\end{proof}

\begin{remark} 
\label{remexistence}

Let us discuss the scope of Corollary \ref{corempty}.  
  The corollary settles the existence question for the axioms as stated  
for arbitrary $\mathbf H$ and $\pi$ (not only for the weight contraction). 
  The obstruction already exists in the requirement that $\mathrm{im}\,\pi$ consist of cycles 
representing cohomology, and no assumptions $F$, $V$ applies. 
  It does not say that no useful homotopy exists.  
  If axiom (1) is taken in the weak form (any idempotent chain map $\pi$),  
  it is satisfied trivially by $(\mathbf H,\pi)=(0,\mathrm{id})$,  
  non-trivially by the weight contraction (Proposition \ref{propweightcontraction}). 
  Note that the weak form is used in Definition \ref{defretraction}.  
  Proposition \ref{propweightpres} shows that no pair 
$(\mathbf H,\pi)$ with $\pi$ a weight-preserving idempotent chain map onto a minimal 
subcomplex satisfies the weak axiom (1) together with $F\pi=\pi F$ in degree zero at two 
consecutive Witt levels.  
  Thus, the failure of (4) for $\pi_{M_r}$ mentioned in Proposition \ref{propaxioms} occur, 
and it is not due to the choice of the complement. 
  Theorem \ref{thmkxdomino} and Proposition \ref{propnorepair} exclude, 
in addition, every additive homotopy $\mathbf H'$ for $\pi=\pi_{M_r}$ from satisfying (2) 
or (3) at the interface weights. 
  Then the open quesions remain (projections that do not preserve weights, 
algebras other than $k[x]$). 
  They are listed (items (S1)-(S3)) in the convention of Subsection \ref{ssecstructure}.  

\end{remark}
	
At $r=1$, by contrast, everything is a $k$-vector space and a splitting exists trivially.  
 The obstruction is $p$-torsion, which cannot be seen at the bottom Witt level. 
The domino $W_r(k)\xrightarrow{p^v}W_r(k)$ present in $k[x]$ 
is the local model of the phenomenon. We do not consider here the quesion if  
it recurs for other smooth $R$. 

\subsubsection{Axioms (2)-(3): the two interface maps}
	
We compare $\mathbf H^{(r+1)}V$ with $pV\mathbf H^{(r)}$ (axiom (3)) 
and $F\mathbf H^{(r+1)}$ with $p\,\mathbf H^{(r)}F$ (axiom (2)) on each type of basis element.
Let us define the interface weights. 

\begin{definition} 
\label{definterface}

The \emph{Frobenius interface weights} are the integers $j\ge 1$ with $p\nmid j$: 
these are weights of the acyclic part $A_{r+1}$ which $F$ (multiplication of weights by $p$) 
carries into the minimal part $M_r$. 
  The \emph{Verschiebung interface weights} are the 
integers $w=pm'$ with $m'\ge 1$ and $p\nmid m'$ 
(that is, the integral weights with $v_p(w)=1$):
 these are weights of $M_r$ which $V$ (division of weights by $p$) carries into $A_{r+1}$. 

\end{definition}

Next we have the following lemma on weight projections. 

\begin{lemma}
\label{lemweightproj}

For a weight $w\in\mathbb Z[1/p]_{\ge 0}$ let $\mathrm{pr}_w$ denote the projection of 
$W_\rho\Omega^i_R$ onto its weight-$w$ summand, and any level $\rho$. Then 
\[
\mathrm{pr}_w\,d=d\,\mathrm{pr}_w,\quad \mathrm{pr}_w\,R=R\,\mathrm{pr}_w,\quad \mathrm{pr}_{pw}\,F=F\,\mathrm{pr}_w,\quad \mathrm{pr}_{w/p}\,V=V\,\mathrm{pr}_w,
\]
and $\mathrm{pr}_w\circ n=n\circ\mathrm{pr}_w$ for every integer $n$. 
\end{lemma}

\begin{proof}

  Using the operators in coordinates given above (see Subsection \ref{tonda1}),  
$d$ and $R$ map each weight-$w$ basis element 
into the weight-$w$ summand. 
 $F$ maps it into the weight-$pw$ summand and $V$ into the weight-$w/p$ summand. 
 Multiplication by $n$ preserves every summand. Each operator is additive 
and $W_\rho\Omega^i_R$ is the direct sum of its weight summands. Thus, for  
$\omega=\sum_w\omega_w$ the image $F\omega=\sum_wF\omega_w$ has its weight-$pw$ component 
equal to $F\omega_w$, since $w\mapsto pw$ is injective. The same holds for $V$ since
 $w\mapsto w/p$ is injective, no matter the argument $\omega$ is weight-homogeneous.
\end{proof}

\begin{theorem}
\label{thmkxdomino}

For $R=k[x]$, the operator $\mathbf H^{(r)}$ of Proposition \ref{propweightcontraction} 
satisfies the Verschiebung axiom (3) for weights not equal to $w=pm'$ with $p\nmid m'$, 
and the Frobenius axiom (2) for weights not equal to $j$ with $p\nmid j$. 
  For such weights, the unremovable discrepancy is a canonical class, 
\begin{equation}
F\mathbf H^{(r+1)}(b\,e_j)-p\,\mathbf H^{(r)}F(b\,e_j)=j^{-1}F(b)[x]^{pj},\qquad p\nmid j,
\end{equation}
\begin{equation}
\mathbf H^{(r+1)}V(b\,e_{pm'})-pV\mathbf H^{(r)}(b\,e_{pm'})=(m')^{-1}V(b)[x]^{m'},
\qquad p\nmid m'.
\end{equation}
 Let $r\ge 1$ and let $\delta^{(r)}:W_r\Omega_R^1\to W_r\Omega_R^0$  
 be any additive maps with $\delta^{(r)}|_{A_r}=0$, i.e., supported on the minimal part $M_r$ 
 with no compatibility with $d$ or with $\pi_{M}$ required.  
    Then $\mathbf H+\delta$ violates axiom (2) for weights $j$, $p\nmid j$  
    (through the weight-$pj$ component of the value on $F$),  
and axiom (3) for weights $pm'$, $p\nmid m'$ 
(through the weight-$m'$ component of $\mathbf H^{(r+1)}V$),  
i.e., at the two families of interface weights of Definition \ref{definterface}. 

\end{theorem}

Note that the maps $\delta^{(r)}$ are arbitrary additive maps vanishing on $A_r$.  
 They are not required to preserve weights, or to be linear, 
or to be compatible with $d$, $R$, $F$ or $V$. 
 By Proposition \ref{propnorepair} 
the support condition $\delta|_{A_r}=0$ is automatic when $\mathbf H+\delta$ is required to 
be a homotopy for $\pi_M$. 
 
\begin{proof}

\emph{Verschiebung:} For fractional $dV^s(b[x]^j)$, both sides are equal $pV^{s+1}(b[x]^j)$. 
 For prime-to-$p$ integral $b\,e_j$, both sides are equal $(p/j)V(b[x]^j)$, since 
$V(j^{-1}y)=j^{-1}V(y)$. 
 Minimal $b\,e_w$, $v_p(w)\ge 2$: $V(b\,e_w)=V(b)e_{w/p}$ still 
belongs to $M_{r+1}$, thus both sides vanish. 
 For edge $w=pm'$, $p\nmid m'$: $e_{pm'}=F(e_{m'})$, 
thus $V(b\,e_{pm'})=V(b\,F(e_{m'}))=V(b)e_{m'}\in A_{r+1}$ by the projection formula. 
 The left hand side is $(m')^{-1}V(b)[x]^{m'}\ne 0$ for $b\ne 0$, 
while the right hand side is zero,  
since $b\,e_{pm'}\in M_r$ and $\mathbf H^{(r)}$ vanishes.  
		
\emph{Frobenius:}  
For fractional $dV^s(b[x]^j)$, $s\ge 2$,  both sides are equal 
$pV^{s-1}(b[x]^j)$. 
  At $s=1$, both sides are equal $pb[x]^j$, since
$\mathbf H(b\,e_j)=j^{-1}b[x]^j$ and $d(b[x]^j)=jb\,e_j$.
 For minimal, $F$ preserves $M_r$ 
(weights are multiplied by $p$, and the $p$-divisible weights are closed under this), 
 thus both sides vanish. 
 For prime-to-$p$ integral $b\,e_j$, the left hand side is $j^{-1}F(b)[x]^{pj}$, 
 while $F(b)e_{pj}\in M_r$, thus the right hand side vanishes. 
		
\emph{Frobenius edge:} 
 Let $\delta=(\delta^{(r)})_r$ be as in the statement and 
$\mathbf H'=\mathbf H+\delta$. Fix $j\ge 1$ with $p\nmid j$. 
 Then $e_j\in A_{r+1}$, thus $\delta^{(r+1)}(e_j)=0$ and 
$\mathbf H'^{(r+1)}(e_j)=j^{-1}[x]^j$. Since $F$ 
is multiplicative, $F[x]=[x]^p$ and $F(j^{-1})=j^{-1}$ ($j^{-1}\in W(\mathbb{F}_p)$), 
$F\mathbf H'^{(r+1)}(e_j)=j^{-1}[x]^{pj}$. Moreover, $F(e_j)=e_{pj}\in M_r$, thus 
$\mathbf H'^{(r)}F(e_j)=\delta^{(r)}(e_{pj})=:y\in W_r\Omega^0_R$, an arbitrary element. 
Set $y=\sum_wy_w$ in weight components. Hence, 
\[
F\mathbf H'^{(r+1)}(e_j)-p\,\mathbf H'^{(r)}F(e_j)=j^{-1}[x]^{pj}-p\,y.
\]
Multiplication by $p$ preserves every weight space and the weight decomposition is a direct 
sum, thus this element vanishes only if its weight-$pj$ component vanishes. 
 All contributions of $y$ to that component come from $y_{pj}$ 
(no other weight of $y$ contributes, independent whether $\delta$ preserves weights).  
  The weight-$pj$ space of $W_r\Omega^0_R$ is 
$W_r(k)[x]^{pj}$ since $pj$ is an integer weight. 
  Thus, $y_{pj}=c\,[x]^{pj}$ with $c\in W_r(k)$. 
  The weight-$pj$ component of the displayed element is $(j^{-1}-pc)[x]^{pj}$.  
It would vanish only if $j^{-1}=pc$ in $W_r(k)$. 
But this is impossible since $j^{-1}$ is a unit of $W_r(k)$ 
while $pc$ belongs to the proper ideal $pW_r(k)$ for $r=1$, $pc=0$.  
		
\emph{Verschiebung edge:} Fix $m'\ge 1$ with $p\nmid m'$. The class 
$e_{pm'}\in W_r\Omega^1_R$ belongs to $M_r$, and 
$V(e_{pm'})=V(1)e_{m'}=p\,e_{m'}\in W_{r+1}\Omega^1_R$ has weight $m'$, thus belongs to 
$A_{r+1}$. 
 Hence, $\delta^{(r+1)}(V(e_{pm'}))=0$ and 
 $\mathbf H'^{(r+1)}V(e_{pm'})=p\,(m')^{-1}[x]^{m'}$. On the other side,  
 $\mathbf H'^{(r)}(e_{pm'})=y:=\delta^{(r)}(e_{pm'})$, 
 an arbitrary element of $W_r\Omega^0_R$, $y=\sum_wy_w$. Thus, 
\[
\mathbf H'^{(r+1)}V(e_{pm'})-pV\mathbf H'^{(r)}(e_{pm'})=p(m')^{-1}[x]^{m'}-pV(y).
\]

\emph{Only $y_{pm'}$ contributes to the weight-$m'$ component:} By the basis formulas $V$ 
sends the weight-$w$ space of $W_r\Omega^0_R$ into the weight-$w/p$ space of 
$W_{r+1}\Omega^0_R$ (for $V(c[x]^{w})$ with $p\mid w$ this is $V(c)[x]^{w/p}$, see below;   
  for $p\nmid w$ and for $V(V^s(\cdot))=V^{s+1}(\cdot)$ it is the weight rule given above),   
  and multiplication by $p$ preserves weights. 
Thus, the weight-$m'$ component of $pV(y)$ is $pV(y_{pm'})$.  
 The weight-$pm'$ space of $W_r\Omega^0_R$ is $W_r(k)[x]^{pm'}$, thus  
 $y_{pm'}=c[x]^{pm'}$, and by the projection formula 
$V(c[x]^{pm'})=V(c\,F([x]^{m'}))=V(c)[x]^{m'}$. 
 The weight-$m'$ space of $W_{r+1}\Omega^0_R$ is the free $W_{r+1}(k)$-module on $[x]^{m'}$. 
Since $p=V(1)$ and $F((m')^{-1})=(m')^{-1}$,
 the projection formula gives $p\,(m')^{-1}=V(1)(m')^{-1}=V((m')^{-1})$, and $pV(c)=V(pc)$ 
by additivity of $V$. Hence, the weight-$m'$ component of the displayed element is
\[
\bigl(V((m')^{-1})-V(pc)\bigr)[x]^{m'}=V\bigl((m')^{-1}-pc\bigr)\,[x]^{m'}. 
\]
The map $V:W_r(k)\to W_{r+1}(k)$, $(a_0,\dots,a_{r-1})\mapsto(0,a_0,\dots,a_{r-1})$, 
is injective. Thus, vanishing would lead to $(m')^{-1}=pc$ in $W_r(k)$, 
which is impossible for the same reason as above. 
\end{proof}
 
The following remark discusses the two obstructions.

\begin{remark} 
\label{remobstructions} 

\emph{On the assumption $p>2$:} the proofs of Theorem \ref{thmkxdomino} and Proposition 
\ref{propweightpres} use the coefficient facts (CF1)-(CF4) of Remark \ref{remobstructions}  
 and the operators listed above in Subsection \ref{tonda1}.     
   They therefore hold for $p=2$ as far as the coordinate formulas of Illusie basis.
 We do not discuss this for $p=2$.  

\emph{Levels and coefficient rings:} $\delta^{(r+1)}$ acts on $W_{r+1}\Omega^1_R$ 
 with coefficients in $W_{r+1}(k)$, and $\delta^{(r)}$ on $W_r\Omega^1_R$ 
 with coefficients in $W_r(k)$. 
 In both edge computations the level-$(r+1)$ map $\delta^{(r+1)}$ is evaluated on $e_j$, 
respectively, $V(e_{pm'})$,
 which belong to $A_{r+1}$, thus it contributes zero.   
  The level-$r$ map $\delta^{(r)}$ is evaluated on $F(e_j)=e_{pj}$, respectively, on $e_{pm'}$, both in $M_r$, and the final contradiction 
$j^{-1}=pc$, respectively, $(m')^{-1}=pc$, is an equation in $W_r(k)$ 
 (in the Verschiebung case after the injective map $V:W_r(k)\to W_{r+1}(k)$).  

\emph{Allowed corrections:} In Theorem \ref{thmkxdomino}, $\delta^{(r)}$ is an arbitrary 
additive map $W_r\Omega^1_R\to W_r\Omega^0_R$ vanishing on $A_r$. 
  It may mix weights and need not to be $W_r(k)$-linear 
 or compatible with $d$, $R$, $F$, $V$, $\pi_M$.
   Only its values on the classes $e_{pj}$ ($p\nmid j$), respectively, 
$e_{pm'}$ ($p\nmid m'$), enter, and of each value only one weight component. 
		
\emph{Frobenius edge:} is unknown, $c\in W_r(k)$, the weight-$pj$ component $c[x]^{pj}$ of 
$\delta^{(r)}(e_{pj})$. Equation is given by axiom (2) evaluated on $e_j$: $j^{-1}=pc$ in 
$W_r(k)$. There is no solution: $j^{-1}$ is a unit sice $p\nmid j$, while $pW_r(k)$ 
is a proper ideal (vanishes for $r=1$), and $F[x]=[x]^p$, $e_j\in A_{r+1}$,  
$F(e_j)=e_{pj}\in M_r$.
		
\emph{Verschiebung edge:} is unknown, $c\in W_r(k)$, the weight-$pm'$ component of 
$\delta^{(r)}(e_{pm'})$. Equation is given by axiom (3) evaluated on $e_{pm'}$: 
$V\bigl((m')^{-1}-pc\bigr)=0$ in $W_{r+1}(k)$, 
 i.e., $(m')^{-1}=pc$ since $V$ is injective, 
 There is no solution for the same reason, and $V(e_{pm'})=p\,e_{m'}\in A_{r+1}$ 
(projection formula) and $p=V(1)$. 
		
\emph{Projection to the relevant weight summand (Lemma \ref{lemweightproj}):}  
In the Frobenius edge the proposed identity is an identity in $W_r\Omega^0_R$. 
  Applying $\mathrm{pr}_{pj}$ it becomes an identity in the single summand $W_r(k)[x]^{pj}$, 
and $\mathrm{pr}_{pj}(p\,y)=p\,\mathrm{pr}_{pj}(y)=p\,c[x]^{pj}$, whatever the other weight 
components of $y=\delta^{(r)}(e_{pj})$ are. 
  In the Verschiebung edge the proposed identity 
is an identity in $W_{r+1}\Omega^0_R$. 
  Applying $\mathrm{pr}_{m'}$ and using $\mathrm{pr}_{m'}V=V\mathrm{pr}_{pm'}$ 
 it becomes an identity in $W_{r+1}(k)[x]^{m'}$ 
in which $y$ enters only through $V(\mathrm{pr}_{pm'}y)=V(c)[x]^{m'}$. 
  Here weuse the support restriction $\delta|_{A_r}=0$.  
It makes $\delta^{(r+1)}$ vanish on $e_j$ 
(respectively, on $V(e_{pm'})=p\,e_{m'}\in A_{r+1}$), thus no other correction enters. 

\emph{Cases:} 
For $r=1$ the equations are $j^{-1}=0$ in $W_1(k)=k$ and $V((m')^{-1})=0$ in $W_2(k)$, which 
is impossible since $j$, $m'$ are units and $V$ is injective. 
  The weights $pj$, $pm'$ are $p$-divisible integral weights with $v_p=1$. 
 For weights with $v_p\ge 2$ there is no discrepancy 
(see Theorem \ref{thmkxdomino}), thus no $p$-divisibility case is missing. 

\emph{We compute the Verschiebung edge separately:} It is not a formal repetition 
of the Frobenius edge. 
  The target is the level-$(r+1)$ group, the relevant map is $V$, and 
the contradiction is obtained after applying the projection formula and the injectivity of 
$V$. 
 The domains and supports of $\delta^{(\rho)}$ are as in 
``Levels and coefficient rings'' above.  

\emph{Coefficient facts used:} (CF1) $k$ is perfect, thus $W(k)$ is a complete discrete 
valuation ring with uniformizer $p$, and $W_r(k)=W(k)/p^r$. $p\,W_r(k)$ is a proper ideal 
for $r\ge 1$ (zero for $r=1$), and $p^{r-1}W_r(k)=\ker(p)$. 

  (CF2) For $p\nmid j$ the integer $j$ is a unit of 
$\mathbb Z_{(p)}\subseteq W(k)$, thus $j^{-1}\in W_r(k)^\times$, and 
 $F(j^{-1})=j^{-1}$. 

 (CF3) $F[x]=[x]^p$ and $F(e_j)=e_{pj}$. $V$ is the shift 
$(a_0,\dots,a_{r-1})\mapsto(0,a_0,\dots,a_{r-1})$, hence injective $W_r(k)\to W_{r+1}(k)$. 
 $p=V(1)=VF(1)$ in $W_{r+1}(k)$ since $k$ has characteristic $p$. 

 (CF4) Projection formula 
$V(xF(y))=V(x)y$. Within the stated support condition, the equations are $j^{-1}=pc$ 
(Frobenius edge) and $(m')^{-1}=pc$ (Verschiebung edge) in $W_r(k)$ for an unknown $c$, 
each impossible by (CF1)-(CF2). 

\emph{Not excluded:} See (S3) in the convention of Subsection \ref{ssecstructure}. 
 Corrections that are nonzero on $A_r$ are excluded only when $\mathbf H+\delta$ is a 
homotopy for $\pi_M$ (Proposition \ref{propnorepair}).
\end{remark}
	
The following proposition shows that 
no additive homotopy for $\pi_M$ fixes the interface defects. 

\begin{proposition}
\label{propnorepair}

Let $k$ be perfect, $p>2$, $R=k[x]$, $r\ge 1$, and let 
$\mathbf H'^{(\rho)}:W_\rho\Omega^1_R\to W_\rho\Omega^0_R$, $\rho\in\{r,r+1\}$, be  
any additive maps such that 
$d\mathbf H'^{(\rho)}+\mathbf H'^{(\rho)}d=\mathrm{id}-\pi_{M_\rho}$ on 
$W_\rho\Omega^\bullet_R$ (with $\mathbf H'_0=0$, as in axiom (5)). Then 
$\delta^{(\rho)}:=\mathbf H'^{(\rho)}-\mathbf H^{(\rho)}$ vanishes on $A_\rho$. 
Consequently, $\mathbf H'$ violates axiom (2) on $e_j$, $p\nmid j$, and axiom 
(3) on $e_{pm'}$, $p\nmid m'$, as in Theorem \ref{thmkxdomino}. 

\end{proposition}

Note that no compatibility of $\mathbf H'$ with $R$, $F$ or $V$ is assumed, 
and it is not required that $\mathbf H'$ preserve weights or be linear.
 It is essential that $\mathbf H'$ is a homotopy for the 
 same projection $\pi_{M_\rho}$ at both levels $\rho\in\{r,r+1\}$. 
The proposition does not consider homotopies 
for other projections (see (S3) in Subsection \ref{ssecstructure}). 

\begin{proof}

In degree zero the identity for $\mathbf H'$ is $\mathbf H'd=\mathrm{id}-\pi_{M_\rho}$ 
(since $\mathbf H'_0=0$), and the same identity holds for $\mathbf H$ by Proposition 
\ref{propweightcontraction}. 
  Hence, $\delta\circ d=0$ on $W_\rho\Omega^0_R$. Every basis 
element of $A^1_\rho$ is of the form $d(a)$ with $a\in A^0_\rho$: 
$dV^s(b[x]^j)=d\bigl(V^s(b[x]^j)\bigr)$, and $b\,e_j=d(j^{-1}b[x]^j)$ for $p\nmid j$ 
($j$ is a unit of $W_\rho(k)$). 
  Since $\delta$ is additive and $A^1_\rho$ is spanned 
additively by these elements, $\delta|_{A^1_\rho}=0$. 
 The two edge computations in the proof of Theorem \ref{thmkxdomino} 
used only that the correction vanishes on $A_{r+1}$ 
(the inputs $e_j$ and $V(e_{pm'})=p\,e_{m'}$ belong to there)  
and is otherwise arbitrary on $M_r$. 
  They therefore apply to $\mathbf H'=\mathbf H+\delta$.  
\end{proof}

The next proposition proves that weight-preserving projections onto a minimal 
subcomplex cannot commute with $F$.  

\begin{proposition}
\label{propweightpres}

Let $k$ be a perfect field of characteristic $p>2$, $R=k[x]$ and $r\ge 1$.
 There are no additive maps $\pi^{(\rho)}:W_\rho\Omega^\bullet_R\to W_\rho\Omega^\bullet_R$ 
and $\mathbf H^{(\rho)}:W_\rho\Omega^\bullet_R\to W_\rho\Omega^{\bullet-1}_R$, 
$\rho\in\{r,r+1\}$, such that for $\rho\in\{r,r+1\}$:
\begin{enumerate}

\item[(a)] $\pi^{(\rho)}$ is an idempotent chain map which maps every weight space into, 
and its image $M^{(\rho)}$ satisfies $d(M^{(\rho)})\subseteq p\,M^{(\rho)}$;

\item[(b)] $d\,\mathbf H^{(\rho)}+\mathbf H^{(\rho)}d=\mathrm{id}-\pi^{(\rho)}$, the weak 
form of axiom (1), $\mathbf H^{(\rho)}$ is an arbitrary additive map, not assumed to preserve 
weights;

\item[(c)] $F\,\pi^{(r+1)}=\pi^{(r)}F$ on $W_{r+1}\Omega^0_R$, axiom (4) for $F$, in degree 
zero only. 

\end{enumerate}
In particular, no choice of $\mathbf H$ makes the weight projection $\pi_{M_r}$ commute with 
$F$ (the failure of axiom (4) for $F$ mentioned in Proposition \ref{propaxioms} is forced). 

\end{proposition}
	
\begin{proof}

Write $C^\rho_w$ for the weight-$w$ subcomplex of $W_\rho\Omega^\bullet_R$ and $\mathrm{pr}_w$
 for the projection onto it.  
 Note that $d$ commutes with $\mathrm{pr}_w$ (Lemma \ref{lemweightproj}). 

\emph{Part 1:} $\pi^{(\rho)}=0$ on $C^\rho_j$ for every integer $j\ge 1$ with $p\nmid j$, 
at both levels $\rho\in\{r,r+1\}$.  Here 
$C^\rho_j=\bigl[W_\rho(k)[x]^j\xrightarrow{\ d=\cdot j\ }W_\rho(k)\,e_j\bigr]$ and $d$ 
is an isomorphism since $j$ is a unit. 
			
\emph{(1a) $C^\rho_j$ splits as a complex:} Since $\pi$ preserves weight spaces, 
$\pi(C^\rho_j)\subseteq C^\rho_j$, and the restriction $\pi_j$ of $\pi$ to $C^\rho_j$ 
is an idempotent chain map. 
    Set $M_j:=\pi(C^\rho_j)$ and $K_j:=\ker\pi_j$. 
For $x\in C^\rho_j$ we have $x=\pi x+(x-\pi x)$ with $\pi(x-\pi x)=0$, and both 
$M_j$ and $K_j$ are $d$-stable since $\pi d=d\pi$. Hence, $C^\rho_j=M_j\oplus K_j$ as
 complexes.
			
\emph{(1b) $d:M^0_j\to M^1_j$ is bijective:} The differential of $C^\rho_j$ is the direct 
sum of the differentials of $M_j$ and $K_j$ and is bijective $C^0\to C^1$. A direct sum of  
two maps is bijective only if each summand is. Thus, $d:M_j^0\to M_j^1$ is bijective, 
in particular $M_j^1=d(M_j^0)$.
			
\emph{(1c) $M_j^1\subseteq pM_j^1$:} Let $M=\pi(W_\rho\Omega^\bullet_R)=\bigoplus_wM_w$, 
$M_w=\pi(C_w)$. This decomposition holds because $\pi$ preserves weight spaces. 
 For $y=\pi y\in M$ the weight-$w$ component is $y_w=\pi(y)_w=\pi(y_w)\in M_w$. 
By assumption (a), $d(M)\subseteq pM$. If $m\in M_j^0$, then $dm=pm'$ with $m'\in M$. 
Both $d$ and multiplication by $p$ preserve weights, thus taking weight-$j$ components gives 
$dm=p\,\mathrm{pr}_j(m')$ with $\mathrm{pr}_j(m')\in M_j$. Hence,  
$M_j^1=d(M_j^0)\subseteq pM_j^1$.
			
\emph{(1d) $M_j^1=0$.} From $M_j^1\subseteq pM_j^1$ we get 
$M_j^1\subseteq pM_j^1\subseteq p\cdot pM_j^1=p^2M_j^1\subseteq\cdots
\subseteq p^\rho M_j^1=0$, since $p^\rho$ annihilates $W_\rho\Omega^1_R$ due to  
 nilpotence of $p$ at finite Witt length. 
			
\emph{(1e) $M_j^0=0$.} By (1b) $M_j^0\cong M_j^1=0$. Thus, $\pi=0$ on $C^\rho_j$. 
			
\emph{Part 2:} $\pi^{(r)}=0$ on the degree zero part of $C^r_{pj}$, $p\nmid j$. 
An element of weight $pj$ in $W_r\Omega^0_R$ is $b[x]^{pj}$ with $b\in W_r(k)$. 
  Since $\sigma$ is bijective 
 on $W(k)$ and $W_{r+1}(k)\to W_r(k)$ is surjective, there is $a\in W_{r+1}(k)$ with 
$F(a[x]^j)=\sigma(a)[x]^{pj}=b[x]^{pj}$. 
  By part 1 at level $r+1$, $\pi^{(r+1)}(a[x]^j)=0$. 
By (c), $\pi^{(r)}(b[x]^{pj})=\pi^{(r)}F(a[x]^j)=F\pi^{(r+1)}(a[x]^j)=0$.

\emph{Part 3: contradiction at level $r$ and weight $pj$:} Set 
$C=C^r_{pj}=\bigl[W_r(k)[x]^{pj}\xrightarrow{\ d\ }W_r(k)\,e_{pj}\bigr]$, 
$d(c[x]^{pj})=pj\,c\,e_{pj}$, and fix $j\ge 1$ with $p\nmid j$, for instance $j=1$.  
By part 2, $\pi^0=0$ on $C^0$.

\emph{Case $r=1$.} Then $p=0$ in $W_1(k)=k$, thus $d=0$ on $C$. 
 Applying $\mathrm{pr}_{pj}$ to 
(b) on $z\in C$ gives $z-\pi z=d(\mathrm{pr}_{pj}\mathbf Hz)+\mathrm{pr}_{pj}\mathbf H(dz)=0$, 
 thus $\pi=\mathrm{id}$ on $C$, contradicting $\pi^0=0$ on $C^0=k[x]^{pj}\ne 0$.

\emph{Case $r\ge 2$.} The argument is again a chain of implications.
			
\emph{(3a)} By part 2, $\pi^0=0$ on $C^0=W_r(k)[x]^{pj}$.
			
\emph{(3b) $\pi^1$ kills $pW_r(k)e_{pj}$.} Since $\pi$ is a chain map, for every 
$c\in W_r(k)$: $\pi^1\bigl(d(c[x]^{pj})\bigr)=d\,\pi^0(c[x]^{pj})=0$, and 
$d(c[x]^{pj})=pj\,c\,e_{pj}$. As $j$ is a unit, the elements $pjc$, $c\in W_r(k)$, 
exhaust $pW_r(k)$. Thus, $\pi^1(pW_r(k)e_{pj})=0$. 
			
\emph{(3c) The image $N:=\pi^1(C^1)$ is removed by $p$:} By (3b), the additive map  
$\pi^1:W_r(k)e_{pj}\to W_r(k)e_{pj}$ factors through the quotient $W_r(k)/pW_r(k)\cong k$, 
which is killed by $p$, hence $pN=0$. 
			
\emph{(3d) $N\subseteq pW_r(k)e_{pj}$:} Inside $W_r(k)e_{pj}\cong W_r(k)$, 
the elements killed by $p$ form $p^{r-1}W_r(k)$ (as $W(k)$ is $p$-torsion free), and 
$p^{r-1}W_r(k)\subseteq pW_r(k)$ since $r\ge 2$.  
 Thus,  $N\subseteq p^{r-1}W_r(k)e_{pj}\subseteq pW_r(k)e_{pj}$.
			
\emph{(3e) $N=0$:} $\pi^1$ is idempotent with image $N$, hence is the identity on $N$. 
But $N\subseteq pW_r(k)e_{pj}$ and $\pi^1$ vanishes by (3b). 
Thus,  $N=\pi^1(N)=0$, i.e., $\pi=0$ on $C$. 
			
\emph{(3f) Contradiction:} Applying $\mathrm{pr}_{pj}$ to (b) on $z\in C$ and using $\pi z=0$ 
and $dz\in C$ gives $z=d(\mathrm{pr}_{pj}\mathbf Hz)+\mathrm{pr}_{pj}\mathbf H(dz)$. The map 
$z\mapsto\mathrm{pr}_{pj}\mathbf Hz$ is a contracting homotopy of $C$, thus $C$ is acyclic. 
But $H^1(C)=W_r(k)/pW_r(k)\ne 0$, which is a contradiction. 

For the last statement: $\pi_{M_r}$ is weight-preserving and, with the weight contraction of 
Proposition \ref{propweightcontraction}, satisfies (a) and (b) at every level. Hence, it must 
violate (c), as it does at the Frobenius interface weights (Proposition \ref{propaxioms}). 
\end{proof}

We note here where we can apply Proposition \ref{propweightpres}. 
 The proposition uses only the weak axiom (1), the minimality $d(M)\subseteq pM$, weight 
preservation of $\pi$ and the compatibility $F\pi=\pi F$ in degree zero. 
  It does not use (2), (3), the compatibility with $V$, 
or any linearity of $\mathbf H$ or $\pi$ (except for additivity),   
and it holds for every perfect $k$ of characteristic $p>2$. 
 Since $d$, $R$ preserve weights and $F$, $V$ shift   
them by the factor $p^{\pm1}$, weight preservation is not a consequence of the other axioms, 
but the condition to impose. 

\emph{Concerning linear projections:} 
 We do not know whether $W_r(k)$-linearity of $\pi$ can replace weight preservation. 
  A $W_r(k)$-linear idempotent chain map onto a minimal subcomplex  
need not preserve the weight decomposition, 
 since the weight grading is not a grading by the coefficient 
ring $W_r(k)$ but comes from the $\mathbb G_m$-action on $x$. Part 1 restricts $\pi$  
to a single weight complex $C^\rho_j$ and has no substitute without weight preservation.  
The question remains open. 

\subsubsection{Weight contraction} 

\begin{proposition}
\label{propaxioms}

Let $R=k[x]$, $p>2$, and let $\mathbf H^{(r)}$, $\pi^{(r)}=\pi_{M_r}$ be as in Proposition 
\ref{propweightcontraction}. 
  For each condition of Definition \ref{bendera}, we have the following identities:  

(1a) Weak form: $d\mathbf H+\mathbf Hd=\mathrm{id}-\pi$, $\pi$ an idempotent chain map, 
 holds for all $r$ (see Proposition \ref{propweightcontraction}); 

(1b) Strict form: $d|_{\mathrm{im}\,\pi}=0$, holds iff $r=1$,  for $r\ge 2$, at $w=p^vj'$, 
$1\le v<r$, $p\nmid j'$: $d([x]^{w})=p^vj'\,e_w\neq 0$ (e.g., $d[x]^p=p\,e_p$); 

(2) $F\mathbf H^{(r+1)}=p\mathbf H^{(r)}F$, degree one, holds not on the edge for integral 
$w=j$, $p\nmid j$: discrepancy $j^{-1}F(b)[x]^{pj}$ on $b\,e_j$  
(see Theorem \ref{thmkxdomino});

(3) $\mathbf H^{(r+1)}V=pV\mathbf H^{(r)}$, degree one, holds not on the edge for $w=pm'$,  
 $p\nmid m'$: discrepancy $(m')^{-1}V(b)[x]^{m'}$ on $b\,e_{pm'}$; 

(4a) $R\pi=\pi R$; 

(4b) $F\pi^{(r+1)}=\pi^{(r)}F$ fails at the edge for integral $w=j$, $p\nmid j$, in degrees 
 zero and one: $F\pi(b\,e_j)=0$, $\pi F(b\,e_j)=F(b)e_{pj}$; $F\pi[x]^j=0$, 
$\pi F[x]^j=[x]^{pj}$; 

(4c) $V\pi^{(r)}=\pi^{(r+1)}V$ fails at the edge for $w=pm'$, $p\nmid m'$, in degrees zero and 
one: $V\pi(b\,e_{pm'})=V(b)e_{m'}\neq 0$, for $b$ a unit, $\pi V(b\,e_{pm'})=0$;  
$V\pi(c[x]^{pm'})=V(c)[x]^{m'}$, $\pi V(c[x]^{pm'})=0$; 

(5) Grading: $\mathbf H_0=0$.  
\end{proposition}

Note that for the identities, it means that the both sides agree  
on every weight-homogeneous basis element of every weight 
in the form of degrees and at the Witt levels.  
  When it fails at the weights means that the two sides differ on the element mentioned, 
and agree other weights. 
  Note also that there is no case stating 
that the strict axiom system of Definition \ref{bendera} 
holds for the constructed operator. 
 The strict form of (1b) fails for $r\ge 2$ at the weights $p^vj'$ with $1\le v<r$, 
 (at weights with $v_p\ge r$ one has $d=0$), (2), (3) and the $F$- and $V$-compatibilities 
of (4) fail at the interface weights, and only the weak form of (1), 
the compatibility of $\pi$ with $R$, and (5) hold weights. 
  Moreover, $F(M_{r+1})\subseteq M_r$, whereas $V(M_r)\not\subseteq M_{r+1}$: 
$V([x]^p)=p[x]$ and $V(e_p)=p\,e_1$ belong to $A_{r+1}$ and are nonzero for $r\ge 1$. 
  Consequently, Proposition \ref{propchain} (4), which derives the stability of $\mathcal H_r$ 
under $F,V$ from (4), does not apply to the retraction of this Subsection. 
 Moreover, $\mathrm{im}\,\pi_{M_r}=M_r$ is not a complex with zero differential for $r\ge 2$. 

\begin{proof}

Weights are preserved by $d$, $\mathbf H$, $\pi$, $R$. $F$ multiplies weights by $p$
 and $V$ divides them by $p$ (see Subsection \ref{sseckx}). 
The identities are therefore checked on weight-homogeneous basis elements. 
  (1) is given by Proposition \ref{propweightcontraction} (d) 
and the formula $d([x]^w)=w\,e_w$ with $w=p^vj'$ and $p^v\neq 0$ 
 in $W_r(k)$ iff $v<r$.  
  (2), (3) are given by Theorem \ref{thmkxdomino}. Row $R\pi=\pi R$ is  
Proposition \ref{propweightcontraction} (f) (degree zero identically).  
 (5) is the definition. 

\emph{$F\pi=\pi F$:} If $w$ is a weight of $M$ ($w=0$ or $p\mid w$) then $F$ maps the 
weight-$w$ space to the weight-$pw$ space, again in $M$, and both sides equal $F$ on it. 
 If $w$ is a weight of $A$ then $\pi=0$ on it, thus $F\pi=0$, and $\pi F$ is $F$ composed 
with the projection to the weight-$pw$ space if $pw\in M$ and zero otherwise. 
 For $w=j/p^s$ with $s\ge 1$ the weight $pw=j/p^{s-1}$ is non-integral 
 ($s\ge 2$) or an integer prime to $p$ ($s=1$), does not belong to $M$. 
 Thus,  both sides vanish. For $w=j$ integral, $p\nmid j$, the weight $pj$ 
belongs to $M$ and $\pi F(b\,e_j)=F(b)e_{pj}$, $\pi F([x]^j)=[x]^{pj}$ (take $b=1$, $F(1)=1$), 
while $F\pi=0$. 

\emph{$V\pi=\pi V$.} If $w\in M$ with $w=0$ the weight remains zero. If $w=pm''$   
and $p\mid m''$ then $w/p=m''$ is a weight of $M$ and both sides equal $V$. 
  If $w=pm'$ 
 with $p\nmid m'$ then $V$ maps weight $w$ to weight $m'$, a weight of $A$: 
 $\pi V=0$ while $V\pi=V$
 is nonzero on $c[x]^{pm'}$ (respectively, $b\,e_{pm'}$) for $c$ 
 (respectively, $b$) a unit, by injectivity 
of $V$ and $V(c[x]^{pm'})=V(c)[x]^{m'}$, $V(b\,e_{pm'})=V(b)e_{m'}$ (projection formula). 
  If $w$ is a weight of $A$, then $V\pi=0$ and $V$ sends $w$ to a fractional weight $w/p$, 
 and not in $M$, thus $\pi V=0$. 
 The final statements follow from the same checking of weight:  
$F(M)\subseteq M$.
  $V([x]^p)=V(1\cdot F[x])=V(1)[x]=p[x]$ and $V(e_p)=V(1\cdot F(e_1))=p\,e_1$ 
with $p\neq 0$ in $W_{r+1}(k)$. 
\end{proof}

The three failures (of (2) at $w=j$, of (4) for $F$ at $w=j$, and the dual ones 
for $V$ at $w=pm'$) occur at the same weights and have the same source. $F$ carries part 
  of the acyclic summand $A_{r+1}$ into $M_r$, and $V$ carries part of $M_r$ into $A_{r+1}$. 
 (2) and (3) do not involve $\pi$, and the non-removability statement 
of Theorem \ref{thmkxdomino} describes corrections of $\mathbf H$ with $\pi$ fixed.  

\subsubsection{The improved formulation}

The two interface phenomena are formally dual in the weight calculus.  
 $F$ multiplies weight by $p$ and can inject the acyclic part into the dominoes, 
 while $V$ divides weight by $p$ and can leak the dominoes back into the acyclic part. 
The twisted axioms (2)-(3) hold everywhere except at these two interfaces, where the 
obstruction is the class of Theorem \ref{thmkxdomino}. By that theorem both  
discrepancies are non-removable by additive corrections supported on the minimal part. 
  We accordingly replace the target of Definition \ref{defsplitting} by the following weaker, 
and for $k[x]$ achievable, notion. 
	
\begin{definition}
\label{defretraction}

A \emph{torsion Hodge homotopy retraction onto a minimal subcomplex} is an operator 
$\mathbf H$ satisfying axiom (1) of Definition \ref{bendera} in the form $d\mathbf
H+\mathbf Hd=\mathrm{id}-\pi_M$, where $\pi_M$ is an idempotent chain map onto a subcomplex
$M\subseteq W_\bullet\Omega_R^\bullet$ with $d(M)\subseteq pM$, compatible with restriction 
in the sense that $R\pi_M^{(r+1)}=\pi_M^{(r)}R$ and $R\mathbf H^{(r+1)}=\mathbf H^{(r)}R$.

\end{definition}


The following theorem concerns the weaker notion of 
Definition \ref{defretraction} and does not represent a solution of Definition \ref{bendera}, 
which has none for $k[x]$ at Witt level $\ge 2$ (see Corollary \ref{corempty}). 
 In particular, in Theorem \ref{thmkxexistence} we claim the existence of a retraction 
in the sense of the improved formulation, i.e., Definition \ref{defretraction}, 
not the existence of an operator satisfying all axioms of Definition \ref{bendera}. 
Therefore, no conclusion about a general smooth algebra may be drawn from it.  
 The residual differential $p^v\cdot(\text{unit})$ on $M_r$ is a Bockstein-type operator 
mentioning the domino data of $W\Omega_R^\bullet$. We do not check here   
 whether the same holds for $R=k[x_1,\ldots,x_n]$. 

\begin{theorem}
\label{thmkxexistence}

For $R=k[x]$, the weight contraction $\mathbf H^{(r)}$ is a 
 torsion Hodge homotopy retraction
onto the minimal subcomplex $M_r$ in the sense of Definition \ref{defretraction}, 
satisfying the Verschiebung axiom weights not equal $pm'$, $p\nmid m'$, 
 and the Frobenius axiom for weights not equal 
 $j$, $p\nmid j$, with the two edge discrepancies of Theorem \ref{thmkxdomino}  
 (see the Proposition \ref{propaxioms}).  

\end{theorem}

\begin{remark}
\label{remcontent}
Let us make a remark on the content of Theorem \ref{thmkxexistence}.  
  Existence of a retraction onto a minimal subcomplex is not a surprise.  
 A bounded complex of finitely generated modules over the Artinian local ring $W_r(k)$ 
 that are direct sums of cyclic modules $W_\rho(k)$ 
 (finitely many in each weight, the pieces of $W_r\Omega^\bullet_{k[x]}$ 
 are of this form but, for the fractional weights, not free over $W_r(k)$) 
 is chain homotopy equivalent to one whose differential is equivalent to zero modulo $p$,  
 by the usual cancellation of isomorphisms $W_\rho(k)\to W_\rho(k)$ between cyclic summands. 
   Proposition \ref{propweightcontraction} adds the following: 
 
 (i) the formula for $\pi_{M_r}$ and $\mathbf H^{(r)}$ in the weight basis; 

 (ii) its compatibility with the restriction maps $R$ levels simultaneously; 

 (iii) the exact locus where compatibility with $F$ and $V$ fails 
  (Proposition \ref{propaxioms}); 

(iv) this failure cannot be repaired within 
weight-preserving projections (Proposition \ref{propweightpres}) or by additive corrections 
supported on $M_r$ (Theorem \ref{thmkxdomino}). 

The expression ``torsion Hodge homotopy'' in the title mention 
the family of axioms of Definition \ref{bendera}. 
 For $k[x]$ at Witt level $\ge 2$ this family is empty (Corollary \ref{corempty}). 
 The retraction of Definition \ref{defretraction} 
 is the weaker notion of case (b) (see the beginning of Section \ref{torso}).
\end{remark}
	
The calculation illustrates a general principle. Instead of demanding formality  
of $W_\bullet\Omega_R^\bullet$ as a module over the Raynaud ring $W(k)\{F,V,d\}$, 
which Definition \ref{defsplitting} implicitly required 
 for and Lemma \ref{lemdominoobstruction} 
shows can fail, one retracts onto a minimal model in the sense of Definition 
\ref{defretraction} (see Remark \ref{remrole}). 

\begin{remark}
\label{qgeneral}

Let $R$ be a smooth algebra over a perfect field $k$ of characteristic $p>2$. 
Does the pro-complex $W_\bullet\Omega^\bullet_R$ admit a retraction onto a minimal subcomplex
 in the sense of Definition \ref{defretraction} (weak axiom (1), $d(M)\subseteq pM$, 
compatibility with $R$)?
  If so, how much of the compatibility with $F$ and $V$ in axioms (2)-(4) can be retained? 
  For $R=k[x]$ the first answer is yes (Theorem \ref{thmkxexistence}).  
For the second question, (2)-(4) hold for weight not equal the interface weights, 
 and (4) for $F$ fails for every 
weight-preserving projection (Proposition \ref{propweightpres}). 
\end{remark}

\begin{remark}
\label{remaffine-witt}

Here we mention the Frobenius endomorphism on global sections. 
There are two elementary facts that put Proposition \ref{propfk} in context. 

(i) \emph{If $R$ is smooth over a perfect field $k$ and $F:W(R)\to W(R)$ is surjective, 
then $R$ has relative dimension zero.}  

Indeed $F$ covers the Frobenius endomorphism of $R$ along the surjection 
$w: W(R)\to R$ onto the zeroth Witt coordinate, i.e., $w\circ F=\mathrm{Frob}_R\circ w$.  
 If $F$ is surjective then so is $x\mapsto x^p$ on $R$.
  But then every $r\in R$ is a 
$p$-th power $s^p$ and $dr=ps^{p-1}ds=0$, thus $\Omega_{R/k}=0$. 
  For smooth $R$ this module 
is locally free of rank the relative dimension. 
Thus, Frobenius-bijectivity cannot hold in 
 form degree zero in positive relative dimension 
(Proposition \ref{propfk} (d) shows this for $k[x]$), 
whereas in form degree one it holds for the completed module $W\Omega^1_{k[x]}$  
(Proposition \ref{propfk}). 

(ii) \emph{$W\Omega^1_{k[x]}$ is not finitely generated over $W(k)$.} 
  
The restriction $W\Omega^1_R\to W_1\Omega^1_R=\Omega^1_{R/k}$ is 
surjective and $p\,\Omega^1_{R/k}=0$. 
 Thus, as finitely generated $W(k)$-module surjecting onto 
it would make $\Omega^1_{k[x]/k}$ finite-dimensional over $k$ which it is not.  
We do not study finite generation over $W(R)$ here. 

\end{remark}

\subsection{The BMS filtration and the \texorpdfstring{$TR$}{TR}-tower}
\label{ssecbmstr}

We now state the BMS and Hesselholt theorems, keeping separate the objects $THH(R)$, 
$TR^r(R)$, and the de Rham-Witt complex. In Bhatt-Morrow-Scholze \cite{bms} we find  
	
\begin{theorem}
\label{thmhm}

For a quasisyntomic ring $A$, there are complete, exhaustive, multiplicative motivic  
filtrations on $THH(A;\mathbb{Z}_p)$, $TC^-(A;\mathbb{Z}_p)$, and $TP(A;\mathbb{Z}_p)$, with  
graded pieces
\begin{align}
\mathrm{gr}^n\,THH(A;\mathbb{Z}_p)&\;\simeq\;\mathrm{gr}_{\mathcal N}^n\widehat{\Delta}_A\{n\}
[2n], \notag\\
\mathrm{gr}^n\,TC^-(A;\mathbb{Z}_p)&\;\simeq\;\mathcal{N}^{\ge n}\widehat{\Delta}_A\{n\}[2n], 
\notag\\
	\mathrm{gr}^n\,TP(A;\mathbb{Z}_p)&\;\simeq\;\widehat{\Delta}_A\{n\}[2n], \notag
\end{align}
where $\widehat{\Delta}_A$ denotes the Nygaard-completed prismatic cohomology of 
$A$ in the sense of \cite{bms}, 
 $\mathcal{N}^{\ge\bullet}\widehat{\Delta}_A$ is its Nygaard filtration, $\{n\}$ 
is the Breuil-Kisin twist, and 
$\mathrm{gr}_{\mathcal N}^n=\mathcal{N}^{\ge n}/\mathcal{N}^{\ge n+1}$. 

\end{theorem}

Let us recall some related definitions and formulations. 
 \emph{Nygaard-completed} prismatic cohomology of 
$A$ in the sense of \cite{bms} is  defined for quasiregular semiperfectoid rings by Nygaard 
completion of prismatic cohomology, and extended to 
all quasisyntomic $A$ by quasisyntomic descent. 

 Here $THH$, $TC^-$, $TP$ are $p$-completed. The filtrations are complete,  
exhaustive and indexed by $\mathbb Z$.  The term quasisyntomic is meant as in \cite{bms}.  
   $A$ is $p$-complete and $L_{A/\mathbb Z_p}$ has $p$-complete Tor-amplitude in $[-1,0]$.  
 Every smooth $\mathbb F_p$-algebra is quasisyntomic.  

  The $THH$ graded piece uses $\mathrm{gr}_{\mathcal N}^n$, not the filtered piece 
$\mathcal{N}^{\ge n}$.  
  The latter is the $TC^-$ formula. 
  In characteristic $p$, 
$\widehat{\Delta}_A$ is identified with Nygaard-completed derived crystalline cohomology 
(up to Frobenius twist). 
  The graded pieces are not in general Eilenberg-MacLane spectra 
concentrated in a single homotopy degree. 
  The three filtrations are different objects: 
$\mathrm{gr}^nTHH$ involves $\mathrm{gr}^n_{\mathcal N}$, $\mathrm{gr}^nTC^-$ involves 
$\mathcal N^{\ge n}$ and $\mathrm{gr}^nTP$ involves all of $\widehat\Delta_A$. 
 None of them 
is the $TR$-tower or the de Rham-Witt complex, which appear by Theorem \ref{thmtr}.  
		
The theorem identifies involve the graded pieces in terms 
of Nygaard-filtered prismatic cohomology \cite{bms}. 
 The prismatic site is due to Bhatt-Scholze \cite{bs}.
  For $R$ smooth over a 
perfect field $k$ of characteristic $p$, the prismatic cohomology is identified with 
crystalline cohomology, $\widehat\Delta_R\simeq R\Gamma_{\mathrm{crys}}(R/W(k))$ 
   (up to Frobenius twist) \cite{bms}. 
We have here a comparison of the underlying cohomology theories, which  
 does not identify the Nygaard filtration with a filtration of the de 
Rham-Witt complex in each form degree. 
Note that it is not claimed that each graded piece is $\Sigma^{2i}W\Omega_R^i$.  

  The de Rham-Witt description appears in the further  
comparison results of \cite{bms} 
(Nygaard graded pieces versus the conjugate filtration of 
the de Rham complex, via the divided Frobenius).  
  In the form used in Proposition \ref{obsbms}, 
for $R$ smooth over $\mathbb{F}_p$ they give 
$\pi_{2i-j}\mathrm{gr}^iTHH(R;\mathbb{Z}_p)\cong\Omega^j_R$ for $0\le j\le i$ 
and vanishes otherwise. 
  In \cite{bms}, the identification  
$R\Gamma_{\mathrm{crys}}(A/W(k))\simeq R\Gamma_{\mathrm{syn}}(A,\pi_0TC^-)$ 
for smooth $A$ was given. 
  The filtration is identified with the classical Nygaard filtration on 
crystalline cohomology (see the formula for $\mathrm{gr}^nTHH$), but no 
 identification of the Nygaard graded pieces 
with the conjugated filtration pieces $\tau^{\le i}$. 
   The latter is the classical computation of the graded pieces 
of the Nygaard filtration on
 crystalline cohomology (Illusie-Raynaud).
The identification of the Nygaard graded pieces with 
 the conjugate-filtration pieces is given in \cite{bms} 
 (the formula for $\mathrm{gr}^nTHH$). 
   Note that for fixed $q$ the weights $i$ with $i\le q\le 2i$ 
contribute $\bigoplus_m\Omega^{q-2m}_R$, which is $\pi_qTHH(R)$ 
 by the Hochschild-Kostant-Rosenberg theorem and B\"okstedt periodicity. 
 The reference \cite{bms} 
indicates that similar filtrations exist on the groups $TR^r(R;\mathbb{Z}_p)$, related 
to $W_r\Omega$.  
	
  An important test case is $R=\mathbb{F}_p$. 
B\"{o}kstedt computation \cite{bhm} gives  
$\pi_*THH(\mathbb{F}_p)\cong\mathbb{F}_p[u]$ with $|u|=2$. 
  In particular, $\pi_*THH(\mathbb{F}_p;\mathbb{Z}_p)$  
is concentrated in even degrees and is a polynomial ring over 
$\mathbb{F}_p$, instead of $\mathbb{Z}_p$. 
  Since $W\Omega^0_{\mathbb{F}_p}=W(\mathbb{F}_p)=\mathbb{Z}_p$ 
and $W\Omega^i_{\mathbb{F}_p}=0$ for $i>0$,   
  any formula of the form 
$\mathrm{gr}^iTHH(\mathbb{F}_p;\mathbb{Z}_p)\simeq\Sigma^{2i}W\Omega_{\mathbb{F}_p}^i$ 
would give $\pi_0 THH(\mathbb{F}_p;\mathbb{Z}_p)\cong\mathbb{Z}_p$ and 
$\pi_{2i}THH(\mathbb{F}_p;\mathbb{Z}_p)=0$ for $i>0$. Note that both  cases are incorrect.  
This shows that such a formula cannot hold in general.
	
\subsection{Hesselholt-Madsen theorem}

We recall here the theorem which is due 
to Hesselholt \cite{hesselholt1} and  Hesselholt-Madsen \cite{hmwitt, hmdrw}. 

 Hesselholt Theorem B \cite{hesselholt1} concerns  
a smooth algebra $A$ over a perfect field $k$ of characteristic $p>0$.  It states that,  
for every $n\ge 1$, $TR^n_q(A;p)\cong\bigoplus_{m\ge 0}W_n\Omega^{q-2m}_A\,\sigma_n^m$ 
for $q\ge 0$ (the graded ring $W_n\Omega^*_A\otimes_{W_n(k)}S_{W_n(k)}\{\sigma_n\}$, 
with $S$ the polynomial algebra on one generator $\sigma_n$ of degree $2$ 
with only non-negative  powers of $\sigma_n$ occur and no localisation is involved),
 where 
$TR^n_*(A;p)=\pi_*THH(A)^{C_{p^{n-1}}}$, so that $TR^1=THH$. We also have \cite{hesselholt1}  
$R(\sigma_n)=p\lambda_n\sigma_{n-1}$ with $\lambda_n\in W_n(\mathbb F_p)^\times$.  
  Note that the statement as contains no parity restriction on $p$. $p$ odd is an  
assumption of this paper used for $p>2$ in Subsection \ref{ssecdomino}.  
 
The maps are indexed as follows. $TR^r_q(A;p)=\pi_qTHH(A)^{C_{p^{r-1}}}$, thus $TR^1=THH$  
 indexing as in \cite{hesselholt1, hmdrw, ag}. 
The map $F:TR^{r+1}_q\to TR^r_q$ is induced  
by the inclusion of fixed points, $V:TR^r_q\to TR^{r+1}_q$ is its transfer, 
and $R:TR^{r+1}_q\to TR^r_q$ is the cyclotomic restriction 
(see the paragraph before Lemma \ref{lemmackeychain}).  
  The product and the operator $d$ are induced by 
the ring structure and the circle action. In this Subsection we assume that 
$p$ be an odd prime, $k$ a perfect field 
of characteristic $p$, and $A$ a smooth $k$-algebra.

Let $\sigma_r\in TR^r_2(\mathbb F_p;p)$ be the generators fixed in \cite{hmwitt}, 
so that $TR^r_*(\mathbb F_p;p)=W_r(\mathbb F_p)[\sigma_r]$, with $F(\sigma_{r+1})=\sigma_r$, 
$V(\sigma_r)=p\sigma_{r+1}$ and $R(\sigma_{r+1})=p\lambda_{r+1}\sigma_r$ for a unit 
$\lambda_{r+1}\in W_{r+1}(\mathbb F_p)^\times$. It acts on $TR^r_2$ through its image 
in $W_r(\mathbb F_p)$.  The first two relations and the structure of $TR^r_*(\mathbb F_p;p)$ 
are \cite{hmwitt}. The value of $R(\sigma_{r+1})$ is \cite{hesselholt1}. We denote also by  
$\sigma_r$ their images in $TR^r_2(k;p)$ and $TR^r_2(A;p)$ under the unit maps 
$\mathbb F_p\to k\to A$. Then we have 

\begin{theorem} 
\label{thmtr} 

\begin{enumerate}

\item[]

\item The pro-system $TR^\bullet_*(A;p)$ with $R$, $F$, $V$, the product and $d$ is 
a Witt complex ($F$-$V$-procomplex) over $A$ in the sense of Hesselholt-Madsen. 

\item For all $r\ge 1$ and $q\ge 0$ the map
\begin{equation}
\bigoplus_{m\ge 0}W_r\Omega_A^{q-2m}\longrightarrow TR^r_q(A;p),
\qquad(\omega_m)_m\longmapsto\sum_{m}\varepsilon(\omega_m)\sigma_r^m,
\end{equation}
is an isomorphism of $W_r(k)$-modules \cite{hesselholt1}, with the convention 
$W_r\Omega_A^j=0$ for $j<0$, so the sum is finite in each degree.

\item The isomorphism is in $A$ for homomorphisms of smooth $k$-algebras \cite{hesselholt1}.  
   
\end{enumerate}

\end{theorem}

In (1), by the universal property of the de Rham-Witt pro-complex there is therefore a unique 
morphism of Witt complexes $\varepsilon:W_\bullet\Omega^*_A\to TR^\bullet_*(A;p)$, natural 
in $A$ (this is the map $I$ of \cite{hesselholt1}). A morphism of Witt complexes commutes 
with $R$, $F$, $V$, $d$ and the products by definition.

In (3), the isomorphism  involves no choices beyond the fixed system $(\sigma_r)$.
   Its compatibility with $F$, $V$, $d$ and $R$ on the products 
$\varepsilon(\omega)\sigma_r^m$ follows from item (1) above, 
 ($\varepsilon$ is a morphism of Witt complexes), the multiplicativity of $F$ and $R$,   
the projection formula $V(xF(y))=V(x)y$, and the relations of item (2) 
(see proof of Lemma \ref{lemoperators}). 
 In particular, compatibility with $R$ on the powers of $\sigma_r$ 
follows from the quoted value $R(\sigma_{r+1})=p\lambda_{r+1}\sigma_r$ and the
 multiplicativity of $R$.

 Note that, in particular, the theorem above does not claim that 
$\pi_*TR^r(A;p)\cong W_r\Omega^*_A$.  
  For $A=k=\mathbb{F}_p$, $TR^1(k;p)=THH(k)$, and B\"okstedt computation 
$\pi_*THH(\mathbb{F}_p)\cong\mathbb{F}_p[\sigma]$, $|\sigma|=2$, is concentrated in 
every even degree, whereas $W_1\Omega_{\mathbb{F}_p}^*$ is $\mathbb{F}_p$ in degree zero. 
 The periodicity class $\sigma_1$ shows the difference.
In contrast to $THH$, the finite de Rham-Witt groups appear in the $TR$-tower when
  this periodicity is taken into account. 

For the four operators on the decomposition we state 	
\begin{lemma}
\label{lemoperators}

In the setup of Theorem \ref{thmtr}, let $\omega\in W_{r+1}\Omega^j_A$, 
$\omega'\in W_r\Omega^j_A$ and $m\ge 0$. Then
\begin{align*}
F\bigl(\varepsilon(\omega)\sigma_{r+1}^m\bigr)&=\varepsilon(F\omega)\sigma_r^m, &
V\bigl(\varepsilon(\omega')\sigma_r^m\bigr)&=\varepsilon(V\omega')\sigma_{r+1}^m,\\
d\bigl(\varepsilon(\omega)\sigma_{r+1}^m\bigr)&=\varepsilon(d\omega)\sigma_{r+1}^m, &
R\bigl(\varepsilon(\omega)\sigma_{r+1}^m\bigr)&=\varepsilon(R\omega)\,c_r^m\,\sigma_r^m,
\end{align*}
where $c_r\in W_r(\mathbb F_p)$ is the unique element with $R(\sigma_{r+1})=c_r\sigma_r$ 
in $TR^r_2(\mathbb F_p;p)$. 
  The levels are: $F$, $R:TR^{r+1}\to TR^r$, $V:TR^r\to TR^{r+1}$. 
Written out with domains and codomains (all four rows for $j=q-2m$): 
$F:\ \varepsilon(\omega)\sigma_{r+1}^m\in TR^{r+1}_q(A;p)
\mapsto\varepsilon(F\omega)\sigma_r^m\in TR^r_q(A;p)$, 
$F\omega\in W_r\Omega^j_A$; $V:\ \varepsilon(\omega')\sigma_r^m\in TR^r_q(A;p)
\mapsto\varepsilon(V\omega')\sigma_{r+1}^m\in TR^{r+1}_q(A;p)$, 
$V\omega'\in W_{r+1}\Omega^j_A$; $R:\ \varepsilon(\omega)\sigma_{r+1}^m\in TR^{r+1}_q(A;p)
\mapsto\varepsilon(R\omega)\,c_r^m\sigma_r^m\in TR^r_q(A;p)$, with 
$R\omega\in W_r\Omega^j_A$ and $c_r^m\in W_r(\mathbb F_p)$ acting through the
$W_r(\mathbb F_p)$-module structure; $d:\ TR^{r+1}_q\to TR^{r+1}_{q+1}$, 
$\varepsilon(\omega)\sigma_{r+1}^m\mapsto\varepsilon(d\omega)\sigma_{r+1}^m$ with 
$d\omega\in W_{r+1}\Omega^{j+1}_A$ (degree $q+1=(j+1)+2m$). 

\end{lemma}

Note that no unit occurs in the rows for $F$, $V$, $d$, and the single constant 
in the row for $R$ is $c_r$ (with $c_r=p\lambda_{r+1}$ by Theorem \ref{thmtr}).

\begin{proof}

  Theorem \ref{thmtr} (2) with $A=k=\mathbb F_p$ and $q=2$ gives 
$TR^r_2(\mathbb F_p;p)=\bigoplus_{m\ge 0}W_r\Omega^{2-2m}_{\mathbb F_p}\sigma_r^m
=W_r(\mathbb F_p)\sigma_r$ (as $W_r\Omega^2_{\mathbb F_p}=0$), 
a free $W_r(\mathbb F_p)$-module on $\sigma_r$. 
  Hence, $R(\sigma_{r+1})=c_r\sigma_r$ for a unique $c_r$. 
  $F$ is multiplicative, $\varepsilon$ commutes with $F$ and 
$F(\sigma_{r+1})=\sigma_r$. 
  For $V$ use Frobenius reciprocity $V(x\,F(y))=V(x)\,y$ 
in the Witt complex $TR^\bullet_*$ with $x=\varepsilon(\omega')$ and $y=\sigma_{r+1}^m$, 
$F(y)=\sigma_r^m$, and $V\varepsilon=\varepsilon V$.
  The operator $d$ is a derivation of 
the Witt complex with $d\varepsilon=\varepsilon d$, and $d\sigma_r=0$ since  
$d\sigma_r\in TR^r_3(\mathbb F_p;p)=0$ by Theorem \ref{thmtr} (2) with $q=3$,  
 $W_r\Omega^3_{\mathbb F_p}=W_r\Omega^1_{\mathbb F_p}=0$. 
  The cyclotomic restriction 
$R$ is a ring homomorphism commuting with $\varepsilon$, a morphism of Witt complexes. 
  Thus,  $R(\varepsilon(\omega)\sigma_{r+1}^m)=\varepsilon(R\omega)\,(c_r\sigma_r)^m$. 
The unit maps $\mathbb F_p\to k\to A$ induce ring maps of $TR^\bullet_*$ commuting with 
$R$ and carrying $\sigma_r$ to $\sigma_r$. 
  Hence, the relation $R(\sigma_{r+1})=c_r\sigma_r$,  
with the same $c_r$, holds in $TR^\bullet_2(A;p)$. 
  By Theorem \ref{thmtr} (2), 
$c_r=p\lambda_{r+1}$ with $\lambda_{r+1}$ a unit. 
  Stability of the summands requires $c_r\in W_r(\mathbb F_p)$,
  but the value shows that $R$ multiplies the $\sigma^m$-summand by 
$p^m\lambda_{r+1}^m$, so that $R$ is zero on the summands with $m\ge r$ and highly 
non-injective on the periodicity classes.
\end{proof}


 We distinguish the three objects $THH(R)$, the $TR^r(R)$-tower and the de Rham-Witt complex 
$W_\bullet\Omega_R^\bullet$ though they are closely related:   

  (1) The BMS motivic filtration on $THH(R;\mathbb{Z}_p)$ has graded pieces involving 
Nygaard-filtered prismatic cohomology (Theorem \ref{thmhm}).

  (2) The $TR^r$-tower has homotopy groups 
  $\pi_*TR^r(R;p)\cong W_r\Omega_R^*[\sigma_r]$, constructed from 
the de Rham-Witt complex together with a B\"okstedt periodicity class $|\sigma_r|=2$,  
 instead of from the de Rham-Witt complex (Theorem \ref{thmtr}).  

  (3) The results of Subsection \ref{ssecdomino} concern the third object only.
  Those of Subsection \ref{ssecmackey} the second.  
  The BMS filtration enters only through Proposition \ref{obsbms}.

\subsection{Mackey functor structure for the de Rham-Witt system and for 
\texorpdfstring{$THH$}{THH}}
\label{ssecmackey}

 This Subsection proves, for every smooth $\mathbb{F}_p$-algebra, the Mackey functor 
statements (the part of the title on weight-graded homotopy Mackey functors, and the 
comparison stated in the abstract), in the following sense 
(Theorems \ref{thmdrwmackey}-\ref{thmweight}): 

(a) the de Rham-Witt system with $F$, $V$  
is an abstract cohomological Mackey functor (Theorem \ref{thmdrwmackey}), a purely 
algebraic statement;  

(b) the homotopy groups of the fixed points of $THH(A)$, with the 
restriction (inclusion of fixed points) and transfer, form Mackey functors, proved 
intrinsically (Theorem \ref{thmthhmackey} (i)); 

(c) by the Hesselholt-Madsen comparison, 
  the restriction and transfer are the Frobenius $F$ and Verschiebung 
$V$ of the Witt complex $TR^\bullet_*$, while the cyclotomic restriction $R$ is a different
 map (Subsection ``structure maps'' below); 

(d) the weight-graded pieces of 
$\underline\pi_qTHH(R)$ are sub-Mackey functors and are isomorphic to the de Rham-Witt 
Mackey functors of (a). 
  At the trivial subgroup their groups agree with those of the 
Bhatt-Morrow-Scholze graded pieces (see Proposition \ref{obsbms}). 
 
Note that the further statement that these are the homotopy Mackey 
functors of a filtration of the equivariant spectrum $THH(R)$ is not proven here   
(see Remark \ref{remwhatismackey}). In this paper, $n\ge 0$ is fixed, $G=C_{p^n}$, and 
$H_s=C_{p^s}$ ($0\le s\le n$) are its subgroups.

 A \emph{$G$-Mackey functor} $M$ (Dress \cite{dress}) 
consists of abelian groups $M(H_s)$, restrictions 
$\mathrm{Res}^{H_t}_{H_s}:M(H_t)\to M(H_s)$ and transfers 
$\mathrm{Tr}^{H_t}_{H_s}:M(H_s)\to M(H_t)$ for $s\le t$, and conjugations 
$c_g:M(H_s)\to M(H_s)$, $g\in G$ ($G$ is abelian), such that  
$\mathrm{Res}^H_H=\mathrm{Tr}^H_H=\mathrm{id}$, $c_h=\mathrm{id}$ for $h\in H$, 
$c_gc_{g'}=c_{gg'}$. 
  Restrictions and transfers are transitive and commute with 
conjugations, and the double coset formula 
	\begin{equation*}
\mathrm{Res}^K_L\,\mathrm{Tr}^K_H=\sum_{x\in L\backslash K/H}
\mathrm{Tr}^L_{L\cap H}\,c_x\,\mathrm{Res}^H_{L\cap H},\qquad L,H\le K\le G,
	\end{equation*}
holds. 
  For a $G$-spectrum $X$, $\underline\pi_q(X)$ denotes the Mackey functor 
$G/H\mapsto\pi_q(X^H)$. Its \emph{value} at $H_s$ is written 
$\underline\pi_q(X)(C_{p^s})=\pi_q^{C_{p^s}}(X)$, and its restriction to the subgroups of 
$H_r$ is written $\underline\pi_q(X)|_{C_{p^r}}$. 
 Note that we do not write 
$\underline\pi_0^{C_{p^r}}(X)$ for a Mackey functor, since that would conflate 
it with one of its values.
	
\subsubsection{Preliminaries} 
 \label{tabquoted}

We collect here the following statements. 
		
(Q1)  A $p$-cyclotomic spectrum is a spectrum with $\mathbb T$-action and a $\mathbb 
T$-equivariant $\varphi_p:X\to X^{tC_p}$. On bounded below objects this is equivalent 
to a cyclotomic spectrum. $THH(A)$ is cyclotomic and $TR^{s+1}_q(A;p)=\pi_qTHH(A)^{C_{p^s}}$ 
 \cite{nik, bm, abghlm}, with conventions of \cite{ag}. 

(Q2) The groups $\pi_q(X^H)$ of a $G$-spectrum form a Mackey functor (double coset formula). 
 homotopy Mackey functors of a ring $G$-spectrum are Green functors, those of module spectra 
are modules \cite{dress, lms}. 

(Q3)  $TR^n_q(A;p)\cong\bigoplus_{m\ge 0}W_n\Omega^{q-2m}_A\sigma_n^m$ for $A$ smooth over 
perfect $k$, $q\ge 0$, $n\ge 1$, with $TR^n=\pi_*THH^{C_{p^{n-1}}}$ and 
$R(\sigma_n)=p\lambda_n\sigma_{n-1}$, $\lambda_n\in W_n(\mathbb F_p)^\times$ 
 \cite{hesselholt1}.

(Q3b)  $TR^r_*(\mathbb F_p;p)=W_r(\mathbb F_p)[\sigma_r]$ with $F\sigma_{r+1}=\sigma_r$, 
$V\sigma_r=p\sigma_{r+1}$ \cite{hmwitt}. 

(Q3c)  $TR^\bullet_*(A;p)$ with $F=\mathrm{res}$, $V=\mathrm{tr}$, $R$, the product and $d$
 is a Witt complex, \cite{hmwitt, hmdrw, hesselholt1} for the Witt complex.  
 The notations $F$, $V$, $R$ of the three maps come from \cite{ag}.

(Q4)  $\underline\pi_0THH(A)=W_{\bullet+1}(A)$ with $F$, $V$ the Witt vector operators 
      \cite{hmwitt, hesselholt1}. 
 
(Q5b) Illusie description of $W_r\Omega^\bullet_{k[x]}$: the $W_r(k)$-basis by integral 
weights ($e_j=[x]^{j-1}d[x]$) and fractional weights ($V^s$, $dV^s$), 
with the formulas for $d$, $F$, $V$, $R$ on it (used in Subsection \ref{ssecdomino}) 
 \cite{illusie}. 

(Q5)  identities $FV=VF=p$, $FdV=d$, $dF=pFd$, $Vd=pdV$, $V(xFy)=V(x)y$ in 
$W_\bullet\Omega^\bullet$  \cite{illusie, hmdrw}. 

(Q6)  $\mathrm{gr}^nTHH(A;\mathbb Z_p)\simeq\mathrm{gr}^n_{\mathcal N}
\widehat\Delta_A\{n\}[2n]$ for quasisyntomic $A$  \cite{bms}. 
 
(Q7)  for $R$ smooth over $\mathbb F_p$, the Nygaard graded pieces are identified with 
the pieces of the conjugate filtration, 
thus $\pi_{2i-j}\mathrm{gr}^iTHH(R;\mathbb Z_p)=\Omega^j_R$, $0\le j\le i$,  
\cite{bms, mathew}. 

(Q8) Cartier isomorphism $\Omega^i_{X^{(1)}/k}\cong\mathcal H^i(F_*\Omega^\bullet_{X/k})$ for 
$X$ smooth over a perfect field $k$ of characteristic $p$ \cite{cartier}.
 
(Q9)  $\pi_0(M\otimes_TB)=\pi_0M\otimes_{\pi_0T}\pi_0B$ for connective $M$ 
 \cite{HA}. 

(Q10)  a map of $G$-spectra, $G$ finite, is an equivalence iff all geometric fixed 
point maps are  \cite{lms}  (sketched in the proof of Theorem \ref{thmtame} (d)). 

(Q11)  B\"okstedt: $\pi_*THH(\mathbb F_p)=\mathbb F_p[\sigma]$. 
Hochschild-Kostant-Rosenberg  \cite{bhm}.

\subsubsection{Conventions on cyclotomic spectra}  

We use two notions of cyclotomic spectrum: 

(NS) A \emph{$p$-cyclotomic spectrum} in the sense of Nikolaus-Scholze \cite{nik}
 is a spectrum $X$ with $\mathbb T$-action together with a $\mathbb T$-equivariant map 
$\varphi_p:X\to X^{tC_p}$ (using $\mathbb T/C_p\cong\mathbb T$). 

(BM) A \emph{cyclotomic spectrum} in the sense of Blumberg-Mandell \cite{bm}
is a $\mathbb T$-spectrum $X$ with an equivalence $\rho_p^*\Phi^{C_p}X\simeq X$.  
It has fixed-point spectra $X^{C_{p^s}}$, hence the groups $TR^{s+1}_*=\pi_*X^{C_{p^s}}$ 
and homotopy Mackey functors. 
 By \cite{nik}, the two notions are equivalent as $\infty$-categories after 
restriction to objects 
with bounded below underlying spectrum. $THH(A)$ of a connective ring 
(in particular of a discrete ring) is bounded below. All statements about homotopy 
Mackey functors and $TR^r$ use the structure (BM) of $THH(A)$.

\subsubsection{The structure maps of the $TR$-tower and the Mackey restriction} 

 Let $A$ be a commutative ring and $X=THH(A)$, a cyclotomic $\mathbb{T}$-spectrum, 
restricted to $C_{p^n}$ \cite{bm, abghlm, nik}. 
 By definition $TR^{s+1}_q(A;p)=\pi_qX^{C_{p^s}}$. 
There are three maps between $TR^{s+1}_q$ and $TR^{s}_q$:

\quad $\mathrm{res}=F:TR^{s+1}_q\to TR^s_q$, induced by the inclusion of fixed points 
$X^{C_{p^s}}\to X^{C_{p^{s-1}}}$. This is the Mackey restriction of the $C_{p^n}$-spectrum $X$. In the $TR$ literature it is called the \emph{Frobenius} $F$ (Hesselholt-Madsen \cite{hmwitt, hesselholt1}; Angeltveit-Gerhardt \cite{ag}: ``Inclusion of fixed points induces a map $F:TR^{n+1}_q(A)\to TR^n_q(A)$ called the Frobenius''; \cite{nik}); on $\pi_0$ it is the Witt vector Frobenius.

\quad $\mathrm{tr}=V:TR^s_q\to TR^{s+1}_q$, the transfer associated with the same inclusion   
(the \emph{Verschiebung}).

\quad $R:TR^{s+1}_q\to TR^s_q$, the \emph{cyclotomic restriction}, induced by the cyclotomic 
structure, $X^{C_{p^s}}\to(\Phi^{C_p}X)^{C_{p^{s-1}}}\simeq X^{C_{p^{s-1}}}$. 
    This is not the Mackey restriction (Angeltveit-Gerhardt \cite{ag} 
 (topological Hochschild homology is a cyclotomic spectrum,   
which gives a map $R:TR^{n+1}_q(A)\to TR^n_q(A)$ called the restriction).  
 On $\pi_0$ it is the restriction (truncation) $W_{s+1}(A)\to W_s(A)$ of Witt vectors.

  $F$ and $R$ have the same source and target but are different maps: for
 $A=\mathbb{F}_p[x]$ and the Teichm\"uller class $[x]\in W_{s+1}(A)=\pi_0X^{C_{p^s}}$ one 
has $F[x]=[x]^p$ and $R[x]=[x]$. 
   The cyclotomic Frobenius $\varphi_p:X\to X^{tC_p}$ is a fourth, different structure. 
  To make the arguments independent of names,  
we write $\mathrm{res}$ and $\mathrm{tr}$ for the maps induced by the inclusion 
of fixed points and its transfer, and prove the double coset formula for these maps in Theorem 
\ref{thmthhmackey} (i), with no usage of the de Rham-Witt theory.
   Thus, the identification of the names $F=\mathrm{res}$, 
   $V=\mathrm{tr}$ is a matter of the definitions of \cite{ag}.   
 In the theorem of Hesselholt-Madsen (Q3c) we mention these maps, together with 
the cyclotomic restriction $R$, which make $TR^\bullet_*(A;p)$ a Witt complex, so that 
the identities (Q5) hold for them.
  If a reader prefers the convention in which $R$ denotes the inclusion of fixed points, 
  nothing below changes except the notations. 
  But then the de Rham-Witt Frobenius is identified with the other map, and the 
identification of the Mackey functor with the system $(W_{\bullet+1}\Omega^i,F,V)$ 
would have to be rederived. 
  We follow the cited convention, and Theorem \ref{thmweight} 
  claims stability of the weight summands under $F$, $V$ and $R$ simultaneously.
	
\begin{lemma}
\label{lemmackeychain}

 Let $(M_s)_{0\le s\le n}$ be abelian groups with additive maps 
$F:M_s\to M_{s-1}$ and $V:M_{s-1}\to M_s$ for $1\le s\le n$. Set $M(H_s)=M_s$,  
$\mathrm{Res}^{H_t}_{H_s}=F^{t-s}$, $\mathrm{Tr}^{H_t}_{H_s}=V^{t-s}$, and $c_g=\mathrm{id}$. 
 It is a $G$-Mackey functor if and only if $FV=p$ on every $M_{s-1}$, $1\le s\le n$. 
It is cohomological, i.e., $\mathrm{Tr}^{H_t}_{H_s}\mathrm{Res}^{H_t}_{H_s}=[H_t:H_s]$, 
if and only if moreover $VF=p$ on every $M_s$, $1\le s\le n$. Every $G$-Mackey functor 
with trivial conjugation arises in this way.
\end{lemma}

 The directions of the maps are fixed by the diagram
\[
M_0\ \underset{F}{\overset{V}{\rightleftarrows}}\ M_1\ 
\underset{F}{\overset{V}{\rightleftarrows}}\ \cdots\ 
\underset{F}{\overset{V}{\rightleftarrows}}\ M_n ,
\]
with $FV=p$ on $M_0$, $\dots$, $M_{n-1}$ and $VF=p$ on $M_1$, $\dots$, $M_n$, 
in which $V$ (transfer)  
goes to the right, to the larger subgroup, and $F$ (restriction) to the left. $FV$ is a 
composite $M_{s-1}\to M_s\to M_{s-1}$ and $VF$ a composite $M_s\to M_{s-1}\to M_s$.
	
\begin{proof}

 The identities $\mathrm{Res}^H_H=\mathrm{Tr}^H_H=\mathrm{id}$ and transitivity 
are $F^0=V^0=\mathrm{id}$, $F^aF^b=F^{a+b}$, $V^aV^b=V^{a+b}$, and the conditions 
on $c_g$ are empty.
 It remains to check the double coset formula. Let $|K|=p^a$, 
$|L|=p^l$, $|H|=p^h$. 
 Since $K$ is cyclic, $LH=\max(L,H)$ and $L\backslash K/H=K/LH$  
has $p^{a-\max(l,h)}$ elements. 
 Each summand equals 
$\mathrm{Tr}^L_{L\cap H}\mathrm{Res}^H_{L\cap H}=V^{l-\min(l,h)}F^{h-\min(l,h)}$. 
 The formula therefore is 
\[
F^{a-l}V^{a-h}=p^{a-\max(l,h)}V^{l-\min(l,h)}F^{h-\min(l,h)}.
\]
 If $l\ge h$ write $V^{a-h}=V^{a-l}V^{l-h}$. If $l<h$ write $F^{a-l}=F^{h-l}F^{a-h}$.
 In both cases the formula follows from $F^bV^b=p^b$ ($b\ge 0$), which follows from $FV=p$ 
by induction since $F$ is additive. 
 Conversely, $FV=p$ is the case $K=H_s$, $L=H=H_{s-1}$.
 The cohomology condition is the same computation with $V^bF^b=p^b$.  
  A Mackey functor with trivial conjugation is determined by the maps 
  $F=\mathrm{Res}^{H_s}_{H_{s-1}}$, $V=\mathrm{Tr}^{H_s}_{H_{s-1}}$ by transitivity. 
  $F:M_s\to M_{s-1}$ and $V:M_{s-1}\to M_s$ exist only for $1\le s\le n$. 
Hence, $FV=p$ is required on $M_{s-1}$, $1\le s\le n$, i.e., on $M_0$, $\dots$, $M_{n-1}$ 
and $VF=p$ on $M_s$, $1\le s\le n$, i.e., on $M_1$, $\dots$, $M_n$. 
\end{proof}
	
  Let $A$ be a commutative $\mathbb{F}_p$-algebra, and $i\ge 0$. 
The de Rham-Witt pro-complex  
$W_\bullet\Omega^\bullet_A$ is that of Bloch-Deligne-Illusie of a commutative ring.   
The de Rham-Witt Mackey functors are given by 

\begin{theorem}
\label{thmdrwmackey}

The groups $M^i_A(H_s):=W_{s+1}\Omega^i_A$, with 
$\mathrm{Res}^{H_s}_{H_{s-1}}=F:W_{s+1}\Omega^i_A\to W_s\Omega^i_A$, 
$\mathrm{Tr}^{H_s}_{H_{s-1}}=V:W_s\Omega^i_A\to W_{s+1}\Omega^i_A$ and trivial conjugation, 
form a cohomological $G$-Mackey functor for every $n$, compatibly in $n$. 
  Moreover, $M^0_A=W_{\bullet+1}(A)$ is a Green functor  
and each $M^i_A$ is a module over $M^0_A$ in the Mackey sense. The differential satisfies 
$dF=pFd$ and $Vd=pdV$, so $d$  is not a morphism of Mackey functors.
   The twisted differential
 $D_s:=p^s\,d:W_{s+1}\Omega^i_A\to W_{s+1}\Omega^{i+1}_A$ is: $F D_s=D_{s-1}F$ and 
$VD_{s-1}=D_sV$ for $1\le s\le n$, so $D=(D_s)_s:M^i_A\to M^{i+1}_A$ is a morphism of 
Mackey functors.

\end{theorem}

Note that each $W_{s+1}(A)$ is a commutative ring, $F$ is a ring homomorphism, 
and Frobenius reciprocity $V(x)y=V(xF(y))$ holds.  
 The component $D_{s-1}$ is used only where $s\ge 1$,  
i.e., where $F:W_{s+1}\to W_s$ and $V:W_s\to W_{s+1}$ and the source of $D_{s-1}$ exist. 
 $D_0=d$ on $W_1\Omega^i_A=\Omega^i_A$. 
 The last sentence of the formulation is the meaning of ``$d$ after a twist''. 
The twist $p^s$ makes $D$ degenerate in general. 

\begin{proof}

 The structure maps are additive. We use the following standard identities of the 
de Rham-Witt pro-complex \cite{illusie, hmdrw}. $F$ is multiplicative, $FV=p$, 
$V(x\,F(y))=V(x)\,y$ for $x\in W_s\Omega^\bullet$, $y\in W_{s+1}\Omega^\bullet$, $FdV=d$,  
$dF=pFd$, $Vd=pdV$. In degree zero one has $W_s\Omega^0_A=W_s(A)$. 
		
\emph{Part 1, double coset relation:} with the levels made explicit,  
$V:W_s\Omega^i_A\to W_{s+1}\Omega^i_A$ and $F:W_{s+1}\Omega^i_A\to W_s\Omega^i_A$, 
and $FV=p$ on $W_s\Omega^i_A$ for every $s$, $i$ is the standard identity 
   and an abstract statement about the operators $F$, $V$. 
Theorem \ref{thmthhmackey} shows these are the restriction and transfer. 
By Lemma \ref{lemmackeychain} this is equivalent to the Mackey double coset formula 
for trivial conjugation. 
	
\emph{Part 2, cohomological relation:} since $A$ is an  
$\mathbb{F}_p$-algebra, $VF=p$ on $W(A)$, i.e., $V(1)=VF(1)=p\cdot1$ in $W_{s+1}(A)$. 
For $\omega\in W_{s+1}\Omega^i_A$,  
 thus $F\omega\in W_s\Omega^i_A$ and $VF\omega\in W_{s+1}\Omega^i_A$, 
  the projection formula with $x=1\in W_s\Omega^0_A$ 
and $y=\omega$ gives $VF(\omega)=V(1\cdot F(\omega))=V(1)\,\omega=p\,\omega$.
 This holds 
in every form degree $i$ and at every level $s\ge 1$, since the projection formula  
is stated for $W_s\Omega^\bullet$ and $W_{s+1}\Omega^\bullet$ in all degrees, not 
inferres from degree zero identity. 
  At the bottom, $W_1\Omega^i_A$ has no $F$, thus no condition is required
 (see the end of discussion of Lemma \ref{lemmackeychain}). 
		
\emph{Part 3:} parts 1 and 2 and Lemma \ref{lemmackeychain} show that $M^i_A$ 
is a cohomological Mackey functor. Conjugations are trivial by definition.  
  Explicitly, with $M_s=W_{s+1}\Omega^i_A$: the Mackey double coset formula is equivalent 
to $FV=p$ on $M_{s-1}=W_s\Omega^i_A$ for $1\le s\le n$ (part 1), and the cohomological  
condition $\mathrm{Tr}\,\mathrm{Res}=[H_t:H_s]$ is equivalent to $VF=p$ on 
$M_s=W_{s+1}\Omega^i_A$ for $1\le s\le n$ (part 2). 
  Both identities were proved for in every form degree $i\ge 0$, 
thus the conclusion holds in every degree. The Green functor and module 
statements are the multiplicativity of $F$ together with $V(x)y=V(xF(y))$.
			
\emph{Part 4, the twisted differential:} for $\omega\in W_{s+1}\Omega^i_A$:  
$FD_s\omega=p^sFd\omega=p^{s-1}(pFd\omega)=p^{s-1}dF\omega=D_{s-1}F\omega$ by $dF=pFd$. 
For $\omega\in W_s\Omega^i_A$: 
$VD_{s-1}\omega=p^{s-1}Vd\omega=p^{s-1}(p\,dV\omega)=D_sV\omega$ by $Vd=pdV$.
\end{proof}
	
  Let $A$ be a commutative $\mathbb{F}_p$-algebra and $X=THH(A)$ as a $C_{p^n}$-spectrum, 
so that $\pi_qX^{C_{p^s}}=TR^{s+1}_q(A;p)$.   
 There is an indexing shift: $C_{p^s}$-fixed points correspond 
to $TR^{s+1}$ and to $W_{s+1}$.  
  Let $\mathrm{res}:\pi_qX^{H_s}\to\pi_qX^{H_{s-1}}$ and 
$\mathrm{tr}:\pi_qX^{H_{s-1}}\to\pi_qX^{H_s}$ be the maps induced by the inclusion
 of fixed points and its transfer.
The next theorem describes the homotopy Mackey functors of $THH$. 

\begin{theorem}
\label{thmthhmackey}

\begin{enumerate}
\item[]
 
\item Intrinsic: the groups $\pi_qX^{H_s}$ with $\mathrm{res}$, $\mathrm{tr}$ and 
the Weyl conjugations form a $C_{p^n}$-Mackey functor $\underline\pi_qX$, with trivial 
conjugations. In particular, $\mathrm{res}\circ\mathrm{tr}=p$ on $\pi_qX^{H_{s-1}}$.

\item The structure maps: 
  (in the notation of Theorem \ref{thmtr},  
$\mathrm{res}=F$ and $\mathrm{tr}=V$: by the definitions of \cite{ag}) 
 $F$ is the map induced by the inclusion of fixed points and $V$ is its transfer, 
 and by Hesselholt-Madsen \cite{hesselholt1, hmwitt} these, 
together with the cyclotomic restriction $R$, make $TR^\bullet_*(A;p)$ a Witt complex. 

\item $\underline\pi_0X\cong W_{\bullet+1}(A)$ as Green functors, each $\underline\pi_qX$ 
is a module over it, and $\mathrm{tr}\circ\mathrm{res}=p$. Thus, $\underline\pi_qX$ is a
 cohomological Mackey functor. In terms of $F$, $V$: $FV=VF=p$. 
	
\end{enumerate}
\end{theorem}

In (2), the cyclotomic restriction $R$ is a different operator, 
commuting with $F$ and $V$, and does not belong to the Mackey structure.
 For a commutative ring $A$, the maps $F$ (inclusion of fixed points), $V$ (transfer)
 and $R$ (cyclotomic restriction), together with the product and the circle operator $d$, 
satisfy the defining relations of a Witt complex over $A$ \cite{hmwitt, hmdrw, hesselholt1}. 

\begin{proof}

\emph{(i) Mackey structure:} For a $G$-spectrum $X$, the groups $\pi_q(X^H)$, 
$H\le G$, with the restrictions induced by inclusions of fixed points $X^K\to X^H$, 
the transfers, and the Weyl actions form a $G$-Mackey functor \cite{dress, lms}. 
 In particular, the double coset formula holds for these maps. 
 Here $G=C_{p^n}$ is regarded as a subgroup of $\mathbb{T}$. 
The group $C_{p^n}/H_s$ acts on $X^{H_s}$ by restriction of
 the action of the connected group $\mathbb{T}/H_s$. 
 Hence, every conjugation $c_g$ is induced by an element of a connected group, 
is homotopic to the identity, and acts trivially
 on homotopy groups. For $K=H_s$, $L=H=H_{s-1}$ the double coset formula reads 
$\mathrm{res}\,\mathrm{tr}=\sum_{x\in K/H}c_x=p$ 
 ($p$ double cosets, all $c_x=\mathrm{id}$). 
		
\emph{(ii)} is the identification of notions described in the paragraph before Lemma 
\ref{lemmackeychain}. The first part is definitional \cite{ag}, and the second part 
is the theorem of Hesselholt-Madsen (Q3c) in Subsection \ref{tabquoted}. 
   The general double coset formula of part (i) does not  identify 
$\mathrm{res}$ and $\mathrm{tr}$ with the de Rham-Witt operators. 
 That identification, namely, that these maps make $TR^\bullet_*(A;p)$ 
a Witt complex and correspond to $F$, $V$ 
under $\varepsilon$ (Theorem \ref{thmtr} (1)), comes from \cite{hesselholt1, hmwitt}. 
		
\emph{(iii) Cohomological relation:} for a commutative $\mathbb T$-ring spectrum such 
as $X=THH(A)$ each $\pi_*X^{H}$ is a graded commutative ring. 
  The restrictions are ring homomorphisms.
 The transfers satisfy Frobenius reciprocity (the projection formula) 
$\mathrm{tr}\bigl(x\,\mathrm{res}(y)\bigr)=\mathrm{tr}(x)\,y$ for $x\in\pi_0X^{H_{s-1}}$ 
and $y\in\pi_qX^{H_s}$. 
  This is the statement that the homotopy Mackey functors of a ring $G$-spectrum 
are Green functors acting on the homotopy Mackey functors of its module spectra 
\cite{dress, lms}. 
  It is used here for the Mackey functor $\underline\pi_*X$. 
By (Q4), $\underline\pi_0X=W_{\bullet+1}(A)$ with $\mathrm{res}=F$, $\mathrm{tr}=V$ 
the Witt vector operators \cite{hmwitt, hesselholt1}.
   Taking $x=1$ in the projection formula gives 
$\mathrm{tr}\,\mathrm{res}(y)=\mathrm{tr}(1)\,y$, and 
$\mathrm{tr}(1)=V(1)=VF(1)=p$ in $W_{s+1}(A)$ for an $\mathbb{F}_p$-algebra $A$ 
(multiplication by $p$ on Witt vectors of an $\mathbb F_p$-algebra is $VF$). 
   Here $\mathrm{tr} (1)$ is an element of the ring $\pi_0X^{H_s}=W_{s+1}(A)$, 
which acts on the module $\pi_qX^{H_s}$. The integer $p$ acts through the element  
$p\cdot1$ of this ring. The source of $x$ is $\pi_0X^{H_{s-1}}=W_s(A)$ and 
$\mathrm{res}(y)\in\pi_qX^{H_{s-1}}$. Hence, $\mathrm{tr}\,\mathrm{res}=p$ on  
$\pi_qX^{H_s}$ for every $q\ge 0$ and $s\ge 1$. By Lemma \ref{lemmackeychain} 
this is the statement that the Mackey functor is cohomological. 
		
\emph{Relation with Theorem \ref{thmdrwmackey}:} 
Theorem \ref{thmdrwmackey} is an algebraic statement about the system 
$(W_{s+1}\Omega^i_A,F,V)$. Theorem \ref{thmthhmackey} is a statement about the spectrum. 
They are independent proofs of the same relations, and (ii) is the only link between 
the two structures.
\end{proof}
	
 Let $p$ be odd and let $R$ be a smooth $\mathbb{F}_p$-algebra. 
Let $\varepsilon$ and $\sigma_r$ be as in Theorem \ref{thmtr} with $k=\mathbb{F}_p$, 
$W_r(k)=\mathbb{Z}/p^r$.  
Indexing is as follows: $i$ is the weight, $q$ the homotopy degree, $j=2i-q$ the form 
degree and $m=q-i$ the power of $\sigma$. Thus,  $q=j+2m$ and $i=j+m$.
 Weight decomposition of the homotopy Mackey functors are given by 

\begin{theorem} 
\label{thmweight}

\begin{enumerate}

\item[] 

\item[(1)] For all $q\ge 0$ the homotopy Mackey functor $\underline\pi_qTHH(R)$ 
decomposes canonically as a direct sum of sub-Mackey functors for $\mathrm{res}=F$ and 
$\mathrm{tr}=V$ as in Theorem \ref{thmthhmackey}. Each summand is also stable under the 
 cyclotomic restriction $R$,
\[
\begin{gathered}
\underline\pi_qTHH(R)=\bigoplus_{i}\mathcal I^i_q(R),\\
\mathcal I^i_q(R)(C_{p^s}):=\varepsilon\bigl(W_{s+1}\Omega_R^{2i-q}\bigr)\,
\sigma_{s+1}^{\,q-i}\subseteq TR^{s+1}_q(R;p),
\end{gathered}
\]
where $\mathcal I^i_q(R)=0$ unless $i\le q\le 2i$, equivalently $0\le 2i-q\le i$).

\item[(2)] For $i\le q\le 2i$, there is an isomorphism of Mackey functors, 
compatible with the module structures over $W_{\bullet+1}(R)$,
\[
\mathcal I^i_q(R)\;\cong\;M^{2i-q}_R,\qquad M^j_R(C_{p^s})=W_{s+1}\Omega^j_R,
\]
in $R$. The product adds weights, $d$ raises weight by one, and $F$, $V$ preserve weight.
	
\end{enumerate}

\end{theorem}
		
In (1), we call $i$ the \emph{weight}. The weight of $\varepsilon(\omega)\sigma^m$,  
$\omega\in W\Omega^j$, is $j+m$.
  The subgroups $\mathcal I^i_q(R)(C_{p^s})\subseteq TR^{s+1}_q(R;p)$ do not depend on the 
choice of the generators. If $\sigma'_r=u_r\sigma_r$ with $u_r\in W_r(\mathbb F_p)^\times$ 
are any other generators of the free $W_r(\mathbb F_p)$-modules $TR^r_2(\mathbb F_p;p)$ 
(compatible in $r$ or not), then  
 $\varepsilon(W_{s+1}\Omega^{j})\,\sigma'^{\,m}_{s+1}=\varepsilon(W_{s+1}\Omega^{j})\,
\sigma_{s+1}^m$ as subgroups, since $\varepsilon(\omega)\sigma'^{\,m}
=\varepsilon(u^m\omega)\sigma^m$ and $\omega\mapsto u^m\omega$ is a bijection. 
  The isomorphism of part (2) with $M^j_R$ uses a compatible system  
($F\sigma_{r+1}=\sigma_r$, $V\sigma_r=p\sigma_{r+1}$).

The theorem above is a statement about homotopy groups and homotopy Mackey functors. 
It does not identify a weight summand $\mathcal I^i_q(R)$ with the homotopy
 Mackey functor of a quotient of a filtration of the equivariant spectrum $THH(R)$.  
 It does not claim that the weight decomposition is induced by the BMS filtration. 
 The comparison with the BMS graded pieces is given in Proposition \ref{obsbms} 
(see also Remark \ref{remwhatismackey}).

\begin{proof}

\emph{Indexing check:} by Theorem \ref{thmtr} (2), 
\[
TR^{s+1}_q(R;p)=\bigoplus_{m\ge 0}\varepsilon(W_{s+1}\Omega_R^{q-2m})\sigma_{s+1}^m.
\]
  For $\omega\in W_{s+1}\Omega^{j}_R$ with $j=q-2m$ the element 
$\varepsilon(\omega)\sigma_{s+1}^m$ has weight $j+m=q-m=:i$. Thus, $m=q-i$ and $j=q-2m=2i-q$.  
  The conditions $m\ge 0$ and $j\ge 0$ read $q\ge i$ and $q\le 2i$, i.e., $i\le q\le 2i$, 
equivalently, $0\le j\le i$. 
  For example: $\mathcal I^i_{2i}$ has $j=0$, $m=i$, 
 $\mathcal I^i_{2i-1}$ has $j=1$, $m=i-1$, thus $i\ge 1$. $\pi_{2i-j}\mathrm{gr}^i$
  has $q=2i-j$, i.e., the same $j=2i-q$.
		
\emph{(1)-(2):} by Lemma \ref{lemoperators}, 
$F(\varepsilon(\omega)\sigma_{s+1}^m)=\varepsilon(F\omega)\sigma_s^m$ and 
$V(\varepsilon(\omega')\sigma_s^m)=\varepsilon(V\omega')\sigma_{s+1}^m$. 
  Thus, each summand $\mathcal I^i_q(R)$ is stable under $F$ and $V$ and carries 
the structure of $M^{q-2m}_R$, with $m=q-i$. 
  Conjugations are trivial by Theorem \ref{thmthhmackey} (i). 
  Restrictions and transfers between non-adjacent subgroups are the iterates 
  $F^{t-s}$, $V^{t-s}$ (Lemma \ref{lemmackeychain}). 
  Thus, compatibility for $F$ and $V$ gives compatibility for all of them. 
  Here $F=\mathrm{res}$ and $V=\mathrm{tr}$ are the restriction and transfer 
  by Theorem \ref{thmthhmackey} (ii). 
 Thus, these are sub-Mackey functors of the $\underline\pi_qTHH(R)$ and not only of 
the algebraic system. 
The direct sum decomposition is that of Theorem \ref{thmtr} (2). 
It is canonical in the following sense. 
 It depends a priori on the generators $\sigma_r$.  
 But each summand $\varepsilon(W_{s+1}\Omega^{q-2m}_R)\sigma_{s+1}^m$ is a 
$W_{s+1}(k)$-submodule and is unchanged if $\sigma_r$ is replaced by $u\sigma_r$ with $u$ 
a unit of $W_r(\mathbb F_p)$ (compatibly in $r$): 
$\varepsilon(\omega)(u\sigma)^m=\varepsilon(u^m\omega)\sigma^m$ and 
$\omega\mapsto u^m\omega$ is a bijection of $W_{s+1}\Omega^{q-2m}_R$.
 The product adds weights since $\varepsilon$ is multiplicative. 
 $d$ raises the weight by one since $d\varepsilon=\varepsilon d$,
 $d\sigma=0$ and $d$ raises form degree by one. 
 That follows from naturality of $\varepsilon$ and of $\sigma_r$ (Theorem \ref{thmtr} (3)).
		
\emph{Stability under $R$:} by Lemma \ref{lemoperators}, 
$R(\varepsilon(\omega)\sigma_{s+1}^m)=\varepsilon(R\omega)\,c_s^m\sigma_s^m$ 
with $c_s\in W_s(\mathbb F_p)$ independent of $R$, of $\omega$ and of $m$.  
    The element $\sigma_s^m$ and the form degree are unchanged. 
 Thus, the right-hand side belongs to the same summand $\mathcal I^i_q(R)(C_{p^{s-1}})$.
 The degree-two computation $TR^s_2(\mathbb F_p;p)=W_s(\mathbb F_p)\sigma_s$ 
 determines the shape of $R(\sigma_{s+1})=c_s\sigma_s$.   
    The target is free of rank one on $\sigma_s$.  
 Naturality along $\mathbb F_p\to R$ and multiplicativity of $R$ transfer 
it to every smooth $R$ (Lemma \ref{lemoperators}). 
    The independence of $c_s$ from $R$, $\omega$ and $m$ is used as follows. 
        $c_s$ is defined inside $TR^\bullet_*(\mathbb F_p;p)$. 
 The unit map $\mathbb F_p\to R$ induces a ring map 
$TR^\bullet_*(\mathbb F_p;p)\to TR^\bullet_*(R;p)$ commuting with 
$R$ and sending $\sigma_s$ to $\sigma_s$ 
(naturality of the Witt complex structure, Theorem \ref{thmtr} (1),(3)). 
     Multiplicativity of $R$ then gives $R(\sigma_{s+1}^m)=c_s^m\sigma_s^m$, 
and $R\varepsilon=\varepsilon R$ gives the formula for general $\omega$.
  By Theorem \ref{thmtr} (2), $c_s=p\lambda_{s+1}$ with $\lambda_{s+1}$ a unit. 
  But we do not require the value for stability. 
  The conclusion  which is needed is stability of each summand under $R$. 
  We do not claim that $(R,V)$ is a Mackey structure, 
which is $(\mathrm{res},\mathrm{tr})=(F,V)$. 
\end{proof}


\begin{remark}
\label{remwhatismackey}

 In the theorem above,  
the decomposition of part (1) is called canonical although it is written with the generators 
$\sigma_r$. 
  Each summand $\varepsilon(W_{s+1}\Omega^{j}_R)\sigma_{s+1}^m$ is a $W_{s+1}(k)$-submodule, 
 thus it is unchanged if $\sigma_{s+1}$ is replaced by $u\sigma_{s+1}$ with 
$u\in W_{s+1}(\mathbb F_p)^\times$. 
  This multiplies the summand by the unit $u^m$.  
  The decomposition therefore does not depend on the choice of the generators.
  It defines, for every smooth $\mathbb{F}_p$-algebra $R$ and $p$ odd, 
 weight-graded homotopy Mackey functors $\mathcal I^i_q(R)$, 
 canonical  in $R$, with the full Mackey structure  
 (Lemma \ref{lemmackeychain}). 
    Taken into account (Q7) (see Proposition \ref{obsbms}),  
it shows that at the trivial subgroup they have the same underlying groups as the homotopy 
groups of the BMS graded pieces. 
  This is an abstract isomorphism of groups with no map between  
$\mathcal I^i_q(R)(e)$ and $\pi_q\mathrm{gr}^iTHH(R;\mathbb Z_p)$ constructed.
    We use the notation $\mathcal I^i_q(R)$ for the weight summand of $\underline\pi_qTHH(R)$.  
The notation $\underline\pi_q\mathrm{gr}^iTHH(R)$ is not used for it, 
 since we do not construct spectrum $\mathrm{gr}^iTHH(R)$. 
    It is not known if the weight decomposition coincides   
with the filtration induced by the BMS filtration on $\pi_*THH(R)$, and 
 if $\mathrm{gr}^iTHH(R)$ is realized as a $C_{p^n}$-spectrum with these homotopy 
Mackey functors. 
    For polynomial algebras the equivariant structure of the BMS filtered pieces 
is studied in \cite{HKS}.  
  The operators are identified as in the paragraph before Lemma \ref{lemmackeychain}: 
 $F=\mathrm{res}$ (inclusion of fixed points) 
and $V=\mathrm{tr}$ (transfer) of the spectrum. 
 Thus, $FV=p$ is the double coset formula for the maps (Theorem \ref{thmthhmackey} (i)). 
 $R$ the cyclotomic restriction, is a different map. 
 $\varphi_p:THH(A)\to THH(A)^{tC_p}$ is the Nikolaus-Scholze cyclotomic Frobenius.
  These are four are distinct maps. 
The Hesselholt-Madsen comparison (Theorem \ref{thmthhmackey} (ii)) 
 identifies the Mackey functor with the de Rham-Witt system. 
\end{remark}
	
 In the proposition below, given (Q7) we make comparison with the BMS graded pieces.  
Let $p$ be odd, $R$ a smooth $\mathbb F_p$-algebra and $\mathcal I^i_q(R)$ as in 
Theorem \ref{thmweight}. 

\begin{proposition}
\label{obsbms}

\begin{enumerate}

\item[]

\item[(a)] \emph{BMS}: for every $i\ge 0$ and $q$,  
\[
\pi_q\,\mathrm{gr}^iTHH(R;\mathbb Z_p)\cong H^{2i-q}
\bigl(\mathrm{gr}^i_{\mathcal N}\widehat\Delta_R\{i\}\bigr),
\]
where $\widehat\Delta_R$ is Nygaard-completed prismatic cohomology. 
 This is \cite{bms},  
 the formula $\mathrm{gr}^nTHH(A;\mathbb Z_p)
\simeq\mathrm{gr}^n_{\mathcal N}\widehat\Delta_A\{n\}[2n]$, and involves no smoothness.
	
\item[(b)] \emph{Given (Q7) of Subsection \ref{tabquoted}},   
 at the trivial subgroup, $\mathcal I^i_q(R)(e)\cong\Omega_R^{2i-q}$. 

\end{enumerate}
\end{proposition}

In (b), for $R$ smooth over $\mathbb F_p$ the Nygaard graded pieces are the 
conjugate-filtration 
pieces, \cite{bms}, see also \cite{mathew}.  
 This agrees with $\pi_q\,\mathrm{gr}^iTHH(R;\mathbb{Z}_p)$: 
$\pi_{2i-j}\mathrm{gr}^iTHH(R;\mathbb{Z}_p)\cong\Omega^j_R$ for $0\le j\le i$, 
and $\pi_*\mathrm{gr}^i=0$ otherwise. 
 \cite{bms} gives the identification of the Nygaard graded 
pieces with the conjugate-filtration pieces.  
  Without (Q7) the only (a) remains, together with the equality  
$\mathcal I^i_q(R)(e)=\Omega^{2i-q}_R$ at the level of $THH$  
(Hochschild-Kostant-Rosenberg and B\"okstedt), which does not use the BMS filtration.

(b) is an isomorphism of abstract groups at the trivial subgroup 
$e\subset C_{p^n}$. 
 Here we do not construct a map between $\mathcal I^i_q(R)(e)$ 
and $\pi_q\mathrm{gr}^iTHH(R;\mathbb Z_p)$.  
 It is not known if the weight decomposition is induced 
 by the BMS filtration on $\pi_*THH(R)$, and, therefore,
 no filtration of a Nikolaus-Scholze cyclotomic spectrum results. 

\begin{proof}

At $s=0$ the decomposition is $\pi_qTHH(R)=\bigoplus_m\Omega_R^{q-2m}\sigma^m$ 
(Hochschild-Kostant-Rosenberg and B\"okstedt). 
  The weight $i$ means $m=q-i$, form degree $2i-q$. 
   The statement on $\mathrm{gr}^i$ comes from \cite{bms}: 
     $\mathrm{gr}^iTHH(R;\mathbb{Z}_p)\simeq\mathrm{gr}^i_{\mathcal N}
\widehat\Delta_R\{i\}[2i]$. 
  For $R$ smooth over $\mathbb{F}_p$ the Nygaard graded piece 
is identified, via the divided Frobenius. 
 With the $i$-th part    
 $\mathrm{Fil}^{\mathrm{conj}}_i\Omega^\bullet_R=\tau^{\le i}F_*\Omega^\bullet_R$ 
of the conjugate filtration of the de Rham complex 
(cohomological grading, Frobenius twist and Breuil-Kisin twist trivial over 
$\mathbb{F}_p$ up to isomorphism).  

\emph{Degree check:} for a cochain complex $C$, $\pi_n(C[2i])=H^{2i-n}(C)$. 
Hence, $\pi_{2i-j}\mathrm{gr}^iTHH(R;\mathbb Z_p)
=H^j(\mathrm{Fil}^{\mathrm{conj}}_i\Omega^\bullet_R)$, which equals 
  $H^j(F_*\Omega^\bullet_R)\cong\Omega^j_R$ for $0\le j\le i$ by the Cartier isomorphism 
(Proposition \ref{propcartier-unconditional}). 
    It vanishes for $j>i$ (truncation) and $j<0$. 
For $R=\mathbb F_p$ this gives $\pi_{2i}\mathrm{gr}^i=\mathbb F_p$ and vanishes otherwise. 
 This matches $\pi_*THH(\mathbb F_p)=\mathbb F_p[\sigma]$. Part (a) is \cite{bms} (Q6). 
    Part (b) is the above computation taking into account (Q7) (identification of the Nygaard 
graded pieces with the conjugate-filtration pieces, \cite{bms}, see \cite{mathew}).  
\end{proof}

\begin{corollary}
\label{cormackeykx}

Let $R=\mathbb{F}_p[x]$, $p$ odd. 
Then $\mathcal I^i_{2i}(R)\cong W_{\bullet+1}(\mathbb{F}_p[x])$ for $i\ge 0$, 
$\mathcal I^i_{2i-1}(R)\cong W_{\bullet+1}\Omega^1_{\mathbb{F}_p[x]}$ for $i\ge 1$, 
and $\mathcal I^i_q(R)=0$ for all other $(i,q)$. 
 The Mackey functors $W_{s+1}\Omega^1_{\mathbb{F}_p[x]}$ are described, 
with their restrictions $F$ and transfers $V$, by the basis and the formulas of Subsection 
\ref{ssecdomino} at level $r=s+1$. 
 In particular, the weight-$i$ Mackey functor $\mathcal I^i_{2i-1}(\mathbb{F}_p[x])$ 
is $W_{\bullet+1}\Omega^1$ for $i\ge 1$, and 
$\mathcal I^0_0(\mathbb{F}_p[x])=W_{\bullet+1}(\mathbb{F}_p[x])$. 
 \end{corollary}

The last statement concerns weight summands of $\underline\pi_*THH$, 
not a spectrum $\mathrm{gr}^i$. 

\begin{proof}

For $R=\mathbb{F}_p[x]$, $\Omega^j_R=0$ for $j\ge 2$, thus only $2i-q\in\{0,1\}$  
contributes in Theorem \ref{thmweight} (2). 
\end{proof}

Let $I$ be a set, $(G_w)_{w\in I}$ abelian groups with decreasing filtrations 
$\mathrm{Fil}^mG_w$, $m\ge 0$, $\mathrm{Fil}^0G_w=G_w$.  
  Let $\widehat G$ be the group of \emph{admissible} families $(\omega_w)$, 
i.e., those with $\omega_w\in\mathrm{Fil}^mG_w$ 
for all but finitely many $w$, for every $m$. 
  Let $\tau:I\to I$ be a bijection and  
$\varphi_w:G_w\to G_{\tau w}$ bijective homomorphisms with 
$\varphi_w(\mathrm{Fil}^mG_w)\subseteq\mathrm{Fil}^{(m-1)^+}G_{\tau w}$ and 
$\varphi_w^{-1}(\mathrm{Fil}^mG_{\tau w})\subseteq\mathrm{Fil}^mG_w$ for all $m$, $w$.  
 The Admissible-family criterion is formulated in 

\begin{lemma}
\label{lemadmissible}

$\varphi=\bigoplus\varphi_w$ maps $\widehat G$ into $\widehat G$ and 
is a bijection of $\widehat G$. 

\end{lemma}

\begin{proof}

$\varphi$ preserves admissibility by the first inclusion (and $\tau$ injective). 
 The family $\eta=(\eta_{w'})$ has the preimage $\omega_w:=\varphi_w^{-1}(\eta_{\tau w})$. 
 It is admissible since $\omega_w\notin\mathrm{Fil}^mG_w$ implies that 
 $\eta_{\tau w}\notin\mathrm{Fil}^mG_{\tau w}$ by the second inclusion, which happens for
 finitely many $\tau w$ only, 
 hence, (as $\tau$ is bijective, so that every $w'$ is some $\tau w$) 
 for finitely many $w$. 
 Injectivity is that of each $\varphi_w$ together with bijectivity of $\tau$. 
\end{proof}

 Note that in Proposition \ref{propfk} below, $I=\mathbb Z[1/p]_{>0}$, $\tau(w)=pw$, 
and the surjectivity of $\tau$ (on the positive rational weights) is used in the proof. 
 The filtration inclusions are verified in part (b$'$) and the lemma is applied in part (c).

\begin{proposition}
\label{propfk}

Let $k$ be a perfect field of characteristic $p>2$ and $R=k[x]$. Then $W\Omega^i_R=0$ for
 $i\ge 2$, and the Frobenius-semilinear map $F:W\Omega^1_R\to W\Omega^1_R$ is bijective.
   In degree zero, $F$ is injective but not surjective. 
\end{proposition}

This concerns the completed module $W\Omega^1_R=\varprojlim_rW_r\Omega^1_R$ only. 
It is not a statement about finite generation (see Remark \ref{remaffine-witt}).

\begin{proof}

The proof is organized along the four points on which bijectivity depends: 

\emph{(a)} the filtration on each weight space and the description of $W\Omega^1_R$ by 
admissible families; 

\emph{(b)} the shift of the filtration under $F$ and its weightwise inverse; 

\emph{(c)} admissibility of the inverse image of an admissible family; 

\emph{(d)} the degree-zero statement.
	
\medskip 		
\emph{(a) Weight spaces, filtration, admissible families:} For a weight 
$w\in\mathbb{Z}[1/p]_{>0}$ set $s(w)=\max(0,-v_p(w))$. 
  By the basis of Subsection \ref{ssecdomino}, 
$(W_r\Omega^1_R)_w$ is $W_r(k)e_w$ for integral $w$, 
and consists of the elements $dV^s(b[x]^j)$, $b\in W_{r-s}(k)$, for $w=j/p^s$, 
$s\ge 1$, $p\nmid j$ (zero if $s\ge r$).
  Set $G_w=\varprojlim_r(W_r\Omega^1_R)_w$. 
 In every case $G_w\cong W(k)$ via the coefficient $b$. 
The kernel $\mathrm{Fil}^mG_w$ of $G_w\to(W_m\Omega^1_R)_w$ 
is $p^{\max(m-s(w),0)}W(k)$. 
 The coordinate $b$ is reduced modulo $p^{m-s}$ at level $m$, 
and the target is $0$ if $m\le s$. 
 Since $R$ preserves weights and every element of $W_r\Omega^1_R$ is a finite sum of 
weight-homogeneous elements. 
 An element $\theta=(\theta_r)_r$ of $W\Omega^1_R$ is the same as a family $(\omega_w)_w$, 
$\omega_w\in G_w$, which is admissible, 
 for every $m$, $\omega_w\in\mathrm{Fil}^mG_w$ 
for all but finitely many $w$ (since $\theta_{m,w}=0$ iff $\omega_w\in\mathrm{Fil}^mG_w$, 
and $\theta_m$ has finitely many nonzero components).
   Conversely, an admissible family defines 
$\theta_m=\sum_w(\omega_w\bmod\mathrm{Fil}^m)$, a finite sum.
  This is the sense in which 
$W\Omega^1_R$ is a completed direct sum. The topology is that of 
$\mathrm{Fil}^m=\ker(W\Omega^1_R\to W_m\Omega^1_R)$ (the $V$-adic topology).
			 
\emph{(b) The shift of the filtration under $F$:}  
$F:W\Omega^1_R\to W\Omega^1_R$ is the limit of $F:W_{r+1}\Omega^1_R\to W_r\Omega^1_R$
 and maps $G_w$ to $G_{pw}$. 
In the coordinate $b$ it is given as follows. 

 (1) For integral $j$,   $F:G_w\to G_{pw}$ in coordinates:  
$b\mapsto\sigma(b)$, $\mathrm{Fil}^mG_w=p^mW(k)$, $\mathrm{Fil}^mG_{pw}=p^mW(k)$. 
 
(2) For $j/p$, $p\nmid j$, $F:G_w\to G_{pw}: b\mapsto jb$, 
$\mathrm{Fil}^mG_w=p^{\max(m-1,0)}W(k)$, $\mathrm{Fil}^mG_{pw}=p^mW(k)$. 

  (3) For $j/p^s$, $s\ge 2$, $p\nmid j$, 
$F:G_w\to G_{pw}: b\mapsto b$,  
$\mathrm{Fil}^mG_w=p^{\max(m-s,0)}W(k)$,  $\mathrm{Fil}^mG_{pw}=p^{\max(m-s+1,0)}W(k)$.

The formulas are: $F(b\,e_j)=\sigma(b)e_{pj}$ as $F(d[x])=[x]^{p-1}d[x]$.  
 $F(dV(b[x]^j))=d(b[x]^j)=jb\,e_j$ by $FdV=d$ and $dW(k)=0$.  
 $F(dV^s(b[x]^j))=dV^{s-1}(b[x]^j)$ for $s\ge 2$ 
 by $FdV=d$ applied to $y=V^{s-1}(b[x]^j)$. 
   The levels match: for $w=j/p^s$ the source at level $r+1$ has $b\in W_{r+1-s}(k)$ and 
the target at level $r$ has $b\in W_{r-(s-1)}(k)=W_{r+1-s}(k)$. 
  Since $k$ is perfect, $\sigma$ is bijective on $W(k)$, and $j\in W(k)^\times$ 
for $p\nmid j$. 
  Thus, $F:G_w\to G_{pw}$ is bijective for every $w$, and $w\mapsto pw$ 
is a bijection of $\mathbb{Z}[1/p]_{>0}$. 
 Integral $p$-divisible weights come from integral weights, 
integral weights prime to $p$ from weights $j/p$, and $j/p^{s-1}$ from $j/p^s$.  

  In (1)-(3): $F(\mathrm{Fil}^mG_w)\subseteq\mathrm{Fil}^{m-1}G_{pw}$, 
 equality in (2) and (3) and in (1) even subset of $\mathrm{Fil}^m$, and   
\[
F^{-1}(\mathrm{Fil}^mG_{pw})\subseteq\mathrm{Fil}^mG_w\qquad\text{for all }w,m:
\]
 in (1): $\sigma^{-1}(p^mW)=p^mW$; row 2: $j^{-1}p^mW=p^mW\subseteq p^{\max(m-1,0)}W$. 
In (3): $p^{\max(m-s+1,0)}W\subseteq p^{\max(m-s,0)}W$. 
Thus, $F$ and its inverse for each weight change 
the $V$-adic filtration by at most one part. 
			
\emph{(b$'$) (1)-(3) verification of the two inclusions, for every $m\ge 0$:}  
 write $W=W(k)$, $x^+=\max(x,0)$, 
 thus $\mathrm{Fil}^mG_w=p^{(m-s(w))^+}W$ in the coordinate $b$. 
 Take $\mathrm{Fil}^{m-1}$ as $\mathrm{Fil}^{(m-1)^+}$, that is, $\mathrm{Fil}^0=G_{pw}$ 
for $m=0$. We check: 
 (I) $F(\mathrm{Fil}^mG_w)\subseteq\mathrm{Fil}^{(m-1)^+}G_{pw}$ and 
(II) $F^{-1}(\mathrm{Fil}^mG_{pw})\subseteq\mathrm{Fil}^mG_w$ 
in each of the three types of weight, they partition $\mathbb Z[1/p]_{>0}$.  

\quad \emph{(1):} $w=j$ integral,  $s(w)=s(pw)=0$, $F=\sigma$ in coordinates, 
a bijection of $W$ with $\sigma(p^mW)=p^mW$.  
(I): $F(p^mW)=p^mW\subseteq p^{(m-1)^+}W$ since $m\ge (m-1)^+$. 
(II): $F^{-1}(p^mW)=\sigma^{-1}(p^mW)=p^mW=\mathrm{Fil}^mG_w$. 

\quad \emph{(2):} $w=j/p$, $p\nmid j$, $s(w)=1$, $s(pw)=0$,
 $F=$ multiplication by the unit $j$. 
$\mathrm{Fil}^mG_w=p^{(m-1)^+}W$ and $\mathrm{Fil}^mG_{pw}=p^mW$. 
(I): $F(p^{(m-1)^+}W)=p^{(m-1)^+}W=\mathrm{Fil}^{(m-1)^+}G_{pw}$ 
for $m=0$: $W=\mathrm{Fil}^0$; for $m\ge 1$: $p^{m-1}W=\mathrm{Fil}^{m-1}$. 
(II): $F^{-1}(p^mW)=p^mW\subseteq p^{(m-1)^+}W$ for all $m\ge 0$, 
cases $m=0$, $1$, $\ge 2$ are $W\subseteq W$, $pW\subseteq W$, $p^mW\subseteq p^{m-1}W$.

\emph{(3):} $w=j/p^s$, $s\ge 2$, $p\nmid j$, $s(pw)=s-1$, 
$F=\mathrm{id}$ in coordinates. 
$\mathrm{Fil}^mG_w=p^{(m-s)^+}W$, $\mathrm{Fil}^mG_{pw}=p^{(m-s+1)^+}W$.
(I): for $m\ge 1$, $F(\mathrm{Fil}^mG_w)=p^{(m-s)^+}W=\mathrm{Fil}^{m-1}G_{pw}$ 
 since $(m-1)-(s-1)=m-s$. For $m=0$ both sides are $W$ as $(1-s)^+=0$. 
(II): $F^{-1}(\mathrm{Fil}^mG_{pw})=p^{(m-s+1)^+}W\subseteq p^{(m-s)^+}W$ since
 $(m-s+1)^+\ge (m-s)^+$, the range $m\le s$, where $(m-s)^+=0$, is included.

The transition between $s=1$ and $s\ge 2$ is the passage from (3) to (2). 
 Only (2) has the factor $j$ from $FdV=d$ and $d(b[x]^j)=jb\,e_j$, 
 and only (2) changes $s$ from $1$ to $0$. 
These verifications hold for every odd $p$,  
every perfect $k$ and every $m$. 

\emph{(c) Injectivity, surjectivity, admissibility of the inverse image:} 

 \emph{Injective:} if $F(\omega)=0$ then each $F(\omega_w)=0$, thus $\omega_w=0$. 
 This is Lemma \ref{lemadmissible} for $I=\mathbb Z[1/p]_{>0}$, $\tau(w)=pw$, 
the bijectivity of $\tau$ having been checked in (b). 

 \emph{Surjective:} given an admissible $(\eta_{w'})_{w'}$ set 
$\omega_w:=F^{-1}(\eta_{pw})\in G_w$. 
 For each $m$, if $\omega_w\notin\mathrm{Fil}^mG_w$ then
 $\eta_{pw}=F(\omega_w)\notin\mathrm{Fil}^mG_{pw}$ by the inclusion 
$F^{-1}(\mathrm{Fil}^m)\subseteq\mathrm{Fil}^m$ of (b), 
which happens for only finitely many $w$ 
(admissibility of $\eta$, and $w\mapsto pw$ injective). 
Thus, $(\omega_w)$ is admissible, and $F(\omega)=\eta$. 
Thus, $F$ is a bijection of $W\Omega^1_R$ and a homeomorphism for the $V$-adic topology 
(the two inclusions of (b)). 
That bijectivity on weight spaces suffices here is 
the admissibility statement proved.
 No condition across weights is lost: 
by (a) an element of $W\Omega^1_R$ \emph{is} an admissible family. 
 $F$ and the inverse act in each weight 
(they only permute the index set by $w\mapsto pw$). 
The inverse family is computed in the limit groups $G_w$.  
Thus, compatibility with the transition maps $R$ is automatic because $F$ commutes with $R$. 
			
\emph{(d) Degree zero:} $W\Omega^0_R=W(R)$ is described in the same way, 
with $G^0_w=W(k)$ via $a\mapsto a[x]^j$, $w=j$ integral, 
or $V^s(a[x]^j)$, $w=j/p^s$, 
and $F(a[x]^j)=\sigma(a)[x]^{pj}$, $F(V^s(a[x]^j))=pV^{s-1}(a[x]^j)$. 
 Since $W(k)$ is $p$-torsion free, $F$ is injective on each $G^0_w$, hence on $W(R)$. 
It is not surjective: $F$ maps $G^0_w$ to $G^0_{pw}$, 
thus the weight-one component of $F(\theta)$ is $F$ of the weight-$1/p$ component $V(a[x])$ 
of $\theta$, i.e., $p\,a[x]$ with $a\in W(k)$. 
  The Teichm\"uller element $[x]$ has weight one component $1\cdot[x]$, and $1\notin pW(k)$.
    Finite generation of $W\Omega^1_{k[x]}$ over $W(k[x])$ remains an open question 
(see Remark \ref{remaffine-witt}). 
\end{proof}
			
\section{Azumaya algebras and $THH$}
\label{azumaya}

\subsection{Example: the Weyl algebra over \texorpdfstring{$\mathbb{F}_p$}{F\_p}}
\label{ssecweyl}
	
Let $A_{1,\hbar}=\mathbb{F}_p[\hbar]\langle x,y\rangle/(xy-yx-\hbar)$, with $\hbar$ a central 
indeterminate. The coefficient ring is $\mathbb{F}_p[\hbar]$, or $\mathbb{F}_p[[\hbar]]$ for 
the formal deformation, $\hbar$ is not an element of $\mathbb{F}_p$. Its center contains 
$Z=\mathbb{F}_p[\hbar,x^p,y^p]$, since $[x^p,y]=px^{p-1}\hbar=0$. We have the following: 

\begin{enumerate}

\item for a scalar $\lambda\in\mathbb{F}_p^\times$ the specialization $\hbar=\lambda$ is
 isomorphic to $A_{1,1}$, replace $y$ by $\lambda^{-1}y$. $A_{1,1}$ is an Azumaya 
algebra of degree $p$ over its center $\mathbb{F}_p[x^p,y^p]$ \cite{revoy, ko}. Hence, 
 $A_{1,\hbar}[\hbar^{-1}]$ is Azumaya of degree $p$ over $Z[\hbar^{-1}]$.

\item At $\hbar=0$ the fiber is the commutative algebra $\mathbb{F}_p[x,y]$, free of rank 
$p^2$ over $\mathbb{F}_p[x^p,y^p]$ but \emph{not} Azumaya. 
 The family is Azumaya only over $\hbar\ne 0$.

\item $A_{1,\hbar}$ is a deformation of $\mathbb{F}_p[x,y]$, not of the subalgebra 
$\mathbb{F}_p[x^p,y^p]$.

	\end{enumerate}

An Azumaya algebra does not require to be globally Morita equivalent to its center unless 
its Brauer class vanishes. 
 Thus, $THH(A_{1,1})$ cannot be compared with $THH(Z)$ by a global 
Morita argument. 
  The degree $p$ is not invertible, thus the argument of Theorem \ref{thmtame} 
for the \emph{inclusion} $Z\to A_{1,1}$ breaks down. 
  The inclusion induces on $\pi_0$ of the relative Hochschild homology $HH(A_{1,1}/Z)=Z[0]$ 
the map $z\mapsto\mathrm{trd}(1)z=pz=0$.  
  A property of the inclusion is that $THH(A_{1,1})$ and $THH(Z)$ differ.  
 We prove the following module level statement, Nakayama lemma  
for connective modules. The cyclotomic question is discussed in Remark \ref{remposition}. 
	
\begin{lemma}
\label{lemnakayama}

  Let $T$ be a connective $E_\infty$-ring spectrum with an $E_\infty$-map 
$T\to B$ to a connective ring spectrum $B$ inducing an isomorphism $\pi_0T\cong\pi_0B$, 
and let $C$ be a connective $T$-module with $C\otimes_TB\simeq 0$. Then $C\simeq0$. 

\end{lemma}

\begin{proof}
 Suppose $C\not\simeq 0$. Since $C$ is connective, $\pi_*C$ is concentrated 
in degrees $\ge 0$, and it is not identically zero. Thus, there is a minimal $m\ge 0$ with  
$\pi_mC\ne 0$. Then $\Sigma^{-m}C$ is a connective $T$-module and by \cite{HA} 
(the base-change formula for $\pi_0$ of a tensor product of connective modules over a 
connective $E_\infty$-ring; here $\Sigma^{-m}C$ and $B$ are connective $T$-modules), 
$\pi_0(\Sigma^{-m}C\otimes_TB)\cong\pi_0(\Sigma^{-m}C)\otimes_{\pi_0T}\pi_0B\cong\pi_mC\ne 0$. 
But $\pi_m(C\otimes_TB)=0$ since $C\otimes_TB\simeq0$. Thus, we get a contradiction. 
\end{proof}

\begin{proposition}
\label{propazumayamodule}

Let $Z$ be a commutative ring and $A$ an Azumaya $Z$-algebra of any degree.  
 Then $THH(A)\simeq THH(Z)$ as $THH(Z)$-modules, non-canonically. In particular, 
for $A=A_{1,1}$ and $Z=\mathbb{F}_p[u,v]$ with $u=x^p$, $v=y^p$, there is an isomorphism of 
$\pi_*THH(Z)$-modules
\[
\pi_*THH(A_{1,1})\;\cong\;\Omega^*_{Z/\mathbb{F}_p}\otimes_{\mathbb{F}_p}\mathbb{F}_p[\sigma],
\qquad|\sigma|=2.
\]
\end{proposition} 

\begin{proof}

\emph{Part 1, Module structure, augmentation, base change:} $Z$ is 
commutative and $Z\to A$ belongs to the center. 
 Thus, $A$ is an $E_1$-algebra in $\mathrm{Mod}_Z$
 and $Z\otimes A\to A$ is a map of $E_1$-rings. 
 Since $THH$ is lax symmetric monoidal, 
$THH(A)$ is a module over the $E_\infty$-ring $T:=THH(Z)$ and $THH(\iota):T\to THH(A)$ is 
$T$-linear.
  The $E_\infty$-ring $T=Z\otimes S^1$ is connective with $\pi_0T=HH_0(Z)=Z$, 
and the map $\epsilon:T\to Z$ induced by $S^1\to\mathrm{pt}$ is an $E_\infty$-map with 
$\pi_0\epsilon=\mathrm{id}_Z$. 
  This is the map $T\to Z$ used for all base changes below. 
Moreover, $THH(A)\otimes_TZ\simeq HH(A/Z)$, where $\otimes_T$ is the relative tensor product 
of $T$-modules, $Z$ being a $T$-module via $\epsilon$. $HH(A/Z)$ is the Hochschild 
homology of the $E_1$-$Z$-algebra $A$. 
  I.e., the realization of the cyclic bar construction 
$[m]\mapsto A^{\otimes_Z(m+1)}$. 

Indeed, let $B_m:=A^{\otimes_{\mathbb S}(m+1)}$ and 
$S_m:=Z^{\otimes_{\mathbb S}(m+1)}$. These are simplicial objects (the cyclic bar 
constructions over $\mathbb S$) with $|B_\bullet|=THH(A)$, $|S_\bullet|=THH(Z)=T$, where 
$S_\bullet$ is a simplicial $E_\infty$-ring, $B_\bullet$ is a simplicial module over it.  
 The ring map $Z\to A$ is central, thus $A$ is a $Z$-module and $B_m$ is an $S_m$-module 
through the factorwise action.  
  The multiplication maps $\mu_m:S_m\to Z$ form a map of 
simplicial $E_\infty$-rings to the constant simplicial ring $Z$. 
 For $Z$-modules $M_0$, $\dots$, $M_m$ one has  
$(M_0\otimes_{\mathbb S}\cdots\otimes_{\mathbb S}M_m) 
\otimes_{Z^{\otimes_{\mathbb S}(m+1)}}Z\simeq M_0\otimes_Z\cdots\otimes_ZM_m$, 
 base change of an external tensor product along the multiplication 
$Z^{\otimes_{\mathbb S}(m+1)}\to Z$.  
   Applied to $M_i=A$ this is 
$B_m\otimes_{S_m}Z\simeq A^{\otimes_Z(m+1)}$, compatibly with faces and degeneracies, 
since these are induced by the multiplications and units of $A$ and $Z$.
 Hence, $|B_\bullet\otimes_{S_\bullet}Z|\simeq HH(A/Z)$. 
 On the other hand, geometric realization  
of simplicial objects is a colimit over the sifted category $\Delta^{\mathrm{op}}$. 
 It commutes with the (colimit-defined) relative tensor product $-\otimes_{S}-$ computed as a 
bar construction. 
 The realization of the constant simplicial object $Z$ is $Z$. 
 Thus, $|B_\bullet\otimes_{S_\bullet}Z|\simeq|B_\bullet|\otimes_{|S_\bullet|}|Z|
=THH(A)\otimes_TZ$, 
  the map $|S_\bullet|\to|Z|=Z$ being $\epsilon$, the map induced by $S^1\to\mathrm{pt}$. 
  All spectra here are connective: 
  $THH$ of a discrete ring is connective, $T$ is a connective 
$E_\infty$-ring, $THH(A)$ a connective $T$-module and $Z$ a connective $T$-algebra via 
$\epsilon$. 
  So that the base change $-\otimes_TZ$ and the identification of $\pi_0$ of a 
base change of connective modules (Q9) apply, see also \cite{kn} for the cyclic bar 
construction formalism. 

\emph{Part 2, Relative Hochschild homology:} $A$ is projective over  
$A^e=A\otimes_ZA^{\mathrm{op}}$, 
  given by the separability of an Azumaya algebra. 
 Thus, $HH_q(A/Z)=\mathrm{Tor}_q^{A^e}(A,A)=0$ for $q>0$ and $HH_0(A/Z)=A/[A,A]$, 
where $A/[A,A]=\mathrm{coker}(A\otimes_ZA\xrightarrow{a\otimes b\mapsto ab-ba}A)$. 
Thus, $HH(A/Z)\simeq(A/[A,A])[0]$. 
		
\emph{Part 3, Reduced trace and $A/[A,A]\cong Z$:} The degree of $A$ is 
a locally constant function on the quasi-compact space $\mathrm{Spec}\,Z$. Hence, it takes 
finitely many values, and $Z=Z_1\times\cdots\times Z_k$ with $A=\prod A_i$, $A_i$ of constant 
degree $n_i$ over $Z_i$. 
  Since $THH$ commutes with finite products of rings, and $\pi_0$, 
$A/[A,A]$ and the reduced trace are formed componentwise. 
  We may assume that the degree is a constant $n$. 
  Choose a faithfully flat \'etale $Z\to Z'$ and an isomorphism 
$\phi:A\otimes_ZZ'\cong M_n(Z')$. 
 Set $\mathrm{trd}:=\mathrm{tr}\circ\phi$ on $A\otimes Z'$. 
It is independent of $\phi$ and of the cover. 
 Two covers are compared on a common refinement, 
where both trivializations are defined. 
 Two choices of $\phi$ differ by an automorphism of 
$M_n(Z'')$ for the local rings $Z''$ of $Z'$, which is inner (Skolem-Noether) and does not 
change the trace. 
 Hence, it descends to a $Z$-linear map $\mathrm{trd}:A\to Z$, compatible 
with arbitrary base change $Z\to Z_1$, and $\mathrm{trd}(xy)=\mathrm{trd}(yx)$. 
  Thus, it induces $\overline{\mathrm{trd}}:A/[A,A]\to Z$. 
  Formation of $A/[A,A]$, a cokernel of a map of tensor 
products, commutes with arbitrary base change (right exactness). 
  After the cover, 
$[M_n(Z'),M_n(Z')]$ is the module of trace-zero matrices. 
 It contains $E_{ij}=[E_{ii},E_{ij}]$ for $i\neq j$ and $E_{ii}-E_{jj}=[E_{ij},E_{ji}]$. 
   $\mathrm{tr}:M_n(Z')/[M_n,M_n]\to Z'$ is an isomorphism ($\mathrm{tr}\,E_{11}=1$). 
 Since being an isomorphism is local for faithfully flat descent, 
$\overline{\mathrm{trd}}:A/[A,A]\to Z$ is an isomorphism and $\mathrm{trd}$ is surjective. 
 Also, $\mathrm{trd}(1_A)=\mathrm{tr}(\mathrm I_n)=n$.
		
 \emph{Part 4, The map:} Choose $a\in A$ with $\mathrm{trd}(a)=1$ and let 
$f:T\to THH(A)$ be the $T$-linear map with $f(1)=[a]\in\pi_0THH(A)=A/[A,A]$, 
 $T$ is free of rank one on $1$. 
 Then $f\otimes_TZ:Z\to HH(A/Z)\simeq Z[0]$ is on $\pi_0$ the map 
$z\mapsto\overline{\mathrm{trd}}(z[a])=z$, which is an equivalence. 
 The identification 
 $\pi_0(THH(A)\otimes_TZ)=\pi_0THH(A)\otimes_{\pi_0T}\pi_0Z=A/[A,A]$ is (Q9).  
Since $\pi_0\epsilon=\mathrm{id}_Z$, 
the map $\pi_0THH(A)\to\pi_0(THH(A)\otimes_TZ)$ is the 
identity of $A/[A,A]$. 
 Thus, the reduced-trace isomorphism of part 3, which is compatible 
with base change, is the one that computes $f\otimes_TZ$ on $\pi_0$. 
  Let $C$ be the cofiber of $f$. 
 It is a connective $T$-module and $C\otimes_TZ\simeq 0$.  
Lemma \ref{lemnakayama} applies with $B=Z$ since $T$ connective $E_\infty$, $\epsilon$ an 
isomorphism on $\pi_0$, $C$ connective. 
 Thus,  $C\simeq0$ and $f$ is an equivalence of $T$-modules. 
 Hence, $THH(A)\simeq THH(Z)$ as $THH(Z)$-modules. 
 For $Z=\mathbb{F}_p[u,v]$, 
 $\pi_*THH(Z)=\Omega^*_Z\otimes\mathbb{F}_p[\sigma]$ by the Hochschild-Kostant-Rosenberg 
theorem and B\"okstedt periodicity. 
 The equivalence is non-canonical (it depends on $a$)
and is an equivalence of module spectra. 
\end{proof}
	
\subsection{Azumaya algebras of degree invertible in the center}
\label{ssectame}
	
\begin{theorem}
\label{thmtame}

Let $Z$ be a commutative ring and $A$ an Azumaya $Z$-algebra of constant degree $n$, 
 rank $n^2$, with $n\in Z^\times$. 
 Then the inclusion $\iota:Z\to A$ induces an equivalence 
of cyclotomic spectra $THH(\iota):THH(Z)\xrightarrow{\ \sim\ }THH(A)$. 
 Consequently, $TR^r$, 
$TC^-$, $TP$ and $TC$ of $Z$ and of $A$ agree (compatibly with $F$, $V$, $R$), and 
$\underline\pi_qTHH(Z)\cong\underline\pi_qTHH(A)$ as Mackey functors.

\end{theorem}

\begin{proof}

The proof has four parts, matching the four points to be verified.
		
\emph{(a) Assumptions for the module structure and the base change:} $Z$ is commutative, 
$A$ is an Azumaya $Z$-algebra, thus $Z\to A$ is a central ring map and $A$ is an $E_1$-algebra 
in $\mathrm{Mod}_Z$. 
 As in part 1 of the proof of Proposition \ref{propazumayamodule}, 
$T:=THH(Z)$ is a connective $E_\infty$-ring with $\pi_0T=Z$, $THH(A)$ is a connective 
$T$-module, $THH(\iota)$ is $T$-linear, and, for the augmentation $\epsilon:T\to Z$ induced
 by $S^1\to\mathrm{pt}$, $THH(A)\otimes_TZ\simeq HH(A/Z)\simeq(A/[A,A])[0]\cong Z[0]$ and 
$THH(Z)\otimes_TZ=Z$.
		
\emph{(b) Reduced trace under base change:} the isomorphism 
$\overline{\mathrm{trd}}:A/[A,A]\cong Z$ is the one constructed in part 3 of the proof of 
Proposition \ref{propazumayamodule}. It is defined by \'etale descent, independent of the 
local splittings (Skolem-Noether), and compatible with every base change $Z\to Z_1$. We use 
the base change $\epsilon:T\to Z$, and $\mathrm{trd}(1_A)=n$. 
		
\emph{(c) The cofiber:} the map $THH(\iota)\otimes_TZ:Z\to HH(A/Z)$ sends $1$ to the class 
$[1_A]\in HH_0(A/Z)=A/[A,A]$.
 $THH(\iota)$ is $T$-linear and $THH(\iota)(1)=[1_A]\in\pi_0THH(A)$. 
 Under $\overline{\mathrm{trd}}$ it is 
therefore $z\mapsto nz$, an isomorphism of discrete modules because $n\in Z^\times$. 
 Thus,  $THH(\iota)\otimes_TZ$ is an equivalence. 
 The cofiber $C$ of $THH(\iota)$ is a connective 
$T$-module (cofiber of a map of connective modules) with $C\otimes_TZ\simeq0$. 
 By Lemma \ref{lemnakayama}, with $B=Z$, $T\to Z$ an isomorphism on $\pi_0$, $C\simeq0$. 
Hence, $THH(\iota)$ is an equivalence of underlying spectra.
		
\emph{(d) From spectra to cyclotomic spectra:} \emph{(NS):} $THH$ is a functor to cyclotomic 
spectra in the sense of Nikolaus-Scholze \cite{nik} (a spectrum with $\mathbb T$-action and a 
$\mathbb T$-equivariant map $\varphi_p:X\to X^{tC_p}$, i.e., an object of a lax equalizer). 
  Thus, $THH(\iota)$ is a map of cyclotomic spectra. 
 A morphism in a lax equalizer is an equivalence iff its image in the underlying category is, 
and an equivalence in $\mathrm{Fun}(B\mathbb T,\mathrm{Sp})$ is detected on underlying spectra. 
  Thus, the forgetful functor to $\mathrm{Sp}$ is conservative. 
 By (c) $THH(\iota)$ is an equivalence of (NS)-cyclotomic spectra. 

\emph{(BM):} For the structure of Blumberg-Mandell \cite{bm}, 
which is the one used for $TR^r$ and the Mackey functors, 
we restrict the $\mathbb T$-spectra 
$THH(Z)$, $THH(A)$ to the finite subgroup $G=C_{p^n}$, with any $n\ge 0$. 
  The subgroups of $G$ are the $H=C_{p^s}$, $0\le s\le n$,
 and the criterion is applied to all of them. 
 We use the following standard criterion (Q10): 
 a map $f$ of $G$-spectra, $G$ finite, is an  
 equivalence iff $\Phi^Hf$ is an equivalence for every subgroup $H\le G$.  
   Indeed,  by induction on $|G|$: for the family $\mathcal P$ of proper subgroups there is 
a cofibre sequence $E\mathcal P_+\wedge X\to X\to\widetilde{E\mathcal P}\wedge X$ with 
$(\widetilde{E\mathcal P}\wedge X)^G\simeq\Phi^GX$, while $(E\mathcal P_+\wedge X)^G$ 
is constructed from cells $G/K_+$, $K\in\mathcal P$, and so is controlled by the fixed 
points of $X$ for proper subgroups, see \cite{lms}.
  For a cyclotomic spectrum the structure 
equivalences $\rho_p^*\Phi^{C_p}X\simeq X$ are in $X$. 
  Thus, by iteration 
$\Phi^{C_{p^s}}X\simeq X$ in $X$ as spectra. 
 Hence, $\Phi^{C_{p^s}}f$ is identified with  
the underlying map of $f$, an equivalence by (c). 
 Thus, $THH(\iota)$ is an equivalence of 
$C_{p^n}$-spectra for all $n$, and induces isomorphisms on all $TR^r$ and on all homotopy 
Mackey functors. 
   Note that $THH(A)$ and $THH(Z)$ have bounded below underlying spectra. 
   Thus, by \cite{nik} the (BM) and (NS) notions agree on them, and conservativity 
in the (NS) sense gives the same conclusion.
  The same sense of ``cyclotomic'' is used 
in this paper (see conventions in Subsection \ref{ssecmackey}). 
  The assumption $n\in Z^\times$ is used in (c). 
  For $p\mid n$ in characteristic $p$ the map of (c) 
is multiplication by $0$, and the argument for the inclusion $\iota$ fails, see  
Remark \ref{remposition}. 
\end{proof}
	
\begin{remark}
\label{remposition}

Let us remark on Theorem \ref{thmtame}, the case $p\mid n$. 

(a) \emph{Relation to known results:} Hochschild homology is Morita invariant and satisfies 
\'etale descent (Weibel-Geller \cite{wg}). 
  Since an Azumaya algebra is \'etale-locally a 
matrix algebra, this gives $HH(A)\simeq HH(Z)$ for Azumaya $A$ without condition on the degree.
 Proposition \ref{propazumayamodule} is the analogue for $THH$ as a 
$THH(Z)$-module and uses the reduced trace instead of descent.
  Theorem \ref{thmtame} adds, for $n\in Z^\times$, that the inclusion $\iota$ 
 is an equivalence of cyclotomic spectra. 
 Hence, compatible with $F$, $V$, $R$ and $\varphi_p$. 
	
(b) \emph{The abnormal case:} for $p\mid n$ the inclusion $\iota$ induces multiplication by 
$\mathrm{trd}(1_A)=n=0$ on $\pi_0$ of the relative Hochschild homology. 
  Thus, the proof of Theorem \ref{thmtame} does not apply to $\iota$. 
 By Proposition \ref{propazumayamodule}, $THH(A)\simeq THH(Z)$ as  
$THH(Z)$-modules for every Azumaya $A$, via the map $f$ with $f(1)=  [a]$, $\mathrm{trd}(a)=1$. 
 We do not consider here whether $THH(A)\simeq THH(Z)$ as cyclotomic spectra for $p\mid n$.   
  \'Etale-locally $A\cong M_n(Z')$ and the Morita equivalence $THH(M_n(Z'))\simeq THH(Z')$ is 
one of cyclotomic spectra. Thus, one expects the statement for all Azumaya algebras. 
 But the local equivalences depend on a choice of splitting. 
 Two choices differing by an inner automorphism. 
 Gluing them by \'etale descent requires coherence data on overlaps, 
 while the reduced trace is not an algebra map and does not induce a map of $THH$.  
	
(c) \emph{Consequence for the Weyl algebra and for $\hbar\ne 0$:}  
 the Weyl algebra at $\hbar\ne 0$ is 
Azumaya of degree $p$ over the smooth $\mathbb F_p$-algebra $Z[\hbar^{-1}]$ 
(degree $p$, so that Theorem \ref{thmtame} does not apply). 
 Its $THH$ agrees with that of the center at least as 
 a module (Proposition \ref{propazumayamodule}). 
 Whether its cyclotomic structure, hence its Mackey data, 
 differ from those of the center is an open question. 
This sentence concerns degree $p$ only. 
 In the tame case $p\nmid n$ Theorem \ref{thmtame} 
gives an equivalence of cyclotomic spectra and Corollary \ref{cortame} identifies 
the Mackey data. 
\end{remark}

 Consequences in the case of quantum tori at tame roots of unity are reflected in  
\begin{corollary}
\label{cortame}

Let $F=\mathbb{F}_q$ be a finite field of characteristic $p>2$ containing 
a primitive $N$-th root of unity $\zeta$, $p\nmid N$, $N\ge 2$, and 
$Q_\zeta=F\langle U^{\pm1},V^{\pm1}\rangle/(VU-\zeta UV)$. 
 Let $Z=F[u^{\pm1},v^{\pm1}]$, $u=U^N$, $v=V^N$, central in $Q_\zeta$. 
         Then $Q_\zeta$ is Azumaya of degree $N$ over $Z$, 
and $THH(Z)\simeq THH(Q_\zeta)$ as cyclotomic spectra. 
  Since $F/\mathbb{F}_p$ is \'etale,
 $Z$ is a smooth $\mathbb{F}_p$-algebra, and by Theorem \ref{thmweight} the weight summands 
$\mathcal I^i_q(Q_\zeta)$ of the homotopy Mackey functors $\underline\pi_qTHH(Q_\zeta)$ 
(defined by transport along the equivalence $THH(\iota)$, so that no filtration is involved) 
are
\[
\mathcal I^i_q(Q_\zeta):=\mathcal I^i_q(Z)\cong M^{2i-q}_Z,\qquad M^j_Z(C_{p^s})
=W_{s+1}\Omega^j_Z,
\]
the de Rham-Witt Mackey functors of the algebraic $2$-torus $\mathbb{G}_m^2$ over $F$.
\end{corollary}

\begin{proof}

\emph{Finite projective:} $Q_\zeta$ is free over $Z$ with basis $U^aV^b$, 
$0\le a$, $b<N$. 
 Note that a PBW-type statement gives the relations $VU=\zeta UV$, $U^N=u$, $V^N=v$ with 
$u$, $v$ units give a rank-$N^2$ free algebra. 
  $Z=F[u^{\pm1},v^{\pm1}]$ is central since $VU^N=\zeta^NU^NV=U^NV$. 

\emph{Fibers:} At every point of $\mathrm{Spec}\,Z$ with residue 
field $\kappa$, the fiber is the symbol algebra 
$(u,v)_\zeta=\kappa\langle U,V\rangle/(U^N=u,V^N=v,VU=\zeta UV)$, which is central simple 
of degree $N$ because $N\in\kappa^\times$, $\zeta$ is a primitive $N$-th root of unity and 
$u$, $v\in\kappa^\times$ \cite{ko}. 
 
\emph{Azumaya:} A $Z$-algebra that is finite
 projective with all fibers central simple is Azumaya \cite{ko}. 
 Here of constant degree $N$, which is invertible in $F$ since $p\nmid N$. 
 Apply Theorem \ref{thmtame}. 
 This is the tame case $p\nmid N$, where $THH(\iota)$ is an equivalence of cyclotomic  
spectra and modules. 
  Note that we do not use here the module-level statement 
of Proposition \ref{propazumayamodule} 
and the open case $p\mid n$ of Remark \ref{remposition}. 
 The statement about Mackey functors is application of structure along the 
equivalence $THH(\iota)$ of cyclotomic spectra: $\mathcal I^i_q(Q_\zeta)$ is defined 
 as $\mathcal I^i_q(Z)$.  
\end{proof}
	
\section{Conclusions and open topics}
\label{furtho}

In this paper we construct a weight-graded retraction (Definition \ref{defretraction}) 
onto a minimal subcomplex on the de Rham-Witt pro-complex of $R=k[x]$, using Illusie 
quoted weight basis (see alsoProposition \ref{propaxioms}). 
  We show that the torsion Hodge homotopy axioms of Definition \ref{bendera} are unsatisfiable 
for $k[x]$ at Witt level $\ge 2$ (Corollary \ref{corempty}), that there is no splitting onto
 cohomology representatives, that the Frobenius and Verschiebung interface discrepancies are 
not removable by additive corrections supported on the minimal part, and that no additive 
homotopy for $\pi_{M}$ satisfies the twisted axioms at the interface weights 
(Theorem \ref{thmkxdomino}, Proposition \ref{propnorepair}). 
  For weight-preserving projections onto a minimal subcomplex, 
compatibility of $\pi$ with $F$ is impossible 
(Proposition \ref{propweightpres}), while non-weight-preserving projections are not excluded
 (Remark \ref{remexistence}). 
  The resulting obstruction is compared with Ekedahl de Rham-Witt
 dominoes in the sense explained in Subsection \ref{sseckx}.
  We prove that for every $\mathbb{F}_p$-algebra the de Rham-Witt groups 
form a cohomological Mackey functor for 
the cyclic $p$-groups. 
 We prove that the restriction and transfer of $THH(A)$ satisfy the Mackey  
double coset formula and, by the Hesselholt-Madsen comparison, are $F$ and $V$ 
(the cyclotomic restriction $R$ being a different map). 
  We show that for smooth $R$ and odd  
$p$ the homotopy Mackey functors of $THH(R)$ decompose canonically by weight into the de 
Rham-Witt Mackey functors. 
  For $R=\mathbb{F}_p[x]$ the weight-$i$ summands are 
$W_{\bullet+1}\Omega^1$ (degree $2i-1$) and $W_{\bullet+1}(\mathbb{F}_p[x])$ (degree $2i$).
   Taken into account (Q7), their underlying groups agree with those of the 
Bhatt-Morrow-Scholze graded pieces (Proposition \ref{obsbms}). 
  Finally, for Azumaya algebras $A$ of degree invertible in the center $Z$ the cyclotomic 
spectrum $THH(A)$ is equivalent to that of the center via the inclusion 
(Theorem \ref{thmtame}). 
  For every Azumaya algebra the equivalence of $THH(Z)$-modules,  
non-canonical, holds without the degree condition (Proposition \ref{propazumayamodule}). 
  The comparisons with the $TR$-tower (Hesselholt-Madsen), with cyclotomic spectra 
(Nikolaus-Scholze) and with the BMS filtration are given 
(see also Subsection \ref{ssecmackey}). 

 Let us summarize. Using standard algebra, we prove 
 the weight decomposition and contraction onto a minimal subcomplex for $R=k[x]$ 
(Proposition \ref{propweightcontraction}, Theorem \ref{thmkxexistence});  non-splitting  
(Lemma \ref{lemdominoobstruction}) and emptiness of the axioms of Definition \ref{bendera} 
for $k[x]$ (Corollary \ref{corempty}); impossibility of a weight-preserving projection onto 
a minimal subcomplex commuting with $F$ (Proposition \ref{propweightpres}); 
the axiom-by-axiom status of the contraction (Proposition \ref{propaxioms}); 
non-removability of the Frobenius and the Verschiebung interface discrepancies 
(Theorem \ref{thmkxdomino}, Proposition \ref{propnorepair}); $F$ bijective on 
$W\Omega^1_{k[x]}$ (Proposition \ref{propfk}).
  Mackey structure of the abstract system $(W_{\bullet+1}\Omega^i,F,V)$ 
(Lemma \ref{lemmackeychain}, Theorem \ref{thmdrwmackey}; 
   $THH(A)\simeq THH(Z)$ for Azumaya algebras of degree 
invertible in $Z$ and for quantum tori at tame roots of unity (Theorem \ref{thmtame}, 
Corollary \ref{cortame}), and the module-level statement of 
Proposition \ref{propazumayamodule}. 

We describe also the Mackey structure on $\underline\pi_qTHH(A)$, 
Theorem \ref{thmthhmackey} (i), (iii) (using (Q1), (Q2));  
 $F=\mathrm{res}$, $V=\mathrm{tr}$, Theorem \ref{thmthhmackey} (ii), (using 
Hesselholt-Madsen (Q3c), (Q4)),  
 and the weight decomposition of $\underline\pi_qTHH(R)$,  
Theorem \ref{thmweight}, Corollary \ref{cormackeykx} (using (Q1)-(Q5), (Q11));
 the cyclotomic upgrade in Theorem \ref{thmtame} (d) 
(using (Q1), (Q10)).  Using (Q7), we prove Proposition \ref{obsbms} (b), 
the identification of the groups $\mathcal I^i_q(R)(e)$ 
with $\pi_q\mathrm{gr}^iTHH(R;\mathbb Z_p)$.  

Several related important problems remains open. In particular,  
   one has to settle Remark \ref{qgeneral}, 
 a retraction onto a minimal subcomplex for general smooth $R$, 
and its compatibility with $F$, $V$. 
   We have determine whether a pair $(\mathbf H,\pi)$ with $\pi$ a 
 non-weight preserving projection onto a minimal subcomplex satisfying the weak 
axiom (1) with (2)-(4) exists for $k[x]$ (Remark \ref{remexistence} 
 (for weight-preserving $\pi$ it does not, Proposition \ref{propweightpres}). 
   It would be important to compare map between  
the weight summands and the Bhatt-Morrow-Scholze graded pieces, 
and a realization of the weight-graded 
Mackey functors as homotopy Mackey functors of a filtration of the equivariant spectrum 
$THH(R)$.
  One has to decide whether Proposition \ref{propnorepair} extends to homotopies 
for projections that preserve weights only up to a $p$-power scaling. 
  For further applications, we hope to locate or prove the identification 
of Nygaard graded pieces with conjugate-filtration 
pieces (Q7) and to construct a map in Proposition \ref{obsbms}. 
 The next problem is to construct noncommutative BMS filtration 
and no noncommutative prismatic cohomology. 
 It would be interesting to realize the weight-graded 
Mackey functors of Theorem \ref{thmweight} as the homotopy Mackey functors of a filtration
 of the equivariant spectrum for all smooth $R$, constucting from \cite{HKS}. 
  It remains to uderstand whether $THH(A)\simeq THH(Z)$ as cyclotomic spectra 
for Azumaya algebras of degree divisible by $p$ (Remark \ref{remposition})  
 such as the Weyl algebra at $\hbar\ne 0$ (Remark \ref{remposition}). 
See also \cite{HVLZ}. 
   The material of this paper would be also useful in other areas, 
in particular, in non-formality \cite{BAZ},  
in computations of topological invariants non-commutative geometry of condensed matter theory  
\cite{SK, BVZ, SuZ, ZA, kmmzz}, and cohomology classes in foliation theory \cite{Z1, Z2, Z3}. 

\section*{Acknowledgments}
	The authors were supported by the Institute of Mathematics, 
        Academy of Sciences of the Czech  
	Republic (RVO 67985840). 
The authors would like to thank Petr Somberg for sharing his paper \cite{HKS} with us.
The second author would like to thank Michal Hrbek and Yaroslav Bazaikin 
for related discussions.  
	
	\medskip
	\noindent\textbf{Data Availability.}
	Data sharing is not applicable to this article as no datasets were generated
	or analysed during the current study.
	
	\medskip
	\noindent\textbf{Declarations}
        No AI tools were used when writting this paper.  
	
	\medskip
	\noindent\textbf{Conflict of interest.}
	The authors have no conflicts of interest to declare that are relevant to the
	content of this article.
	

\end{document}